\documentclass[reqno,11pt]{amsart}
\usepackage[margin=1in]{geometry}
\usepackage{amsmath,amssymb,amsthm,amsfonts,mathrsfs}
\usepackage{color}
\allowdisplaybreaks
\usepackage{cite}
\usepackage{enumitem}
\usepackage{booktabs,tabularx}
\usepackage[colorlinks=true,linkcolor=blue,citecolor=blue,urlcolor=blue]{hyperref}

\usepackage{tikz}
\newtheorem {theorem}{Theorem}[section]
\newtheorem {lemma}[theorem]{{\bf Lemma}}

\newtheorem {proposition}[theorem]{{\bf Proposition}}
\theoremstyle{remark}
\newtheorem*{remark}{{\bf Remark}}

\theoremstyle{plain} \numberwithin {equation}{section}
\def\nn{\nonumber}

\newcommand{\ii}{\mathrm{i}}

\begin{document}

\title[Stability threshold for 2D MHD Couette flow]{Stability threshold for 2D MHD Couette flow in a finite channel with Navier-slip boundary conditions}

\author[T. Liang]{Tao Liang}
\address[Tao Liang]{\newline School of Mathematics,
	South China University of Technology,
	Guangzhou, 510640, China}
\email{taolmath@163.com}

\author[J. H. Wu]{Jiahong Wu}
\address[J. H. Wu]{\newline Department of Mathematics, University of Notre
	Dame, Notre Dame, IN 46556, USA}
\email{jwu29@nd.edu}

\author[X. P. Zhai]{Xiaoping Zhai}
\address[Xiaoping Zhai]{\newline School of Mathematics and Statistics, Guangdong University of Technology,
	Guangzhou, 510520, China}
\email{pingxiaozhai@163.com (Corresponding author)}

\date{\today}

\begin{abstract}
We study the nonlinear stability of the Couette flow with zero background magnetic field for the two-dimensional incompressible MHD equations in $\mathbb T\times[-1,1]$, subject to homogeneous Navier-slip boundary conditions on the velocity perturbation and perfectly conducting conditions on the magnetic field. For $m > 2/3$ and common viscosity and magnetic diffusivity $\nu \in (0,1]$, we prove global stability under the smallness condition
\begin{align*}
&\|(\omega_{\mathrm{in}},j_{\mathrm{in}})\|_{\mathcal H_\nu^m}
+\nu^{-2/3}\big\||\partial_x|^{2/3}\phi_{\mathrm{in},\neq}\big\|_{\mathcal H_\nu^m}
+\nu^{-1/3}\|\partial_y\phi_{\mathrm{in},0}\|_{L_y^2}
\leq \varepsilon\nu^{1/2},
\end{align*}
for compatible data with zero horizontal flux. Moreover, the nonzero horizontal modes decay at the enhanced-dissipation rate $e^{-\delta_0\nu^{1/3}t}$ and satisfy space--time inviscid damping estimates, whereas the horizontal averages decay at the diffusive rate $e^{-\delta_0\nu t}$. The weight on the nonzero modes of the magnetic potential accounts for the transient amplification of the current by the background shear.

\vspace{2mm}
\noindent\textsc{Keywords.}  MHD; Couette flow; Nonlinear stability; Enhanced dissipation; Inviscid damping.

\vspace{2mm}
\noindent\textsc{AMS subject classifications.} 76W05, 76D05, 76E25, 35Q35, 35B35.
\end{abstract}

\maketitle
\tableofcontents

\section{Introduction and main result}\label{sec:main}

\subsection{Background and recent studies}
In this paper, we investigate the two-dimensional incompressible magnetohydrodynamic (MHD) system in the finite channel $\Omega = \mathbb{T} \times [-1,1]$:
\begin{align}\label{eq:MHD_orig}
\begin{cases}
\partial_t \boldsymbol{U} + \boldsymbol{U}\cdot\nabla\boldsymbol{U} + \nabla P = \nu\Delta\boldsymbol{U} + \boldsymbol{B}\cdot\nabla \boldsymbol{B}, \\
\partial_t \boldsymbol{B} + \boldsymbol{U}\cdot\nabla \boldsymbol{B} = \nu\Delta \boldsymbol{B} + \boldsymbol{B}\cdot\nabla\boldsymbol{U}, \\
\nabla\cdot\boldsymbol{U} = \nabla\cdot\boldsymbol{B} = 0,
\end{cases}
\end{align}
where $\boldsymbol{U} = (\boldsymbol{U}^1, \boldsymbol{U}^2)^\top$ denotes the fluid velocity field, $\boldsymbol{B}= (\boldsymbol{B}^1, \boldsymbol{B}^2)^\top$ the magnetic field, $P$ the total pressure, and $\nu > 0$ the common kinematic viscosity and magnetic diffusivity.

The MHD system governs the macroscopic interaction between an electrically conducting fluid and an electromagnetic field. We are interested in the long-time dynamics and quantitative stability of \eqref{eq:MHD_orig} around the purely hydrodynamic Couette flow with a vanishing background magnetic field, namely $(y,0)^\top$ and $\boldsymbol{B}_s = (0,0)^\top$. Introducing the perturbations
\begin{align}
\boldsymbol{u} &= \boldsymbol{U} - \begin{pmatrix} y \\ 0 \end{pmatrix}, \qquad \boldsymbol{b} = \boldsymbol{B}, \nonumber
\end{align}
we supplement the system with  Navier-slip boundary conditions  for the velocity perturbation  and perfectly conducting boundary conditions for the magnetic field at the channel walls:
\begin{align}
\partial_y u^1 \big|_{y=\pm 1} &= \partial_y b^1 \big|_{y=\pm 1} = 0, \qquad u^2\big|_{y=\pm 1} = b^2\big|_{y=\pm 1} = 0. \label{tao4}
\end{align}
Under these conventions, the perturbation pair $(\boldsymbol{u},\boldsymbol{b})$ evolves according to
\begin{align}
\begin{cases}
\partial_t \boldsymbol{u} + y\partial_x \boldsymbol{u} + \begin{pmatrix} u^2 \\ 0 \end{pmatrix} - \nu\Delta \boldsymbol{u} + \nabla p = -\boldsymbol{u}\cdot\nabla \boldsymbol{u} + \boldsymbol{b}\cdot\nabla \boldsymbol{b}, \\[2mm]
\partial_t \boldsymbol{b} + y\partial_x \boldsymbol{b} - \begin{pmatrix} b^2 \\ 0 \end{pmatrix} - \nu\Delta \boldsymbol{b} = -\boldsymbol{u}\cdot\nabla \boldsymbol{b} + \boldsymbol{b}\cdot\nabla \boldsymbol{u}, \\[1mm]
\nabla\cdot \boldsymbol{u} = \nabla\cdot \boldsymbol{b} = 0.
\end{cases} \label{tao5}
\end{align}

In the absence of a magnetic field ($\boldsymbol{b} = 0$), system \eqref{tao5} reduces to the classical incompressible Navier-Stokes equations. Understanding the laminar-turbulent transition at high Reynolds numbers has been a central problem in fluid mechanics since the seminal experiments of Reynolds \cite{Reynolds1883}.
Although classical plane Couette flow with no-slip walls is spectrally stable for every $\nu>0$ \cite{Romanov1973,DrazinReid1981}, the non-normality of the linearized operator allows substantial transient growth \cite{Kelvin1887,Trefethen1993}. Following Bedrossian, Germain, and Masmoudi \cite{BGM2017}, one may ask how large an initial perturbation can be while still guaranteeing stability at high Reynolds number. For a fixed norm $X$, let $\gamma(X)$ denote the infimum of the exponents $\alpha\ge0$ for which
$$
  \|\boldsymbol u_{\mathrm{in}}\|_X\le c\nu^\alpha
  \quad\Longrightarrow\quad\text{nonlinear stability}
$$
for some sufficiently small $c>0$ independent of $\nu$. A sufficient condition at scale $\nu^\alpha$ gives the upper bound $\gamma(X)\le\alpha$.

On $\mathbb T\times\mathbb R\times\mathbb T$, the lift-up effect can amplify the streamwise velocity by a factor of order $\nu^{-1}$. Bedrossian, Germain, and Masmoudi proved stability at scale $\nu$ for Gevrey-$2^-$ data \cite{BGM2020} and at scale $\nu^{3/2}$ for $H^\sigma$ data with $\sigma>9/2$ \cite{BGM2017}. Wei and Zhang \cite{WZ2021} subsequently obtained the scale $\nu$ in $H^2$.
For rotating Couette flow the behavior depends on the rotation rate. Huang, Sun, and Xu obtained the scale $\nu$ for $H^\sigma$ data, $\sigma>9/2$, in the stable rotation regime \cite{HSX2024a} and $\nu^2$ at critical rotation \cite{HSX2024b}. In the stable regime, Coti Zelati, Del Zotto, and Widmayer \cite{CZW2024} proved stability at scale $\nu^{8/9}$ for data with vanishing double average in the periodic variables and additional $W^{6,1}$ regularity. They also obtained $\nu^{5/6}$ for sufficiently fast rotation. Li, Sun, Wang, Wei, and Zhang \cite{LSWWZ2025} established the scale $\nu^{5/6}$ on $\mathbb T\times\mathbb R\times\mathbb T$ throughout the stable rotation regime.

In two dimensions on $\mathbb T\times\mathbb R$, Bedrossian, Masmoudi, and Vicol \cite{BMV2016} proved stability for sufficiently small Gevrey data independently of $\nu$. The instability result of Deng and Masmoudi \cite{DM2023} concerns the Euler equations at lower Gevrey regularity. For the Navier--Stokes equations, Bedrossian, Vicol, and Wang \cite{BVW2018} obtained stability at scale $\nu^{1/2}$ for $H^N$ vorticity perturbations, $N>1$, of shear flows near Couette. Masmoudi and Zhao \cite{MZ2020} established this scale for Couette flow in $H_x^{\log}L_y^2$. Li, Masmoudi, and Zhao \cite{LMZ2024} constructed unstable vorticity perturbations of size $\nu^{1/2-\delta}$ in $H_x^1L_y^2$ for arbitrarily small $\delta>0$. At higher Sobolev regularity, stability holds at scale $\nu^{1/3}$ \cite{MZ2022,WZ2023}.

For no-slip perturbations in a finite channel, Chen, Li, Wei, and Zhang \cite{CLWZ2020} obtained the scale $\nu^{1/2}$ in $\mathbb T\times[-1,1]$, and Chen, Wei, and Zhang \cite{CWZ2024} obtained $\nu$ in $\mathbb T\times[-1,1]\times\mathbb T$, both for $H^2$ velocity perturbations.
Under Navier-slip conditions in two dimensions, Wei and Zhang \cite{WZ2026AIHP} proved stability for $H^4$ velocity perturbations of size $O(\nu^{1/3})$. Bedrossian, He, Iyer, and Wang \cite{BHIW2025} treated shear flows near Couette, allowing a small shear component independent of $\nu$ and nonzero modes of size $O(\nu^{1/2})$ in an anisotropic Sobolev norm. For Couette flow, the same authors \cite{BHIW2024} established uniform inviscid damping and enhanced dissipation for small Gevrey-$2^-$ vorticity perturbations supported away from the walls, with a smallness condition independent of $\nu$.

When $x\in\mathbb R$, arbitrarily small horizontal frequencies weaken enhanced dissipation. Arbon and Bedrossian \cite{AB2025} obtained the scale $\nu^{1/2}/(1+\sqrt{\ln(1/\nu)})$ on the plane, the half-plane and the infinite strip, with Navier conditions where walls are present and additional low-frequency control in the planar cases. On $\mathbb R^2$, Li, Liu, and Zhao \cite{LLZ2026} obtained the scale $\nu^{1/3+}$ with additional control of low horizontal frequencies. On $\mathbb R\times[-1,1]$, Chen, Li, and Miao \cite{CLM2025} established the scale $\nu^{1/2}$ under no-slip conditions. Under Navier-slip conditions, Liang, Wu, and Zhai \cite{LWZ2027IUMJ} removed the logarithmic loss in the anisotropic Sobolev setting. Chen, Li, and Miao \cite{CLM2026} obtained the scale $\nu^{1/3}$ for initial vorticity in $H^3\cap L_x^1H_y^3$.

Many results for MHD Couette flow concern a nonzero uniform background magnetic field. The associated Alfv\'en oscillations couple the fluid and magnetic perturbations. In the following discussion, $\nu$ denotes the viscosity and $\mu$ the magnetic diffusivity.
\begin{itemize}
\item \textbf{Three-dimensional flows on $\mathbb T\times\mathbb R\times\mathbb T$.}
For a sufficiently strong field $\alpha(\sigma,0,1)$ with a Diophantine direction, Liss \cite{Liss2020} obtained stability at scale $\nu$ when $\nu=\mu$. Rao, Zhang, and Zi \cite{RZZ2025} treated unequal coefficients and obtained the scale $\min\{\nu,\mu\}$ when $|\alpha|\gg(\nu+\mu)/\sqrt{\nu\mu}$. Wang, Xu, and Zhang \cite{WXZ2026} obtained the scale $\nu$ for rational directions and $H^N$ data with $N>13/2$. For a field perpendicular to the shear plane, Knobel \cite{Knobel2025} identified a regime of nonlinear transient growth for $5/6\le\gamma\le1$ under a componentwise weighted smallness condition on data with zero $x$-average.

\item \textbf{Two-dimensional flows on $\mathbb T\times\mathbb R$ with full dissipation.}
For a sufficiently strong horizontal field $(\beta,0)$ and equal diffusivities, Chen and Zi \cite{CZ2024} obtained the scale $\nu^{5/6+\delta}$ for each fixed $\delta>0$ for shear flows near Couette. For Couette flow, Dolce \cite{Dolce2024} used symmetric variables to obtain the scale $\nu^{2/3}$ for the vorticity and current in $H^N$, $N>10$, when $|\beta|>1/2$ and $(16\mu/\beta^2)^3\le\nu\le\mu\ll1$.
In the regime $\mu\le\nu$, Knobel \cite{Knobel2024} obtained the scale $\nu^{1/12}\mu^{1/2}$ for $\nu^3\lesssim\mu$. For $\mu\lesssim\nu^3$, the corresponding smallness scale is $\nu^{-11/12}\mu^{5/6}$ and the amplification factor is of order $\nu\mu^{-1/3}$. For general ratios of the diffusivities, Wang and Zhang \cite{WZ2026} obtained the scales $\nu^{1/2}\mu^{1/3}$ for $\nu\le\mu^3$ and $\min\{\nu,\mu\}^{1/2}\min\{1,\nu^{-1}\mu^{1/3}\}$ for $\mu^3\le\nu$. For a fixed $\beta>0$, Jin, Ren, and Wei \cite{JRW2025} obtained the scale $\min\{\nu,\mu\}^{1/2}$. More recently, Wu, Yu, and Zhu \cite{WYZ2026} obtained the scale $\min\{\nu,\mu\}^{1/3}$ for $H^N$ data, $N>10$, when $|\beta|\ge(\nu+\mu)/(3\sqrt{\nu\mu})$.

\item \textbf{Partial dissipation.}
For viscous, non-resistive MHD, Dolce, Knobel, and Zillinger \cite{DKZ2024} exhibited algebraic instability and large norm inflation of the current for suitable Gevrey data. Knobel and Zillinger \cite{KZ2025} studied full viscosity with only horizontal magnetic diffusion in the presence of a strong background field. For purely vertical dissipation, Li, Wu, Wu, and Xu \cite{LWWX2026} used the magnetic potential to study stability. Liang, Wu, and Zhai \cite{LWZ2026} established stability at scale $\min\{\mu,\nu\}^{1/2}$ for $H^N$ perturbations, $N\ge4$, under a quantitative condition relating the horizontal background field to the two dissipation coefficients.
\end{itemize}

Here the background magnetic field vanishes, $\mu=\nu$, and the perturbations satisfy \eqref{tao4}. In the absence of linear Alfv\'en coupling, the shear stretches $b^2$ into $b^1$, while the magnetic field acts on the fluid through the quadratic Lorentz force. The linear stretching term $2\partial_x\partial_y\phi$ in the current equation can produce substantial transient growth. We control this growth by including the magnetic potential in the initial norm and the energy. This leads to a quantitative stability estimate in the weighted space specified below.

\subsection{Main results}
To reformulate \eqref{tao5} in terms of scalar potentials, we introduce the vorticity $\omega = \partial_y u^1 - \partial_x u^2$ and the current density $j = \partial_y b^1 - \partial_x b^2$. By the boundary conditions \eqref{tao4}, both quantities vanish at the channel walls: $\omega|_{y=\pm 1} = j|_{y=\pm 1} = 0$.

Notice that the boundary conditions \eqref{tao4} alone permit  constant horizontal fields $(\bar{u}, 0)^\top$ and $(\bar{b}, 0)^\top$ as stationary solutions of \eqref{tao5}. To rule out such non-decaying constant shifts and ensure single-valued potentials vanishing on both walls, we examine the horizontal averages. By incompressibility and the no-penetration conditions $u^2|_{y=\pm 1} = b^2|_{y=\pm 1} = 0$, we have $u_0^2 \equiv b_0^2 \equiv 0$. Taking the horizontal average of the first components in \eqref{tao5} (using the $x$-periodicity of the pressure) yields
\begin{equation}\label{eq:mean-flux}
\left\{
\begin{aligned}
&\partial_t u_0^1 - \nu\partial_y^2 u_0^1 &= -\partial_y(u^2 u^1 - b^2 b^1)_0, \\
&\partial_t b_0^1 - \nu\partial_y^2 b_0^1 &= -\partial_y(u^2 b^1 - b^2 u^1)_0.
\end{aligned}\right.
\end{equation}
Integrating over $y \in [-1,1]$ and invoking \eqref{tao4} shows that the horizontal fluxes $\int_{-1}^1 u_0^1(t,y)\,\mathrm{d}y$ and $\int_{-1}^1 b_0^1(t,y)\,\mathrm{d}y$ are conserved in time. We therefore impose the zero horizontal flux condition on the initial data:
\begin{align}\label{eq:zero-flux}
\int_{-1}^1 u_{\mathrm{in},0}^1(y)\,\mathrm{d}y = \int_{-1}^1 b_{\mathrm{in},0}^1(y)\,\mathrm{d}y = 0,
\end{align}
which is propagated for all $t \ge 0$. Note that \eqref{eq:zero-flux} only removes the constant channel averages of $u_0^1$ and $b_0^1$, whereas the $y$-dependent zero modes themselves remain nontrivial.

Under \eqref{eq:zero-flux}, we define the stream function and the magnetic potential by
$$
\psi(t,x,y) = \int_{-1}^y u^1(t,x,z)\,\mathrm{d}z, \qquad \phi(t,x,y) = \int_{-1}^y b^1(t,x,z)\,\mathrm{d}z.
$$
Incompressibility together with $u^2|_{y=-1} = b^2|_{y=-1} = 0$ implies $\partial_x\psi = -u^2$ and $\partial_x\phi = -b^2$. In particular, at the upper wall $y = 1$, $\psi(t,x,1)$ and $\phi(t,x,1)$ are independent of $x$ and coincide with the conserved horizontal fluxes, hence vanish identically. Summarizing, $(\boldsymbol{u}, \boldsymbol{b})$ and $(\omega, j)$ are linked to $(\psi, \phi)$ via
\begin{align*}
\boldsymbol{u} &= (\partial_y \psi, -\partial_x \psi)^\top, \qquad \boldsymbol{b} = (\partial_y \phi, -\partial_x \phi)^\top, \\
\omega &= \Delta\psi, \qquad j = \Delta\phi, \qquad \text{with } \psi = \omega = \phi = j = 0 \quad \text{on } y=\pm 1.
\end{align*}
Rewriting the magnetic induction equation in \eqref{tao5} in the curl-free form
$$
\nabla^\perp\bigl(\partial_t\phi + y\partial_x\phi - \nu\Delta\phi + \boldsymbol{u}\cdot\nabla\phi\bigr) = 0,
$$
we infer that the scalar quantity in parentheses depends only on $t$. Since $\phi|_{y=\pm 1} = \Delta\phi|_{y=\pm 1} = u^2|_{y=\pm 1} = 0$, evaluating this quantity on $y = \pm 1$ shows that it vanishes identically, so that $\phi$ satisfies the advection-diffusion equation
\begin{align}\label{tao9}
\partial_t\phi + y\partial_x\phi - \nu\Delta\phi = -\boldsymbol{u}\cdot\nabla\phi.
\end{align}

Taking the curl of \eqref{tao5} and combining it with \eqref{tao9} yields the closed $(\omega, j, \phi)$ system:
\begin{align}
\begin{cases}
\partial_t \omega + y\partial_x \omega - \nu\Delta \omega = -\boldsymbol{u}\cdot\nabla \omega + \boldsymbol{b}\cdot\nabla j, \\[1mm]
\partial_t j + y\partial_x j + 2\partial_x\partial_y\phi - \nu\Delta j = -\boldsymbol{u}\cdot\nabla j + \boldsymbol{b}\cdot\nabla \omega - Q, \\[3mm]
\partial_t \phi + y\partial_x \phi - \nu\Delta \phi = -\boldsymbol{u}\cdot\nabla\phi,
\end{cases} \label{tao10}
\end{align}
supplemented with the homogeneous Dirichlet boundary conditions
\begin{align}\label{tao11}
\begin{cases}
\omega|_{y=\pm 1} = j|_{y=\pm 1} = \phi|_{y=\pm 1} = 0, \\
\psi|_{y=\pm 1} = 0,
\end{cases}
\end{align}
where the nonlinear term $Q$ is given explicitly by
\begin{align*}
Q &= -2\partial_x u^1(\partial_x b^2 + \partial_y b^1) + 2\partial_x b^1(\partial_x u^2 + \partial_y u^1).
\end{align*}
On the walls, $\partial_xu^2=\partial_xb^2=\partial_yu^1=\partial_yb^1=0$; hence $Q|_{y=\pm 1}=0$. The transport terms also vanish there.   Evaluating  \eqref{tao10} on the walls gives
\begin{align}\label{eq:wall-second}
\partial_y^2\omega=\partial_y^2\phi=0,\qquad
\nu\partial_y^2j=2\partial_x\partial_y\phi.
\end{align}
In Fourier variables,
\begin{align}\label{tao13}
\nu\partial_y^2j_k=2\ii k\partial_y\phi_k\qquad\text{at }y=\pm1.
\end{align}
In particular, $\partial_y^2j_0=0$ on the walls.

Before stating our main theorem, we fix our notation and functional spaces. For a function $f=f(x,y)$ on $\Omega = \mathbb{T} \times [-1,1]$, we define its $k$-th horizontal Fourier mode, horizontal average (zero mode), and nonzero horizontal part by
$$
f_k(y)=\frac1{2\pi}\int_{-\pi}^{\pi}f(x,y)e^{-\ii kx}\,dx,
\qquad
f_0(y)=\frac1{2\pi}\int_{-\pi}^{\pi}f(x,y)\,dx,
\qquad f_{\neq}=f-f_0.
$$
The fractional differentiation operator $|\partial_x|^s$ acts on nonzero horizontal modes via the symbol $|k|^s$. We denote by $\|\cdot\|_{L_y^p}$  the $L^p(-1,1)$ norm and write
$$
\nabla_k=(\ii k,\partial_y)^\top,
\qquad \Delta_k=\partial_y^2-k^2,
\qquad \langle f,g\rangle=\int_{-1}^1 f(y)\overline{g(y)}\,dy,
$$
where $\Delta_k^{-1}$ is understood with homogeneous Dirichlet boundary conditions at $y=\pm 1$.  Throughout the paper, implicit constants in $\lesssim$ may depend on the regularity index $m$, but are independent of $t$, $\nu$, and the wavenumber $k$. We use the weighted Sobolev norm
\begin{align*}
\|f\|_{\mathcal{H}^m_\nu}^2 \triangleq \|f_0\|_{L^2_y}^2 + \nu^{2/3} \|\partial_y f_0\|_{L^2_y}^2 + \sum_{k \neq 0} |k|^{2m} \left( \|f_k\|_{L^2_y}^2 + \nu^{2/3} |k|^{-2/3} \|\partial_y f_k\|_{L^2_y}^2 \right).
\end{align*}

Our main theorem establishes global nonlinear stability, enhanced dissipation, and integrated inviscid damping for system \eqref{tao10}--\eqref{tao11}.
\begin{theorem}\label{thm:main}
Let $m > 2/3$ and $\nu \in (0, 1]$. There exist constants $\varepsilon_0 > 0$, $\delta_0 > 0$, and $C > 0$, depending only on $m$ and independent of $\nu$, such that the following holds. Assume that the divergence-free initial data $(\boldsymbol{u}_{\mathrm{in}}, \boldsymbol{b}_{\mathrm{in}})$ satisfy \eqref{tao4} and \eqref{eq:zero-flux}, and that the associated initial triple $(\omega_{\mathrm{in}}, j_{\mathrm{in}}, \phi_{\mathrm{in}})$ satisfies
\begin{align}
\mathcal{E}_{\mathrm{in}}^{1/2} \triangleq \big\|(\omega_{\mathrm{in}}, j_{\mathrm{in}})\big\|_{\mathcal{H}^m_\nu} + \nu^{-2/3} \big\| |\partial_x|^{2/3} \phi_{\mathrm{in},\neq} \big\|_{\mathcal{H}^m_\nu} + \nu^{-1/3} \big\|\partial_y \phi_{\mathrm{in},0}\big\|_{L^2_y} \le \varepsilon_0 \nu^{1/2}. \label{thm:init}
\end{align}
Then \eqref{tao5} admits a unique global strong solution $(\boldsymbol{u}, \boldsymbol{b})$ on $[0, \infty) \times \Omega$ preserving \eqref{tao4} and \eqref{eq:zero-flux}. Moreover, for all $t \ge 0$, the solution satisfies:
\begin{enumerate}[label=(\arabic*)]
\item The nonzero horizontal modes decay on the enhanced-dissipation time scale $t \sim \nu^{-1/3}$, while the zero modes decay on the diffusive time scale $t \sim \nu^{-1}$:
\begin{align*}
\big\|(\omega_{\neq}(t), j_{\neq}(t))\big\|_{\mathcal{H}^m_\nu} + \nu^{-2/3} \big\| |\partial_x|^{2/3} \phi_{\neq}(t) \big\|_{\mathcal{H}^m_\nu} &\le C \mathcal{E}_{\mathrm{in}}^{1/2} e^{-\delta_0 \nu^{1/3} t}, \\
\big\|(\omega_{0}(t), j_{0}(t))\big\|_{\mathcal{H}^m_\nu} + \nu^{-1/3} \big\|\partial_y \phi_{0}(t)\big\|_{L^2_y} &\le C \mathcal{E}_{\mathrm{in}}^{1/2} e^{-\delta_0 \nu t}.
\end{align*}

\item The nonzero velocity and magnetic modes satisfy the space--time inviscid damping estimate
\begin{align*}
\int_0^\infty e^{2\delta_0 \nu^{1/3} t} \sum_{k \neq 0} |k|^{2m+2} \Big( \big\|(\boldsymbol{u}_k(t), \boldsymbol{b}_k(t))\big\|_{L^2_y}^2 + \nu^{2/3}|k|^{-2/3} \big\| \partial_y (\boldsymbol{u}_k(t), \boldsymbol{b}_k(t))\big\|_{L^2_y}^2 \Big) \,\mathrm{d}t \le C \mathcal{E}_{\mathrm{in}}.
\end{align*}
\end{enumerate}
\end{theorem}

\begin{remark}
Assumption \eqref{thm:init} prescribes a $\nu^{1/2}$ smallness scale in a weighted norm rather than in the vorticity-current space alone: while $\|(\omega_{\mathrm{in}}, j_{\mathrm{in}})\|_{\mathcal{H}_\nu^m} \le \varepsilon_0\nu^{1/2}$, the initial magnetic potential is required to satisfy the stronger bounds
$$
\big\||\partial_x|^{2/3}\phi_{\mathrm{in},\neq}\big\|_{\mathcal{H}_\nu^m}
\le \varepsilon_0\nu^{7/6}, \qquad
\big\|\partial_y\phi_{\mathrm{in},0}\big\|_{L_y^2} \le \varepsilon_0\nu^{5/6}.
$$
Here, the $\nu^{-2/3}|\partial_x|^{2/3}$ weight on the nonzero modes compensates for the transient linear growth of the current density driven by magnetic stretching (see Proposition~\ref{prop:linear-growth}), whereas the $\nu^{-1/3}$ weight on the zero mode is dictated by the nonlinear coupling in Subsection~\ref{subsec:completion}.
\end{remark}

\subsection{Strategy of the proof of Theorem \ref{thm:main}}
We briefly summarize the main analytical steps in the proof of Theorem~\ref{thm:main}.

\textbf{Linear hypocoercivity and boundary cancellation.}
On the bounded channel $\Omega = \mathbb{T} \times [-1,1]$, we establish enhanced dissipation and time-integrated inviscid damping in physical space by adapting the hypocoercive framework of Bedrossian, He, Iyer, and Wang \cite{BHIW2025}. For each nonzero mode $k \neq 0$, let $\mathcal{G}_k$ be the homogeneous Dirichlet Green's function of $\Delta_k = \partial_y^2 - k^2$, and define the self-adjoint singular integral operator
$$
\mathcal{J}_k[f](y) = k\,\mathrm{p.v.}\int_{-1}^1 \frac{\mathcal{G}_k(y,z)}{2\ii(y-z)}f(z)\,dz.
$$
For $f \in \{\omega_k, j_k\}$, the energy $\mathcal{E}_k[f]$ combines the anisotropic norm $\|f\|_{L^2_y}^2 + c_\alpha \nu^{2/3}|k|^{-2/3}\|\partial_y f\|_{L^2_y}^2$, the classical hypocoercive cross term $\nu^{1/3}|k|^{-4/3}\mathrm{Re}\langle \partial_y f, \ii kf\rangle$, and the nonlocal inviscid-damping terms $\mathrm{Re}\langle f, \mathcal{J}_k[f]\rangle$ and $\nu^{2/3}|k|^{-2/3}\mathrm{Re}\langle \partial_y f, \mathcal{J}_k[\partial_y f]\rangle$.

While the vorticity and magnetic potential satisfy $\partial_y^2\omega_k|_{y=\pm 1} = \partial_y^2\phi_k|_{y=\pm 1} = 0$, the current density $j_k$ does not have vanishing second derivatives at the walls due to the linear stretching term $2\ii k\partial_y\phi_k$. Instead, evaluating the $j_k$-equation on $y=\pm 1$ yields the compatibility relation \eqref{tao13}, namely $\nu\partial_y^2 j_k = 2\ii k\partial_y\phi_k$. When computing the $\partial_y j_k$ energy estimate (see \eqref{tao44}), the boundary term generated by integrating the diffusion $\nu\Delta_k\partial_y j_k$ by parts cancels with the boundary term from the stretching term $-2\ii k\partial_y^2\phi_k$. In the high-order nonlocal term $\mathrm{Re}\langle \partial_y j_k, \mathcal{J}_k[\ii ky\partial_y j_k]\rangle$, the mismatch between $\partial_y\phi_k$ and $\Delta_k^{-1}\partial_y j_k$ is a harmonic function  $ H_k = \partial_y\phi_k - \Delta_k^{-1}\partial_y j_k$, whose Dirichlet energy is controlled by $\|j_k\|_{L^2_y}^2$ and  absorbed by enhanced dissipation and horizontal diffusion.

\textbf{Control of linear magnetic stretching.}
In the $\mathcal{E}_k[j_k]$ estimate, the linear stretching term $2\ii k\partial_y\phi_k$ produces the error
$$
\nu^{-1}|k|^2\|\phi_k\|_{L^2_y}^2 + \nu^{-1/3}|k|^{4/3}\|\partial_y\phi_k\|_{L^2_y}^2,
$$
which cannot be absorbed by $\mathcal{D}_k[j_k]$ alone. Introducing the rescaled potential $h_k = |k|^{2/3}\phi_k$, we rewrite this error as
$$
\nu^{-4/3}\Bigl(\nu^{1/3}|k|^{2/3}\|h_k\|_{L^2_y}^2 + \nu\|\partial_y h_k\|_{L^2_y}^2\Bigr) \lesssim \nu^{-4/3}\mathcal{D}_k[h_k],
$$
where $\mathcal{E}_k[h_k]$ and $\mathcal{D}_k[h_k]$ denote the truncated hypocoercive functionals for $h_k$ without the $\mathcal{J}_k$ terms (see \eqref{defE_h_k}--\eqref{defD_h_k}). Since $h_k|_{y=\pm 1} = \partial_y^2 h_k|_{y=\pm 1} = 0$, $h_k$ satisfies the standard advection-diffusion estimate. Defining the combined linear energy $\mathcal{E}_k[\omega_k] + \mathcal{E}_k[j_k] + 8C_L\nu^{-4/3}\mathcal{E}_k[h_k]$ absorbs the stretching error and closes the linear estimate for each $k \neq 0$.

\textbf{Nonlinear estimates and the $\nu^{1/2}$ threshold.}
To reflect the different decay rates of the zero and nonzero horizontal modes, we define the time-weighted energies $\mathcal{E}_{f,0}$ (weighted by $e^{2\delta_0\nu t}$) and $\mathcal{E}_{f,\neq}$ (weighted by $e^{2\delta_0\nu^{1/3}t}$) for $f \in \{\omega, j\}$, together with $\mathcal{E}_{\phi,0} = e^{2\delta_0\nu t}\|\partial_y\phi_0\|_{L^2_y}^2$ and $\mathcal{E}_{h,\neq}$. The nonlinear interactions are estimated by separating zero-mode and nonzero-mode projections, using a paraproduct decomposition into low-high ($\Omega_{LH}$) and high-low ($\Omega_{HL}$) frequency regions:
\begin{itemize}
	\item \emph{Cancellation of top-order derivatives in $(\omega_{\neq}, j_{\neq})$.} In the cross terms $\mathrm{Re}\langle \ii k\omega_k, \partial_y B_k[b,j]\rangle$ and $\mathrm{Re}\langle \ii kj_k, \partial_y B_k[b,\omega]\rangle$, when $\partial_y$ hits the high-frequency factor $\partial_x j_{k-\ell}$ or $\partial_x \omega_{k-\ell}$, a direct estimate would lose one derivative. We isolate the principal transport parts via a commutator argument in $|k|^{m-2/3} - |k-\ell|^{m-2/3}$ (see \eqref{tao287}). Upon summing the $\mathcal{E}_{\omega,\neq}$ and $\mathcal{E}_{j,\neq}$ estimates in \eqref{tao316}--\eqref{tao318}, the two principal terms combine into a perfect $y$-derivative; integrating by parts in $y$  places the derivative on $\partial_y\phi_{\neq}$  and closes the estimate without derivative loss. The nonlinear commutator $Q_k$ vanishes on $y=\pm 1$, allowing direct integration by parts in its $\partial_y$-energy and cross terms.
	
	\vskip .1in
	\item \emph{Scaling of the magnetic potential and zero modes.}
	The nonlinear forcing of the zero modes $(\omega_0,j_0)$
	arises from $(k,-k)$ interactions of nonzero modes, which
	carry the decay factor $e^{-2\delta_0\nu^{1/3}t}$.
	The corresponding nonlinear terms are bounded by
	$\nu^{-1/2}\mathcal{E}^{1/2}\mathcal{D}$.
	For the rescaled magnetic potential $h_k$, by suitably
	distributing the horizontal frequency weights and integrating
	by parts in $y$, we control the transport nonlinearity
	$|k|^{2/3}(u\cdot\nabla\phi)_k$ by
	$$
	\nu^{-1/2}\left(
	\mathcal{E}_{\omega}^{1/2}\mathcal{D}_{h,\neq}
	+\mathcal{E}_{h,\neq}^{1/2}
	\mathcal{D}_{h,\neq}^{1/2}
	\mathcal{D}_{\omega,\neq}^{1/2}
	\right)
	+\nu^{-1/6}\mathcal{E}_{\phi,0}^{1/2}
	\mathcal{D}_{h,\neq}^{1/2}
	\mathcal{D}_{\omega,\neq}^{1/2}.
	$$
	Moreover, balancing the nonlinear interactions between
	the zero and nonzero modes of the magnetic potential
	leads us to weight $\mathcal{E}_{\phi,0}$ by $\nu^{-2/3}$
	in the total energy
	$$
	\mathcal{E}_{\mathrm{total}}
	=\mathcal{E}_{\omega}+\mathcal{E}_{j}
	+A\nu^{-4/3}\mathcal{E}_{h,\neq}
	+\nu^{-2/3}\mathcal{E}_{\phi,0}.
	$$
	Combining the above estimates, we obtain
	$$
	\frac{d}{dt}\mathcal{E}_{\mathrm{total}}
	+\frac{1}{16}\mathcal{D}_{\mathrm{total}}
	\le C_*\nu^{-1/2}
	\mathcal{E}_{\mathrm{total}}^{1/2}
	\mathcal{D}_{\mathrm{total}},
	$$
which closes by a bootstrap argument under \eqref{thm:init} for sufficiently small $\varepsilon_0$.
\end{itemize}

\subsection{Organization of the paper}
The rest of the paper is organized as follows. Section~\ref{sec:linear} reviews the boundedness and commutator properties of the singular integral operator $\mathcal{J}_k$ and derives the linear hypocoercive energy estimates for $(\omega_k, j_k, h_k)$. Section~\ref{sec:prelim} defines the time-weighted energy and dissipation functionals and collects the weighted Sobolev and interpolation inequalities. Section~\ref{sec:nonlinear} establishes the nonlinear estimates for the zero and nonzero horizontal modes and completes the proof of Theorem~\ref{thm:main}.

\section{Linearized stability}\label{sec:linear}
In this section, we develop the linear hypocoercive estimates for each nonzero horizontal mode $k\neq 0$. To prepare for the nonlinear analysis in Section~\ref{sec:nonlinear}, we consider the linearized $(\omega_k, j_k, \phi_k)$ system driven by  compatible source terms $(F^\omega_k, F^j_k, \mathcal{R}_k)$:
\begin{align}\label{eq:linear-system}
\begin{cases}
\partial_t\omega_k+\ii ky\omega_k-\nu\Delta_k\omega_k=F^\omega_k,\\[1mm]
\partial_tj_k+ikyj_k+2\ii k\partial_y\phi_k-\nu\Delta_kj_k=F^j_k,\\[1mm]
\partial_t\phi_k+\ii ky\phi_k-\nu\Delta_k\phi_k=\mathcal{R}_k,
\end{cases}
\end{align}
where $\Delta_k\psi_k=\omega_k$, $\Delta_k\phi_k=j_k$, and $(\omega_k, j_k, \phi_k, \psi_k)$ vanish on the walls $y=\pm 1$ as in \eqref{tao11}.   Setting $(F^\omega_k, F^j_k, \mathcal{R}_k) = (0,0,0)$ recovers the homogeneous linearization of \eqref{tao10}.

We first recall the properties of the singular integral operator $\mathcal J_k$ and then derive the modewise energy estimates.

\subsection{Properties of the singular integral operator}
For each $k\neq 0$, let $\mathcal{G}_k(y,z)$ denote the Green's function for the Dirichlet operator $\Delta_k = \partial_y^2 - k^2$ on $[-1,1]$:
$$
\mathcal{G}_k(y,z)=-\frac1{k\sinh(2k)}
\begin{cases}
\sinh(k(1-z))\sinh(k(1+y)),& -1\le y\le z\le 1,\\
\sinh(k(1-y))\sinh(k(1+z)),& -1\le z\le y\le 1,
\end{cases}
$$
so that $\Delta_k^{-1}f(y)=\int_{-1}^1\mathcal{G}_k(y,z)f(z)\,dz$. Following Bedrossian, He, Iyer, and Wang \cite{BHIW2025}, we introduce
the singular integral operator
\begin{align}\label{tao23}
\mathcal{J}_k[f](y)=k\,\mathrm{p.v.}\int_{-1}^1
\frac{\mathcal{G}_k(y,z)}{2\ii(y-z)}f(z)\,dz,
\end{align}
where the principal value is taken in the $L_y^2$ sense.  The wall values of $\mathcal J_k[f]$ for $f\in H^1(-1,1)$ are justified below. Adopting the commutator convention $[\partial_y,\mathcal{J}_k]=\partial_y\mathcal{J}_k-\mathcal{J}_k\partial_y$, we summarize the boundedness, commutator, and symmetry properties of $\mathcal{J}_k$ in the following three lemmas.

\begin{lemma}[{\cite[Lemma 3.1]{BHIW2025}}]\label{lem:sio-bound}
There exists a universal constant $C_s\ge1$, independent of $k\neq0$, such that for all $f\in L^2(-1,1)$,
\begin{align}\label{eq:sio-bound}
\|\mathcal{J}_kf\|_{L_y^2}\le C_s\|f\|_{L_y^2}.
\end{align}
\end{lemma}

\begin{lemma}[{\cite[Lemmas 3.3-3.4]{BHIW2025}}]\label{lem:sio-commutator}
For any $f\in H^1(-1,1)$, one has $\mathcal{J}_kf\in H_0^1(-1,1)$ and
\begin{align}\label{tao25}
[\partial_y,\mathcal{J}_k]f=\zeta_kf,
\qquad
\zeta_k[f](y)=k\,\mathrm{p.v.}\int_{-1}^1
\frac{\mathcal{S}_k(y,z)}{2\ii(y-z)}f(z)\,dz,
\end{align}
where the symmetric kernel $ \mathcal S_k$ is given by
$$
\mathcal{S}_k(y,z)=(\partial_y+\partial_z)\mathcal{G}_k(y,z)
=\frac{\sinh(k(y+z))}{\sinh(2k)}.
$$
Moreover, enlarging the constant $C_s \ge 1$ if necessary, the operators $\mathcal{J}_k$ and $\zeta_k$ satisfy the uniform bounds
\begin{align}\label{tao26}
\|\mathcal{J}_k\|_{L_y^2\to L_y^2}\le C_s,
\qquad \|\zeta_k\|_{L_y^2\to L_y^2}\le C_s|k|.
\end{align}
\end{lemma}

\begin{lemma}[{\cite[Lemma 3.5]{BHIW2025}}]\label{lem:sio-symmetry}
For all $f,g\in L^2(-1,1)$, the operator $\mathcal{J}_k$ is self-adjoint on $L^2(-1,1)$ and satisfies
\begin{align}\label{eq:sio-symmetry}
\langle \mathcal{J}_kf,g\rangle=\langle f,\mathcal{J}_kg\rangle,
\qquad
\overline{\mathcal{J}_kf}=-\mathcal{J}_k\overline f = \mathcal{J}_{-k}\overline f.
\end{align}
In particular, the quadratic form $\langle f,\mathcal{J}_kf\rangle$ is real-valued.
\end{lemma}

\subsection{Hypocoercive energy functionals}\label{subsec:energies}
To capture enhanced dissipation and time-integrated inviscid damping simultaneously for each nonzero mode $k\neq 0$,
we combine the shear-induced mixed term with the operator $\mathcal J_k$ from \eqref{tao23}. For $f\in\{\omega_k,j_k\}$, we define the mode-by-mode energy functional

\begin{align}
\mathcal{E}_k[f] &= \|f\|^2_{L^2_y} + c_\alpha \nu^{2/3} |k|^{-2/3} \|\partial_y f\|^2_{L^2_y} + c_\beta \nu^{1/3} |k|^{-4/3} \mathrm{Re} \langle \partial_y f, \ii kf \rangle \nonumber\\
&\quad + c_\tau \mathrm{Re} \langle f, \mathcal{J}_k [f] \rangle + c_\tau c_\alpha\nu^{2/3} |k|^{-2/3} \mathrm{Re} \langle \partial_y f, \mathcal{J}_k [\partial_y f] \rangle, \label{tao28}
\end{align}
and the associated dissipation functional
\begin{align}
\mathcal{D}_k[f] &= \nu \|\nabla_k f\|^2_{L^2_y} + c_\alpha \nu^{5/3} |k|^{-2/3} \|\nabla_k\partial_y f\|^2_{L^2_y} + c_\beta \nu^{1/3} |k|^{2/3} \| f\|^2_{L^2_y} \nonumber\\
&\quad + c_\tau |k|^{2} \|\nabla_k\Delta_k^{-1} f\|^2_{L^2_y} + c_\tau c_\alpha \nu^{2/3} |k|^{4/3} \|\nabla_k \partial_y \Delta_k^{-1} f\|^2_{L^2_y}. \label{tao29}
\end{align}
Here, the first two terms in \eqref{tao29} come from the  viscosity and magnetic diffusivity in both directions, the third term represents the enhanced dissipation generated by the skew-symmetric cross term $\mathrm{Re}\langle \partial_y f, \ii kf\rangle$, and the last two terms provide time-integrated inviscid damping for the velocity and magnetic components via the singular integral operator $\mathcal{J}_k$.

The weight on the magnetic potential is suggested by the inviscid shear dynamics. Formally, in the absence of diffusion, $\phi_k(t,y)=e^{-\ii kty}\phi_{\mathrm{in},k}(y)$, and hence
\begin{align*}
\Delta_k\phi_k(t,y)=e^{-\ii kty}\bigl(j_{\mathrm{in},k}-2\ii kt\partial_y\phi_{\mathrm{in},k}-k^2t^2\phi_{\mathrm{in},k}\bigr).
\end{align*}
At the enhanced dissipation time $t\sim\nu^{-1/3}|k|^{-2/3}$, the quadratic term has size $\nu^{-2/3}|k|^{2/3}\phi_{\mathrm{in},k}$. This motivates the rescaling $h_k=|k|^{2/3}\phi_k$ and the energy weight $\nu^{-4/3}$ (see Proposition \ref{prop:linear-growth}).

Since the inviscid damping of the magnetic potential $\phi_k = \Delta_k^{-1}j_k$ is already controlled by the last two terms of $\mathcal{D}_k[j_k]$, the rescaled potential $h_k=|k|^{2/3}\phi_k$ only needs to supply enhanced dissipation to absorb the linear stretching error in the $j_k$-equation.
Accordingly, we define the truncated hypocoercive functionals for $h_k$ by
\begin{align}\label{defE_h_k}
\mathcal{E}_k[h_k] &= \|h_k\|^2_{L^2_y} + c_\alpha \nu^{2/3} |k|^{-2/3} \|\partial_y h_k\|^2_{L^2_y} + c_\beta \nu^{1/3} |k|^{-4/3} \mathrm{Re} \langle \partial_y h_k, \ii kh_k \rangle,\\
\mathcal{D}_k[h_k] &= \nu \|\nabla_k h_k\|^2_{L^2_y} + c_\alpha \nu^{5/3} |k|^{-2/3} \|\nabla_k\partial_y h_k\|^2_{L^2_y} + c_\beta \nu^{1/3} |k|^{2/3} \| h_k\|^2_{L^2_y}.\label{defD_h_k}
\end{align}

We fix the small positive parameters $(c_\alpha, c_\beta, c_\tau, \theta)$ in terms of the operator bound $C_s \ge 1$ from \eqref{tao26} as
\begin{align}
c_\alpha = \frac{c_\beta}{64}, \qquad c_\beta = \frac{1}{1024 C_s^2}, \qquad c_\tau = \frac{1}{64C_s},\qquad \theta = \frac{1}{64}. \label{tao30}
\end{align}
By the Cauchy--Schwarz inequality and the $L_y^2$-boundedness of $\mathcal{J}_k$ in \eqref{tao26}, this choice of parameters ensures that the cross terms in \eqref{tao28} and \eqref{defE_h_k} are perturbative. Consequently, for all $k\neq 0$ and $f\in\{\omega_k, j_k, h_k\}$, we have the uniform norm equivalence
\begin{align}
\mathcal{E}_k[f] \approx \|f\|^2_{L^2_y} + \nu^{2/3} |k|^{-2/3} \|\partial_y f\|^2_{L^2_y}. \label{tao31}
\end{align}

\subsection{Linear energy estimates}\label{subsec:linear-estimates}

We first consider the forced advection-diffusion equation:
\begin{align*}
\partial_t f + \ii k y f - \nu (\partial_y^2 - k^2) f = F.
\end{align*}
Following the hypocoercivity framework of Bedrossian et al. \cite{BHIW2025}, whenever $ f|_{y=\pm1} = \partial_y^2 f|_{y=\pm1}  = 0$,
the energy functional $\mathcal E_k[f]$ and dissipation rate $\mathcal D_k[f]$ defined in \eqref{tao28}--\eqref{tao29} satisfy the differential inequality
\begin{align}
\frac{d}{dt}\mathcal E_k[f]+\frac14\mathcal D_k[f]\le&2\mathrm{Re}\langle F,f+c_\tau\mathcal J_k f\rangle + 2c_\alpha\nu^{2/3}|k|^{-2/3}\mathrm{Re}\langle\partial_y F,\partial_y f+c_\tau\mathcal J_k\partial_y f\rangle\nonumber\\
&+c_\beta\nu^{1/3}|k|^{-4/3}\big(\mathrm{Re}\langle\ii kF,\partial_y f\rangle+\mathrm{Re}\langle\ii kf,\partial_y F\rangle\big).\label{tao35}
\end{align}

Unlike the vorticity $\omega_k$ and the magnetic potential $\phi_k$, the current density $j_k$ does not satisfy the homogeneous boundary condition $\partial_y^2 j_k|_{y=\pm 1} = 0$ due to \eqref{tao13}, and its evolution involves the linear stretching term $2\ii k\partial_y \phi_k$:
\begin{align}
\partial_t j_k + \ii k y j_k + 2 \ii k \partial_y \phi_k - \nu \Delta_k j_k = F^j_k. \label{tao38}
\end{align}
We therefore derive the energy estimates for $j_k$ directly. First, taking the $L_y^2$ inner product of \eqref{tao38} with $ j_k$, integrating by parts in $y$, and applying Young's inequality with $\theta > 0$, we obtain
\begin{align}\label{tao41}
\frac{1}{2} \frac{d}{dt} \|j_k\|_{L^2_y}^2 + \nu \|\nabla_k j_k\|_{L^2_y}^2 =& \mathrm{Re} \langle F^j_k, j_k \rangle - 2 \mathrm{Re} \langle \ii k \partial_y \phi_k, j_k \rangle\nn\\
 =& \mathrm{Re} \langle F^j_k, j_k \rangle + 2 \mathrm{Re} \langle \ii k \phi_k, \partial_y j_k \rangle \nonumber\\
\le& \mathrm{Re} \langle F^j_k, j_k \rangle + \theta \nu \|\partial_y j_k\|_{L^2_y}^2 + \frac{1}{\theta} \nu^{-1} |k|^2 \|\phi_k\|_{L^2_y}^2.
\end{align}

Second, to estimate the $\partial_y j_k$ component of the energy, we differentiate \eqref{tao38} with respect to $y$ and take the real inner product with $c_\alpha \nu^{{2}/{3}} |k|^{-{2}/{3}} \partial_y j_k$:
\begin{align}
&\frac{c_\alpha}{2} \frac{d}{dt} \left( \nu^{{2}/{3}} |k|^{-{2}/{3}} \|\partial_y j_k\|_{L^2_y}^2 \right)  \nn\\
&\quad= c_\alpha \nu^{{5}/{3}} |k|^{-{2}/{3}} \mathrm{Re} \langle \Delta_k \partial_y j_k, \partial_y j_k \rangle - c_\alpha \nu^{{2}/{3}} |k|^{-{2}/{3}} \mathrm{Re} \langle \ii k j_k, \partial_y j_k \rangle \nonumber\\
&\qquad + c_\alpha \nu^{{2}/{3}} |k|^{-{2}/{3}} \mathrm{Re} \langle \partial_y F^j_k, \partial_y j_k \rangle - 2 c_\alpha \nu^{{2}/{3}} |k|^{-{2}/{3}} \mathrm{Re} \langle \ii k \partial_y^2 \phi_k, \partial_y j_k \rangle. \label{tao42}
\end{align}
By Young's inequality, the second term is bounded by
\begin{align*}
\left| c_\alpha \nu^{{2}/{3}} |k|^{-{2}/{3}} \mathrm{Re} \langle \ii k j_k, \partial_y j_k \rangle \right| \le \frac{1}{16} c_\alpha \nu^{{1}/{3}} |k|^{{2}/{3}} \|j_k\|_{L^2_y}^2 + 4 c_\alpha \nu \|\partial_y j_k\|_{L^2_y}^2.
\end{align*}
When the diffusion and stretching terms are integrated by parts, their boundary contributions cancel by \eqref{tao13}:
\begin{align}
& c_\alpha \nu^{{5}/{3}} |k|^{-{2}/{3}} \mathrm{Re} \langle \Delta_k \partial_y j_k, \partial_y j_k \rangle - 2 c_\alpha \nu^{{2}/{3}} |k|^{-{2}/{3}} \mathrm{Re} \langle \ii k \partial_y^2 \phi_k, \partial_y j_k \rangle \nonumber\\
&\quad= -c_\alpha \nu^{{5}/{3}} |k|^{-{2}/{3}} \|\nabla_k \partial_y j_k\|_{L^2_y}^2 + c_\alpha \nu^{{5}/{3}} |k|^{-{2}/{3}} \mathrm{Re} \left( \partial_y^2 j_k \cdot \overline{\partial_y j_k} \right) \Big|_{y=-1}^{y=1} \nonumber\\
&\qquad + 2 c_\alpha \nu^{{2}/{3}} |k|^{-{2}/{3}} \mathrm{Re} \langle \ii k \partial_y \phi_k, \partial_y^2 j_k \rangle - 2 c_\alpha \nu^{{2}/{3}} |k|^{-{2}/{3}} \mathrm{Re} \left( \ii k \partial_y \phi_k \cdot \overline{\partial_y j_k} \right) \Big|_{y=-1}^{y=1} \nonumber\\
&\quad= -c_\alpha \nu^{{5}/{3}} |k|^{-{2}/{3}} \|\nabla_k \partial_y j_k\|_{L^2_y}^2 + 2 c_\alpha \nu^{{2}/{3}} |k|^{-{2}/{3}} \mathrm{Re} \langle \ii k \partial_y \phi_k, \partial_y^2 j_k \rangle. \label{tao44}
\end{align}
Combining \eqref{tao42}--\eqref{tao44} and applying Cauchy-Schwarz to the remaining stretching term yields
\begin{align}
&\frac{c_\alpha}{2} \frac{d}{dt} \left( \nu^{{2}/{3}} |k|^{-{2}/{3}} \|\partial_y j_k\|_{L^2_y}^2 \right) + c_\alpha \nu^{{5}/{3}} |k|^{-{2}/{3}} \|\nabla_k \partial_y j_k\|_{L^2_y}^2 \nonumber\\
&\quad\le \frac{1}{16} c_\alpha \nu^{{1}/{3}} |k|^{{2}/{3}} \|j_k\|_{L^2_y}^2 + 4 c_\alpha \nu \|\partial_y j_k\|_{L^2_y}^2 + c_\alpha \theta \nu^{{5}/{3}} |k|^{-{2}/{3}} \|\partial_y^2 j_k\|_{L^2_y}^2 \nonumber\\
&\qquad+ \frac{c_\alpha}{\theta} \nu^{-{1}/{3}} |k|^{{4}/{3}} \|\partial_y \phi_k\|_{L^2_y}^2
+ c_\alpha \nu^{{2}/{3}} |k|^{-{2}/{3}} \mathrm{Re} \langle \partial_y F^j_k, \partial_y j_k \rangle. \label{tao47}
\end{align}

Third, differentiating the mixed term gives
\begin{align}
& c_\beta \nu^{1/3} |k|^{-4/3}   \frac{d}{dt} \mathrm{Re} \langle \ii k j_k, \partial_y j_k \rangle \nonumber\\
&\quad= c_\beta \nu^{1/3} |k|^{-4/3}   \mathrm{Re} \langle \ii k (-\ii k y j_k + \nu \Delta_k j_k - 2 \ii k \partial_y \phi_k), \partial_y j_k \rangle \nonumber\\
&\qquad + c_\beta \nu^{1/3} |k|^{-4/3}   \mathrm{Re} \langle \ii k j_k, \partial_y (-\ii k y j_k + \nu \Delta_k j_k - 2 \ii k \partial_y \phi_k) \rangle \nonumber\\
&\qquad +   c_\beta \nu^{1/3} |k|^{-4/3} \mathrm{Re} \langle \ii k F^j_k, \partial_y j_k \rangle +  c_\beta \nu^{1/3} |k|^{-4/3} \mathrm{Re} \langle \ii k j_k, \partial_y F^j_k \rangle \nonumber\\
&\quad= 2c_\beta \nu^{1/3} |k|^{-4/3} \left( \mathrm{Re} \langle |k|^2 y j_k, \partial_y j_k \rangle + \nu \mathrm{Re} \langle \ii k \Delta_k j_k, \partial_y j_k \rangle \right)\nonumber\\
&\qquad + 2c_\beta \nu^{1/3} |k|^{-4/3} |k|^2 \mathrm{Re} \langle \partial_y \phi_k, \partial_y j_k \rangle - 2c_\beta \nu^{1/3} |k|^{-4/3} |k|^2 \mathrm{Re} \langle j_k, \partial_y^2 \phi_k \rangle \nonumber\\
&\qquad +   c_\beta \nu^{1/3} |k|^{-4/3} \mathrm{Re} \langle \ii k F^j_k, \partial_y j_k \rangle +   c_\beta \nu^{1/3} |k|^{-4/3} \mathrm{Re} \langle \ii k j_k, \partial_y F^j_k \rangle. \label{tao53}
\end{align}
Let us estimate each term on the right-hand side of \eqref{tao53}. A direct calculation gives the enhanced dissipation coercive term and the diffusive error bound
\begin{align*}
2c_\beta \nu^{1/3} |k|^{-4/3}   \mathrm{Re} \langle |k|^2 y j_k, \partial_y j_k \rangle&=-c_\beta\nu^{1/3}|k|^{2/3}\|j_k\|_{L_y^2}^2,\\
2 c_\beta \nu^{4/3} |k|^{-4/3} \mathrm{Re} \langle \ii k \Delta_k j_k, \partial_y j_k \rangle &\le 2 c_\beta \nu^{4/3} |k|^{-1/3} \|\nabla_k \partial_y j_k\|_{L^2_y}  \|\nabla_k j_k\|_{L^2_y}\\
&\le \frac14 c_\alpha \nu^{5/3} |k|^{-2/3} \|\nabla_k \partial_y j_k\|_{L^2_y}^2 + \frac{4c_\beta^2}{c_\alpha} \nu \|\nabla_k j_k\|_{L^2_y}^2.
\end{align*}
Using $j_k=(\partial_y^2-k^2)\phi_k$ and integrating by parts, the stretching terms in \eqref{tao53} give
\begin{align}
& 2 c_\beta \nu^{1/3} |k|^{-4/3} |k|^2 \mathrm{Re} \langle \partial_y \phi_k, \partial_y j_k \rangle - 2 c_\beta \nu^{1/3} |k|^{-4/3} |k|^2 \mathrm{Re} \langle j_k, \partial_y^2 \phi_k \rangle \nonumber\\
&\quad= - 4 c_\beta \nu^{1/3} |k|^{2/3} \mathrm{Re} \langle \partial_y^2 \phi_k, j_k \rangle \nonumber\\
&\quad= - 4 c_\beta \nu^{1/3} |k|^{2/3} \left( \|\partial_y^2 \phi_k\|_{L^2_y}^2 + |k|^2 \|\partial_y \phi_k\|_{L^2_y}^2 \right). \label{tao57}
\end{align}
Combining \eqref{tao53}--\eqref{tao57}, we obtain
\begin{align}
&c_\beta \nu^{1/3} |k|^{-4/3} \frac{d}{dt} \mathrm{Re} \langle \ii k j_k, \partial_y j_k \rangle + c_\beta \nu^{1/3} |k|^{2/3} \left(\| j_k\|_{L^2_y}^2 + 4\|\partial_y^2 \phi_k\|_{L^2_y}^2 + 4|k|^2 \|\partial_y \phi_k\|_{L^2_y}^2 \right)  \nonumber\\
&\quad \le \frac14 c_\alpha \nu^{5/3} |k|^{-2/3} \|\nabla_k \partial_y j_k\|_{L^2_y}^2 + \frac{4c_\beta^2}{c_\alpha} \nu \|\nabla_k j_k\|_{L^2_y}^2 \nonumber\\
&\qquad + c_\beta \nu^{1/3} |k|^{-4/3} \mathrm{Re} \langle \ii k F^j_k, \partial_y j_k \rangle + c_\beta \nu^{1/3} |k|^{-4/3} \mathrm{Re} \langle \ii k j_k, \partial_y F^j_k \rangle. \label{tao58}
\end{align}

Fourth, we evaluate the evolution of the nonlocal inviscid damping term involving $\mathcal{J}_k$. Since $\mathcal{J}_k$ is self-adjoint on $L^2_y$, we have
\begin{align}
c_\tau \frac{d}{dt} \mathrm{Re} \langle j_k, \mathcal{J}_k[j_k] \rangle &= 2 c_\tau \mathrm{Re} \langle \nu \Delta_k j_k - \ii k y j_k - 2 \ii k \partial_y \phi_k + F^j_k, \mathcal{J}_k[j_k] \rangle. \label{tao59}
\end{align}
Using the $L^2$-boundedness \eqref{tao26} and Young's inequality gives
\begin{align*}
2 \nu c_\tau \mathrm{Re} \langle \Delta_k j_k, \mathcal{J}_k[j_k] \rangle &= -2 \nu c_\tau \mathrm{Re} \langle\partial_y j_k,\partial_y\mathcal{J}_kj_k\rangle
-2 \nu c_\tau \mathrm{Re} k^2\langle j_k,\mathcal{J}_kj_k\rangle\\
&\le 4 C_sc_\tau \nu \|\nabla_k  j_k\|_{L^2_y}^2.
\end{align*}
For the transport term, symmetrizing the integrand in $(y,z)$ cancels the singular factor $(y-z)^{-1}$ against the kernel of $\mathcal{J}_k$ in \eqref{tao23}, yielding the inviscid damping dissipation:
\begin{align}
2 c_\tau \mathrm{Re} \langle -\ii k y j_k, \mathcal{J}_k[j_k] \rangle &= c_\tau \mathrm{Re} \left( -\ii k \int_{-1}^1 y j_k \overline{\mathcal{J}_k[j_k]} \,dy + \ii k \int_{-1}^1 y \overline{j_k} \mathcal{J}_k[j_k] \,dy \right) \nonumber\\
&=   c_\tau \frac{k^2}{2} \mathrm{Re} \int_{-1}^1 \int_{-1}^1 \mathcal{G}_k(y,z) \overline{j_k(y)} j_k(z) \,dz \,dy \nonumber\\
&= c_\tau \frac{k^2}{2} \mathrm{Re} \int_{-1}^1 \phi_k(y) \Delta_k \overline{\phi_k(y)} \,dy \nonumber\\
&= - \frac{k^2}{2} c_\tau \|\nabla_k \phi_k\|_{L^2_y}^2. \label{tao64}
\end{align}
Furthermore, the linear stretching term in \eqref{tao59} is controlled  as
\begin{align}
\left| - 4 c_\tau \mathrm{Re} \langle \ii k \partial_y \phi_k, \mathcal{J}_k[j_k] \rangle \right| &\le 4 c_\tau C_s |k| \|\partial_y \phi_k\|_{L^2_y} \|j_k\|_{L^2_y} \nonumber\\
&\le \theta c_\beta \nu^{1/3} |k|^{2/3} \|j_k\|_{L^2_y}^2 + \frac{4 c_\tau^2 C_s^2}{\theta c_\beta} \nu^{-1/3} |k|^{4/3} \|\partial_y \phi_k\|_{L^2_y}^2. \label{tao66}
\end{align}
Combining \eqref{tao59}--\eqref{tao66}, we conclude that
\begin{align}
& c_\tau \frac{d}{dt} \mathrm{Re} \langle j_k, \mathcal{J}_k[j_k] \rangle + \frac{k^2}{2} c_\tau \|\nabla_k \phi_k\|_{L^2_y}^2 \nonumber\\
&\quad\le  \theta c_\beta \nu^{1/3} |k|^{2/3} \|j_k\|_{L^2_y}^2 + \frac{4 c_\tau^2 C_s^2}{\theta c_\beta} \nu^{-1/3} |k|^{4/3} \|\partial_y \phi_k\|_{L^2_y}^2 \nonumber\\
&\qquad+ 4 C_sc_\tau \nu \|\nabla_k  j_k\|_{L^2_y}^2 + 2 c_\tau \mathrm{Re} \langle F^j_k, \mathcal{J}_k[j_k] \rangle. \label{tao67}
\end{align}
Fifth, we estimate the high-order nonlocal inviscid damping term involving $\partial_y j_k$. Differentiating \eqref{tao38} with respect to $y$ yields
\begin{align*}
\partial_t\partial_y j_k = (\nu \Delta_k - \ii k y) \partial_y j_k - \ii k j_k - 2 \ii k \partial_y^2 \phi_k + \partial_y F^j_k.
\end{align*}
Using the self-adjointness of $\mathcal{J}_k$, we compute the time derivative
\begin{align}
& c_\alpha c_\tau \nu^{2/3} |k|^{-2/3} \frac{d}{dt} \mathrm{Re} \langle \partial_y j_k, \mathcal{J}_k[\partial_y j_k] \rangle \nonumber\\
&\quad= 2 c_\alpha c_\tau \nu^{2/3} |k|^{-2/3} \Big( \mathrm{Re} \langle \partial_y j_k, \mathcal{J}_k[\nu \Delta_k \partial_y j_k] \rangle - \mathrm{Re} \langle \partial_y j_k, \mathcal{J}_k[\ii k y \partial_y j_k] \rangle \nonumber\\
&\qquad - \mathrm{Re} \langle \partial_y j_k, \mathcal{J}_k[\ii k j_k] \rangle - 2 \mathrm{Re} \langle \partial_y j_k, \mathcal{J}_k[\ii k \partial_y^2 \phi_k] \rangle + \mathrm{Re} \langle \partial_y j_k, \mathcal{J}_k[\partial_y F^j_k] \rangle \Big). \label{tao69}
\end{align}
Integrating by parts and using the operator bounds \eqref{tao26}, we have
\begin{align*}
& \left| 2 c_\alpha c_\tau \nu^{2/3} |k|^{-2/3} \mathrm{Re} \langle \partial_y j_k, \mathcal{J}_k[\nu \Delta_k \partial_y j_k] \rangle \right|\\
&\quad\le 2 c_\alpha c_\tau \nu^{5/3} |k|^{-2/3} \left( C_s \|\nabla_k \partial_y j_k\|_{L^2_y}^2 + \left| \mathrm{Re} \int_{-1}^1 [\partial_y, \mathcal{J}_k]\overline{\partial_y j_k} \cdot \partial_y^2 j_k \,dy \right| \right)\\
&\quad\le 4 C_s c_\alpha c_\tau \nu^{5/3} |k|^{-2/3} \|\nabla_k \partial_y j_k\|_{L^2_y}^2.
\end{align*}
Arguing as in \eqref{tao64} and symmetrizing the transport
term, we obtain
\begin{align*}
&-2c_\alpha c_\tau\nu^{2/3}|k|^{-2/3}
\mathrm{Re}\langle
\partial_y j_k,\mathcal{J}_k[\ii ky\partial_y j_k]\rangle\\
&\quad=
\frac12c_\alpha c_\tau\nu^{2/3}|k|^{4/3}
\mathrm{Re}\int_{-1}^1\int_{-1}^1
\mathcal{G}_k(y,z)\overline{\partial_yj_k(y)}
\partial_zj_k(z)\,dz\,dy\\
&\quad=
-\frac12c_\alpha c_\tau\nu^{2/3}|k|^{4/3}
\|\nabla_k\Delta_k^{-1}\partial_yj_k\|_{L^2_y}^2.
\end{align*}

To compare this term with the last dissipation in \eqref{tao29}, let
$$
 v_k=\Delta_k^{-1}\partial_yj_k,\qquad H_k=\partial_y\phi_k-v_k.
$$
Then $\Delta_k H_k=0$ and $v_k(\pm1)=0$. Integrating by parts gives
$$
 \langle\nabla_k v_k,\nabla_k H_k\rangle
 =[v_k\overline{\partial_yH_k}]_{-1}^{1}-\langle v_k,\Delta_k H_k\rangle=0.
$$
Consequently,
$$
 \|\nabla_k v_k\|_2^2=\|\nabla_k\partial_y\phi_k\|_2^2-\|\nabla_k H_k\|_2^2.
$$
The error is controlled by the current, since $\phi_k(\pm1)=0$ and
\begin{align*}
 \|\nabla_k H_k\|_2^2
 &\le\|\nabla_k\partial_y\phi_k\|_2^2 \le\|\partial_y^2\phi_k\|_2^2+2k^2\|\partial_y\phi_k\|_2^2+k^4\|\phi_k\|_2^2
 =\|j_k\|_2^2.
\end{align*}
Using $\nu^{2/3}|k|^{4/3}\le \nu^{1/3}|k|^{2/3}+\nu|k|^2$, we obtain
\begin{align*}
&-2c_\alpha c_\tau\nu^{2/3}|k|^{-2/3}
\mathrm{Re}\langle
\partial_yj_k,\mathcal{J}_k[\ii ky\partial_yj_k]\rangle\\
&\quad \le
-\frac12c_\alpha c_\tau\nu^{2/3}|k|^{4/3}
\|\nabla_k\partial_y\phi_k\|_{L^2_y}^2 +
\frac{c_\alpha c_\tau}{2c_\beta}
c_\beta\nu^{1/3}|k|^{2/3}\|j_k\|_{L^2_y}^2 +
\frac{c_\alpha c_\tau}{2}
\nu\|\nabla_kj_k\|_{L^2_y}^2.
\end{align*}
By \eqref{tao26} and Young's inequality, the third term is bounded by
\begin{align*}
\left| 2 c_\alpha c_\tau \nu^{2/3} |k|^{-2/3} \mathrm{Re} \langle \partial_y j_k, \mathcal{J}_k[\ii k j_k] \rangle \right| \le& 2 c_\alpha C_s c_\tau \nu^{2/3} |k|^{1/3} \|\partial_y j_k\|_{L^2_y} \|j_k\|_{L^2_y}\\
\le& \theta \nu \|\partial_y j_k\|_{L^2_y}^2 + \frac{C_s^2 c_\alpha^2 c_\tau^2}{\theta} \nu^{1/3} |k|^{2/3} \|j_k\|_{L^2_y}^2.
\end{align*}
For the linear stretching term, we exploit the self-adjointness of $\mathcal{J}_k$, integrate by parts in $y$ (noting that $\mathcal{J}_k[\partial_y j_k]$ vanishes on the boundary $y = \pm 1$), and apply \eqref{tao25}--\eqref{tao26}:
\begin{align}
& - 4 c_\alpha c_\tau \nu^{2/3} |k|^{-2/3} \mathrm{Re} \langle \partial_y j_k, \mathcal{J}_k[\ii k \partial_y^2 \phi_k] \rangle \nonumber\\
&\quad= - 4 c_\alpha c_\tau \nu^{2/3} |k|^{-2/3} \mathrm{Re} \langle \mathcal{J}_k[\partial_y j_k], \ii k \partial_y^2 \phi_k \rangle \nonumber\\
&\quad= 4 c_\alpha c_\tau \nu^{2/3} |k|^{-2/3} \mathrm{Re} \langle \ii k\partial_y \phi_k, \partial_y \mathcal{J}_k[\partial_y j_k] \rangle \nonumber\\
&\quad= 4 c_\alpha c_\tau \nu^{2/3} |k|^{-2/3} \mathrm{Re} \langle \ii k\partial_y \phi_k, \mathcal{J}_k[ \partial_y^2 j_k] + \zeta_k[ \partial_y j_k] \rangle \nonumber\\
&\quad \le 4 C_s c_\alpha c_\tau \nu^{2/3} |k|^{-2/3} |k| \|\partial_y \phi_k\|_{L^2_y} \left( \|\partial_y^2 j_k\|_{L^2_y} + |k| \|\partial_y j_k\|_{L^2_y} \right) \nonumber\\
&\quad \le \theta c_\alpha \nu^{5/3} |k|^{-2/3} \|\nabla_k \partial_y j_k\|_{L^2_y}^2 + \frac{8 C_s^2 c_\tau^2 c_\alpha}{\theta \nu^{1/3}} |k|^{4/3} \|\partial_y \phi_k\|_{L^2_y}^2. \label{tao73}
\end{align}
Combining \eqref{tao69}--\eqref{tao73}, we obtain
\begin{align}
& c_\alpha c_\tau \nu^{2/3} |k|^{-2/3} \frac{d}{dt} \mathrm{Re} \langle \partial_y j_k, \mathcal{J}_k[\partial_y j_k] \rangle + \frac{1}{2} c_\alpha c_\tau \nu^{2/3} |k|^{4/3} \|\nabla_k   \partial_y \phi_k\|_{L^2_y}^2 \nonumber\\
&\quad \le 4 C_s c_\alpha c_\tau \nu^{5/3} |k|^{-2/3} \|\nabla_k \partial_y j_k\|_{L^2_y}^2 + \theta c_\alpha \nu^{5/3} |k|^{-2/3} \|\nabla_k \partial_y j_k\|_{L^2_y}^2 + \theta \nu \|\partial_y j_k\|_{L^2_y}^2 \nonumber\\
&\qquad + \frac{8 C_s^2 c_\tau^2 c_\alpha}{\theta \nu^{1/3}} |k|^{4/3} \|\partial_y \phi_k\|_{L^2_y}^2 + \frac{c_\tau^2 C_s^2 c_\alpha^2}{\theta} \nu^{1/3} |k|^{2/3} \|j_k\|_{L^2_y}^2 + 2 c_\alpha c_\tau \nu^{2/3} |k|^{-2/3} \mathrm{Re} \langle \partial_y j_k, \mathcal{J}_k[\partial_y F^j_k] \rangle\nonumber\\
&\qquad +\frac{c_\alpha c_\tau}{2c_\beta}
c_\beta\nu^{1/3}|k|^{2/3}\|j_k\|_{L^2_y}^2 +
\frac{c_\alpha c_\tau}{2}
\nu\|\nabla_kj_k\|_{L^2_y}^2. \label{tao74}
\end{align}

\subsection{The rescaled magnetic potential}\label{subsec:linear-closure}

Summing twice \eqref{tao41}, twice \eqref{tao47}, and \eqref{tao58}, \eqref{tao67}, \eqref{tao74},
 and fixing $\theta > 0$ sufficiently small in view of \eqref{tao30}, we deduce that $\mathcal{E}_k[j_k]$ satisfies
\begin{align}
& \frac{d}{dt} \mathcal{E}_k[j_k] + \frac{1}{8} \mathcal{D}_k[j_k] + 4 c_\beta \nu^{1/3} |k|^{2/3} \left( \|\partial_y^2 \phi_k\|_{L^2_y}^2 + |k|^2 \|\partial_y \phi_k\|_{L^2_y}^2 \right) \nonumber\\
& \quad \le \text{source terms} + \frac{4}{\theta} \nu^{-1} |k|^2 \|\phi_k\|_{L^2_y}^2 + \frac{2c_\alpha}{\theta} \nu^{-1/3} |k|^{4/3} \|\partial_y \phi_k\|_{L^2_y}^2 \nonumber\\
& \qquad + \frac{4 c_\tau^2 C_s^2}{\theta c_\beta \nu^{1/3}} |k|^{4/3} \|\partial_y \phi_k\|_{L^2_y}^2 + \frac{8 C_s^2 c_\tau^2 c_\alpha}{\theta \nu^{1/3}} |k|^{4/3} \|\partial_y\phi_k\|_{L^2_y}^2. \label{tao76}
\end{align}
To absorb the linear stretching error terms on the right-hand side of \eqref{tao76}, we regroup the scaling factors in powers of $\nu$ and $|k|$ as follows:
\begin{align*}
&\frac{4}{\theta} \nu^{-1} |k|^2 \|\phi_k\|_{L^2_y}^2 + \frac{2c_\alpha}{\theta} \nu^{-1/3} |k|^{4/3} \|\partial_y \phi_k\|_{L^2_y}^2\\
 &\quad \le \frac{4}{\theta c_\beta} \nu^{-4/3} \left[ c_\beta \nu^{1/3} |k|^{2/3} \left( |k|^{4/3} \|\phi_k\|_{L^2_y}^2 \right) \right]+ \frac{2c_\alpha}{\theta} \nu^{-4/3} \left[ \nu |k|^{4/3} \|\partial_y \phi_k\|_{L^2_y}^2 \right],
\end{align*}
and
\begin{align*}
& \frac{4 c_\tau^2 C_s^2}{\theta c_\beta \nu^{1/3}} |k|^{4/3} \|\partial_y \phi_k\|_{L^2_y}^2 + \frac{8 C_s^2 c_\tau^2 c_\alpha}{\theta \nu^{1/3}} |k|^{4/3} \|\partial_y\phi_k\|_{L^2_y}^2\\
& \quad\le \left(\frac{4 C_s^2 c_\tau^2}{\theta c_\beta} + \frac{8 C_s^2 c_\tau^2 c_\alpha}{\theta}\right)\nu^{-4/3} \left[ \nu |k|^{4/3} \|\partial_y \phi_k\|_{L^2_y}^2 \right].
\end{align*}
Consequently, introducing the rescaled magnetic potential $h_k$ and the constant $C_L$ by
\begin{align*}
h_k = |k|^{2/3} \phi_k,\qquad C_L = \frac{4}{\theta c_\beta} +  \frac{2c_\alpha}{\theta}  + \frac{4 C_s^2 c_\tau^2}{\theta c_\beta} + \frac{8 C_s^2 c_\tau^2 c_\alpha}{\theta},
\end{align*}
we see from the definition of $\mathcal{D}_k[h_k]$ in \eqref{defD_h_k} that the right-hand side of \eqref{tao76} is bounded by
\begin{align}
\frac{d}{dt} \mathcal{E}_k[j_k] + \frac{1}{8} \mathcal{D}_k[j_k] \le \text{source terms} + C_L \nu^{-4/3} \mathcal{D}_k[h_k]. \label{tao80}
\end{align}

On the other hand, since the magnetic potential $\phi_k$ satisfies the advection-diffusion equation
\begin{align}
\partial_t \phi_k + \ii k y \phi_k - \nu \Delta_k \phi_k = \mathcal{R}_k, \label{tao84}
\end{align}
multiplying \eqref{tao84} by $|k|^{2/3}$ shows that $h_k$ obeys
\begin{align*}
\partial_t h_k + \ii k y h_k - \nu \Delta_k h_k = |k|^{2/3} \mathcal{R}_k.
\end{align*}
Note that on the walls $y = \pm 1$, we have $h_k = 0$ and $\partial_y^2 h_k = |k|^{2/3}(\partial_y^2 - k^2)\phi_k = |k|^{2/3} j_k = 0$. Therefore, applying the  hypocoercive estimate \eqref{tao35} (with $c_\tau=0$) to  $h_k$ gives
\begin{align}
\frac{d}{dt} \mathcal{E}_k[h_k] + \frac{1}{4} \mathcal{D}_k[h_k] \le \text{source terms}. \label{tao86}
\end{align}
We now define the total mode-by-mode energy  $\mathcal{E}_{k,\mathrm{total}}$ and  dissipation $\mathcal{D}_{k,\mathrm{total}}$ by
\begin{align*}
\mathcal{E}_{k,\mathrm{total}} &= \mathcal{E}_k[\omega_k] + \mathcal{E}_k[j_k] + 8 C_L \nu^{-4/3} \mathcal{E}_k[h_k],\\
\mathcal{D}_{k,\mathrm{total}} &= \mathcal{D}_k[\omega_k] + \mathcal{D}_k[j_k] + 8 C_L \nu^{-4/3} \mathcal{D}_k[h_k].
\end{align*}
Combining \eqref{tao35} (for $\omega_k$), \eqref{tao80}, and \eqref{tao86}, we obtain the closed linear energy inequality
\begin{align*}
\frac{d}{dt} \mathcal{E}_{k,\mathrm{total}} + \frac{1}{8} \mathcal{D}_{k,\mathrm{total}} \le \text{source terms}, \qquad \forall k \neq 0.
\end{align*}

\subsection{Linear transient growth of the current}
For a nonzero mode, write
$$
\|f\|_{X_k}^2=\|f\|_{L_y^2}^2+\nu^{2/3}|k|^{-2/3}\|\partial_y f\|_{L_y^2}^2.
$$
\begin{proposition}\label{prop:linear-growth}
Let $0<\nu\le1$, $k\ne0$, and let $(j_k,\phi_k)$ solve the homogeneous linear system \eqref{eq:linear-system} with the stated boundary conditions and compatible data, $j_k=\Delta_k\phi_k$. There are constants $c,C>0$, independent of $\nu,k,t$, such that
\begin{align}\label{eq:linear-current-upper}
\|j_k(t)\|_{X_k}
&\le C e^{-c\nu^{1/3}|k|^{2/3}t}
\bigl(\|j_{\mathrm{in},k}\|_{X_k}+\nu^{-2/3}|k|^{2/3}\|\phi_{\mathrm{in},k}\|_{X_k}\bigr).
\end{align}
Moreover,
\begin{align}\label{eq:linear-polynomial-upper}
\|j_k(t)\|_{L_y^2}&\le e^{-\nu k^2t}\bigl(\|j_{\mathrm{in},k}\|_{L_y^2}+2|k|t\|\partial_y\phi_{\mathrm{in},k}\|_{L_y^2}
+k^2t^2\|\phi_{\mathrm{in},k}\|_{L_y^2}\bigr).
\end{align}
\end{proposition}
\begin{proof}
Set  $A_L=8\max\{1,C_L\}$. By \eqref{tao80} and \eqref{tao86}, with the sources set to zero,
\begin{align*}
\frac{d}{dt}\bigl(\mathcal E_k[j_k]+A_L\nu^{-4/3}\mathcal E_k[h_k]\bigr)
+\frac18\bigl(\mathcal D_k[j_k]+A_L\nu^{-4/3}\mathcal D_k[h_k]\bigr)\le0.
\end{align*}
The first and third terms of each dissipation and \eqref{tao31} give $\mathcal D_k[f]\gtrsim \nu^{1/3}|k|^{2/3} \mathcal E_k[f]$ for $f=j_k,h_k$.  Gronwall's inequality, the norm equivalence \eqref{tao31}, and $h_k=|k|^{2/3}\phi_k$ yield \eqref{eq:linear-current-upper}.

For the second estimate, the magnetic potential equation gives $\|\phi_k(t)\|_2\le e^{-\nu k^2t}\|\phi_{\mathrm{in},k}\|_2$. Its $y$-derivative solves
$$
(\partial_t+\ii ky-\nu\Delta_k)\partial_y\phi_k=-\ii k\phi_k,
\qquad \partial_y^2\phi_k|_{y=\pm1}=0.
$$
The $L^2$ estimate with boundary condition gives
$$
\frac{d}{dt}\bigl(e^{\nu k^2t}\|\partial_y\phi_k\|_2\bigr)
\le |k|\|\phi_{\mathrm{in},k}\|_2.
$$
The same estimate for the Dirichlet current equation gives
$$
\frac{d}{dt}\bigl(e^{\nu k^2t}\|j_k\|_2\bigr)
\le 2|k|e^{\nu k^2t}\|\partial_y\phi_k\|_2.
$$
Integrating them successively proves \eqref{eq:linear-polynomial-upper}.
\end{proof}

\section{Preliminary lemmas}\label{sec:prelim}
We introduce the weighted energies before collecting the Sobolev, interpolation, and elliptic inequalities used in Section~\ref{sec:nonlinear}.

\subsection{Weighted energy and dissipation functionals}
For the nonlinear estimates, we decompose the dissipation into five components. For $f\in\{\omega,j\}$ and $k\neq0$, set
\begin{align*}
\mathrm{Dis}_{f,1} =& \nu \|\nabla_k f_k\|_{L^2_y}^2, &\quad \mathrm{Dis}_{f,2} =& c_\alpha \nu^{5/3} |k|^{-2/3} \|\nabla_k \partial_y f_k\|_{L^2_y}^2,\quad\mathrm{Dis}_{f,3} = c_\beta \nu^{1/3} |k|^{2/3} \|f_k\|_{L^2_y}^2\\
\mathrm{Dis}_{f,4} =& c_\tau |k|^2 \|\nabla_k \Delta_k^{-1} f_k\|_{L^2_y}^2,&\quad
\mathrm{Dis}_{f,5} =& c_\alpha c_\tau \nu^{2/3} |k|^{4/3} \|\nabla_k \partial_y \Delta_k^{-1}  f_k\|_{L^2_y}^2.
\end{align*}
Fixing a Sobolev regularity index $ m>2/3$ and a decay parameter $\delta_0 > 0$, we define the zero-mode and nonzero-mode energy functionals for $f \in \{\omega, j\}$ by
\begin{align*}
\mathcal{E}_{f,0} &= e^{2 \delta_0 \nu t} \|f_0\|_{L^2_y}^2 + c_\alpha e^{2 \delta_0 \nu t} \nu^{2/3} \|\partial_y f_0\|_{L^2_y}^2,\qquad
\mathcal{E}_{f,\neq} = \sum_{k \neq 0} e^{2 \delta_0 \nu^{1/3} t} |k|^{2m} \mathcal{E}_k[f_k],
\end{align*}
along with the corresponding dissipation functionals
\begin{align*}
\mathcal{D}_{f,0} &= e^{2 \delta_0 \nu t} \nu \|\partial_y f_0\|_{L^2_y}^2 + c_\alpha e^{2 \delta_0 \nu t}\nu^{5/3} \|\partial_y^2 f_0\|_{L^2_y}^2,\\
\mathcal{D}_{f,\neq} &= e^{2 \delta_0 \nu^{1/3} t} \sum_{j=1}^5 \sum_{k \neq 0} |k|^{2m} \mathrm{Dis}_{f,j}, \quad\hbox{with}\quad \mathcal{D}_{f,i} = e^{2 \delta_0 \nu^{1/3} t} \sum_{k \neq 0} |k|^{2m} \mathrm{Dis}_{f,i},
\end{align*}
and we write $\mathcal{E}_f = \mathcal{E}_{f,0} + \mathcal{E}_{f,\neq}$ and $\mathcal{D}_f = \mathcal{D}_{f,0} + \mathcal{D}_{f,\neq}$.

For $h_k=|k|^{2/3}\phi_k$, let $\mathrm{Dis}_{h,i}$, $i=1,2,3$, denote the three terms in \eqref{defD_h_k}, in the order written.
Accordingly, we define the magnetic potential energy and dissipation functionals by
\begin{align*}
\mathcal{E}_{\phi,0} &= e^{2 \delta_0 \nu t} \|\partial_y \phi_0\|_{L^2_y}^2, \qquad \mathcal{E}_{h,\neq} = \sum_{k \neq 0} e^{2 \delta_0 \nu^{1/3} t} |k|^{2m} \mathcal{E}_k[h_k],\\
\mathcal{D}_{\phi,0} &= \nu e^{2 \delta_0 \nu t} \|\partial_y^2 \phi_0\|_{L^2_y}^2, \qquad \mathcal{D}_{h,\neq} = e^{2 \delta_0 \nu^{1/3} t} \sum_{j=1}^3 \sum_{k \neq 0} |k|^{2m} \mathrm{Dis}_{h,j},\\
\mathcal D_{h,i} &=e^{2\delta_0\nu^{1/3}t}
\sum_{k\neq0}|k|^{2m}\mathrm{Dis}_{h,i}\quad(i=1,2,3).
\end{align*}

\subsection{Weighted inequalities}
The first three lemmas are the corresponding scalar estimates from \cite{BHIW2025}, applied separately to $(\omega,\psi)$ and $(j,\phi)$. All inequalities are understood at a fixed time $t\ge0$.

\begin{lemma}[ Lemma 5.1 of \cite{BHIW2025}]\label{lem:aux1}
	The zero-mode stream functions $(\psi_0, \phi_0)$ satisfy the $L^\infty_y$ bounds
	\begin{align*}
	\|\partial_y (\psi_0, \phi_0)\|_{L^\infty_y} &\lesssim \left(\mathcal{E}_{\omega,0}^{1/2} + \mathcal{E}_{j,0}^{1/2}\right) e^{-\delta_0 \nu t},\\
	\|\partial_y^{2} (\psi_0, \phi_0)\|_{L^\infty_y} &\lesssim \nu^{-1/6} \left(\mathcal{E}_{\omega,0}^{1/2} + \mathcal{E}_{j,0}^{1/2}\right) e^{-\delta_0 \nu t}.
	\end{align*}
\end{lemma}

\begin{lemma}[Lemma 5.2  of \cite{BHIW2025}]\label{lem:aux2}
	For the nonzero modes $(\omega_k, j_k)_{k\neq 0}$, the following interpolated dissipation bounds hold:
	\begin{align*}
	\sum_{k \neq 0} |k|^{2m+1} \|(\omega_k,j_k)\|_{L^2_y}^2 &\lesssim \nu^{-1/2} e^{-2\delta_0 \nu^{1/3} t} \left( \mathcal{D}_{\omega,3}^{3/4} \mathcal{D}_{\omega,1}^{1/4} + \mathcal{D}_{j,3}^{3/4} \mathcal{D}_{j,1}^{1/4} \right),\\
	\sum_{k \neq 0} |k|^{2m+{4}/{3}} \|(\omega_k,j_k)\|_{L^2_y}^2 &\lesssim \nu^{-2/3} e^{-2\delta_0 \nu^{1/3} t} \left( \mathcal{D}_{\omega,1}^{1/2} \mathcal{D}_{\omega,3}^{1/2} + \mathcal{D}_{j,1}^{1/2} \mathcal{D}_{j,3}^{1/2} \right).
	\end{align*}
\end{lemma}
The same bounds hold for $h$, with $\mathcal D_{h,1}$ and $\mathcal D_{h,3}$ in place of the corresponding dissipations for $\omega$ and $j$.

\begin{lemma}[ Lemma 5.3 of \cite{BHIW2025}]\label{lem:aux3}
	For $m > {2}/{3}$, the nonzero modes of the stream functions $(\psi_k, \phi_k)$ and $(\omega_k, j_k)$ satisfy
	\begin{align}
	\sum_{k \neq 0} |k|^{2m+3} \|(\psi_k, \phi_k)\|_{L^\infty_y}^2 &\lesssim (\mathcal{D}_{\omega,4} + \mathcal{D}_{j,4}) e^{-2\delta_0 \nu^{1/3} t}, \label{tao183}\\
	\sum_{k \neq 0} |k|^{2m+{7}/{3}} \|\partial_y (\psi_k, \phi_k)\|_{L^\infty_y}^2 &\lesssim \nu^{-2/3} (\mathcal{D}_{\omega,5} + \mathcal{D}_{j,5}) e^{-2\delta_0 \nu^{1/3} t}.
	\end{align}
\end{lemma}

\begin{lemma}\label{lem:aux4}
	For $m>2/3$, the following weighted inequalities hold:
	\begin{align}
	\sum_{k \neq 0} |k| \|(\psi_k, \phi_k)\|_{L^\infty_y} &\lesssim (\mathcal{D}_{\omega,4}^{1/2} + \mathcal{D}_{j,4}^{1/2}) e^{-\delta_0 \nu^{1/3} t},\label{tao184}\\
	\sum_{k \neq 0} |k|^{2m+{4}/{3}} \|\partial_y (\psi_k, \phi_k)\|_{L^\infty_y}^2 &\lesssim \nu^{-1/6} \left( \mathcal{D}_{\omega,3}^{1/2} \mathcal{D}_{\omega,4}^{1/2} + \mathcal{D}_{j,3}^{1/2} \mathcal{D}_{j,4}^{1/2} \right) e^{-2\delta_0 \nu^{1/3} t},\label{tao185}\\
	\sum_{k \neq 0} |k|^{2m+1} \|\partial_y (\psi_k, \phi_k)\|_{L^\infty_y}^2 &\lesssim (\mathcal{E}_{\omega,\neq} + \mathcal{E}_{j,\neq}) e^{-2\delta_0 \nu^{1/3} t},\label{tao186}\\
	\sum_{k \neq 0} \|(\omega_k,j_k)\|_{L^\infty_y} &\lesssim \nu^{-1/6} \left(\mathcal{E}_{j,\neq}^{1/2} + \mathcal{E}_{\omega,\neq}^{1/2}\right) e^{-\delta_0 \nu^{1/3} t}.\label{tao188}
	\end{align}
\end{lemma}

\begin{proof}
 By Cauchy-Schwarz in $k$ (for $m > 0$), \eqref{tao183}  implies \eqref{tao184}:
\begin{align*}
\sum_{k \neq 0} |k| \|(\psi_k, \phi_k)\|_{L^\infty_y} \le \sum_{k \neq 0} \left( |k|^{m+{3}/{2}} \|(\psi_k, \phi_k)\|_{L^\infty_y} \right) |k|^{-m-{1}/{2}} \lesssim (\mathcal{D}_{\omega,4}^{1/2} + \mathcal{D}_{j,4}^{1/2}) e^{-\delta_0 \nu^{1/3} t}.
\end{align*}
Similarly, using $\|\partial_y(\psi_k, \phi_k)\|_{L^\infty_y}^2 \lesssim \|\partial_y(\psi_k, \phi_k)\|_{L^2_y} \|(\omega_k, j_k)\|_{L^2_y}$ and Cauchy-Schwarz, we obtain \eqref{tao185} and \eqref{tao186}:
\begin{align*}
\sum_{k \neq 0} |k|^{2m+{4}/{3}} \|\partial_y(\psi_k, \phi_k)\|_{L^\infty_y}^2 &\lesssim \sum_{k \neq 0} \left(|k|^{m+1} \|\partial_y(\psi_k, \phi_k)\|_{L^2_y}\right) \left( |k|^{m+{1}/{3}} \|(\omega_k, j_k)\|_{L^2_y} \right)\\
&\lesssim \nu^{-1/6} \left( \mathcal{D}_{\omega,3}^{1/2} \mathcal{D}_{\omega,4}^{1/2} + \mathcal{D}_{j,3}^{1/2} \mathcal{D}_{j,4}^{1/2} \right) e^{-2\delta_0 \nu^{1/3} t},
\end{align*}
and
\begin{align*}
\sum_{k \neq 0} |k|^{2m+1} \|\partial_y(\psi_k, \phi_k)\|_{L^\infty_y}^2 &\lesssim \sum_{k \neq 0} |k|^{2m} \|(\omega_k, j_k)\|_{L^2_y}^2
\lesssim (\mathcal{E}_{\omega,\neq} + \mathcal{E}_{j,\neq}) e^{-2\delta_0 \nu^{1/3} t}.
\end{align*}
Finally, for $m > {2}/{3}$, applying the Sobolev embedding $\|(\omega_k, j_k)\|_{L^\infty_y} \lesssim \|(\omega_k, j_k)\|_{L^2_y}^{1/2} \|(\partial_y \omega_k, \partial_y j_k)\|_{L^2_y}^{1/2}$ and H\"older's inequality in $k$ yields \eqref{tao188}:
\begin{align*}
\sum_{k \neq 0} \|(\omega_k, j_k)\|_{L^\infty_y} &\lesssim \sum_{k \neq 0} |k|^{-m+{1}/{6}} \left( |k|^{m} \|(\omega_k, j_k)\|_{L^2_y} \right)^{{1}/{2}} \left( |k|^{m-{1}/{3}} \|(\partial_y \omega_k, \partial_y j_k)\|_{L^2_y} \right)^{{1}/{2}}\\
&\lesssim \nu^{-1/6} \left( \mathcal{E}_{\omega,\neq}^{1/2} + \mathcal{E}_{j,\neq}^{1/2} \right) e^{-\delta_0 \nu^{1/3} t}.
\end{align*}
Consequently, we complete the proof of Lemma \ref{lem:aux4}.

\end{proof}

\section{Nonlinear stability}\label{sec:nonlinear}
Fix $m>2/3$. We work with  solutions satisfying \eqref{tao11} and \eqref{eq:wall-second}; the estimates below are uniform in time.  We distinguish the two constants used to control the derivatives of the time weights. For $f=\omega,j$, Poincar\'e's inequality for $f_0$ with zero boundary values and for $\partial_y f_0$ with zero mean gives
$$
 \tfrac12\mathcal D_{f,0}\ge c_P\nu\mathcal E_{f,0},
$$
since $\pi^2/8>1$ on $(-1,1)$. For $f=\omega,j,h$, fix a common $C_0\ge1$ such that
$$
 \nu^{1/3}\mathcal E_{f,\neq}\le C_0\mathcal D_{f,\neq}.
$$
Indeed, by \eqref{tao31} the undifferentiated part is controlled by the third dissipation, and the differentiated part by the first, since $|k|\ge1$.

Notice that for any divergence-free vector field $\boldsymbol{u} = \nabla^\perp \psi$, the horizontal Fourier modes of the nonlinear transport term take the convolution form
\begin{align*}
(\boldsymbol{u} \cdot \nabla \omega)_k = (\nabla^\perp \psi \cdot \nabla \omega)_k = \sum_{\ell \in \mathbb{Z}} \left(\nabla^\perp_{k-\ell} \psi_{k-\ell} \cdot \nabla_\ell \omega_\ell\right).
\end{align*}

\subsection{Zero-mode estimates}\label{subsec:zero}
Taking horizontal averages in \eqref{tao10} gives
\begin{align}
\partial_t \omega_0 - \nu \partial_y^2 \omega_0 &= -(\nabla^\perp \psi \cdot \nabla \omega)_0 + (\nabla^\perp \phi \cdot \nabla j)_0, \label{tao106}\\
\partial_t j_0 - \nu \partial_y^2 j_0 &= -(\nabla^\perp \psi \cdot \nabla j)_0 + (\nabla^\perp \phi \cdot \nabla \omega)_0 - Q_0, \label{tao107}\\
\partial_t \phi_0 - \nu \partial_y^2 \phi_0 &= -(u\cdot\nabla\phi)_0, \label{tao108}
\end{align}
supplemented with the homogeneous Dirichlet boundary conditions
\begin{align*}
\omega_0|_{y=\pm 1} =j_0|_{y=\pm 1} = \phi_0|_{y=\pm 1} = 0.
\end{align*}

\begin{lemma}\label{lem:omega0}
There exists a constant $C>0$, independent of $\nu$ and $t$, such that the zero-mode vorticity energy $\mathcal{E}_{\omega,0}$ satisfies
\begin{align*}
&\frac{d}{dt} \mathcal{E}_{\omega,0} + \frac{1}{2} \mathcal{D}_{\omega,0} + ( c_P  \nu - 2\delta_0 \nu) \mathcal{E}_{\omega,0}\le C \nu^{-1/2} \mathcal{E}_{\omega}^{1/2} \mathcal{D}_{\omega} + C \nu^{-1/2} \mathcal{E}_{j,\neq}^{1/2} \mathcal{D}_{\omega}^{1/2} \mathcal{D}_{j}^{1/2}.
\end{align*}
\end{lemma}

\begin{proof}
Differentiating $\mathcal{E}_{\omega,0}$ in time along \eqref{tao106}, we write
\begin{align}
\frac{d}{dt} \mathcal{E}_{\omega,0} &= \mathcal{L}_{\omega,0} + \mathcal{N}_{\omega,0} + 2\delta_0\nu \mathcal{E}_{\omega,0}, \label{tao111}
\end{align}
where the linear diffusive part $\mathcal{L}_{\omega,0}$ and the nonlinear interaction part $\mathcal{N}_{\omega,0}$ are given by
\begin{align*}
\mathcal{L}_{\omega,0} =& 2e^{2\delta_0 \nu t} \nu \mathrm{Re} \langle \partial_y^2 \omega_0, \omega_0 \rangle + 2c_\alpha e^{2\delta_0 \nu t} \nu^{5/3} \mathrm{Re} \langle \partial_y^3 \omega_0, \partial_y \omega_0 \rangle,\\
\mathcal{N}_{\omega,0} =& -2e^{2\delta_0 \nu t} \mathrm{Re} \langle (\nabla^\perp \psi \cdot \nabla \omega)_0, \omega_0 \rangle + 2e^{2\delta_0 \nu t} \mathrm{Re} \langle (\nabla^\perp \phi \cdot \nabla j)_0, \omega_0 \rangle\\
& - 2c_\alpha e^{2\delta_0 \nu t} \nu^{2/3} \mathrm{Re} \langle \partial_y (\nabla^\perp \psi \cdot \nabla \omega)_0, \partial_y \omega_0 \rangle + 2c_\alpha e^{2\delta_0 \nu t} \nu^{2/3} \mathrm{Re} \langle \partial_y (\nabla^\perp \phi \cdot \nabla j)_0, \partial_y \omega_0 \rangle\\
\triangleq& \sum_{i=1}^4 \mathcal{N}_{\omega,0}^{(i)}.
\end{align*}
Observe that on the walls $y = \pm 1$, the nonlinear terms on the right-hand side of \eqref{tao106} vanish because $\psi_k = \omega_k = \phi_k = j_k = 0$ on $y = \pm 1$; hence $\partial_y^2 \omega_0|_{y=\pm 1} = 0$. Integrating by parts in $\mathcal{L}_{\omega,0}$ without boundary contributions and applying the Poincar\'e inequality $\|\omega_0\|_{L^2_y} \le \|\partial_y \omega_0\|_{L^2_y} \le \|\partial_y^2 \omega_0\|_{L^2_y}$, we obtain
\begin{align*}
\mathcal{L}_{\omega,0} &= -2e^{2\delta_0 \nu t} \nu \|\partial_y \omega_0\|_{L^2_y}^2 - 2c_\alpha e^{2\delta_0 \nu t} \nu^{5/3} \|\partial_y^2 \omega_0\|_{L^2_y}^2\\
&\le -\frac{1}{2} \mathcal{D}_{\omega,0} -  c_P  \nu \mathcal{E}_{\omega,0}.
\end{align*}
To treat the Lorentz force terms $\mathcal{N}_{\omega,0}^{(2)}$ and $\mathcal{N}_{\omega,0}^{(4)}$, we use the divergence-free structure to rewrite $(\nabla^\perp \phi \cdot \nabla j)_0$ in conservative form:
\begin{align}
\mathcal{N}_{\omega,0}^{(2)} &= - 2e^{2\delta_0 \nu t} \mathrm{Re} \Big\langle \sum_{k \neq 0} \partial_y \phi_k (\ii k j_{-k}), \omega_0 \Big\rangle - 2e^{2\delta_0 \nu t} \mathrm{Re} \Big\langle \sum_{k \neq 0} \ii k \phi_k \partial_y j_{-k}, \omega_0 \Big\rangle \nonumber\\
&= -2e^{2\delta_0 \nu t} \mathrm{Re} \Big\langle \partial_y \Big( \sum_{k \neq 0} \ii k \phi_k j_{-k} \Big), \omega_0 \Big\rangle, \label{tao117}
\end{align}
and similarly,
\begin{align*}
\mathcal{N}_{\omega,0}^{(4)} = -2c_\alpha e^{2\delta_0 \nu t} \nu^{2/3} \mathrm{Re} \Big\langle \partial_y^2 \Big( \sum_{k \neq 0} \ii k \phi_k j_{-k} \Big), \partial_y \omega_0 \Big\rangle.
\end{align*}
Integrating by parts in \eqref{tao117} and applying the Gagliardo-Nirenberg inequality
\begin{align}\label{gn}
\|\phi_k\|_{L^\infty_y} \lesssim \|\phi_k\|_{L^2_y}^{1/2} \|\partial_y \phi_k\|_{L^2_y}^{1/2} \le |k|^{-1/2} \|\nabla_k \phi_k\|_{L^2_y},
\end{align}
 together with Cauchy-Schwarz in $k$ (since $m>2/3$ and $\delta_0 \nu t \le \delta_0 \nu^{1/3} t$), we find
\begin{align*}
\mathcal{N}_{\omega,0}^{(2)} =& 2e^{2\delta_0 \nu t} \mathrm{Re} \Big\langle \sum_{k\neq 0} \ii k \phi_k j_{-k}, \partial_y \omega_0 \Big\rangle
\le 2 e^{2\delta_0 \nu t} \|\partial_y \omega_0\|_{L^2_y} \sum_{k\neq 0} |k| \|\phi_k\|_{L^\infty_y} \|j_{-k}\|_{L^2_y}\\
\lesssim& e^{\delta_0 \nu t} \nu^{-1/2} \mathcal{D}_{\omega,0}^{1/2} \sum_{k\neq 0} |k| \|\phi_k\|_{L^2_y}^{1/2} \|\partial_y \phi_k\|_{L^2_y}^{1/2} \|j_{-k}\|_{L^2_y}\\
\lesssim& \nu^{-1/2} \mathcal{D}_{\omega,0}^{1/2} \left( \sum_{k\neq 0} e^{2\delta_0 \nu^{1/3} t} |k|^{2m} |k|^2 \|\nabla_k \phi_k\|_{L^2_y}^2 \right)^{1/2} \left( \sum_{k\neq 0} e^{2\delta_0 \nu^{1/3} t} |k|^{2m} \|j_{-k}\|_{L^2_y}^2 \right)^{1/2}\\
\lesssim& \nu^{-1/2} \mathcal{E}_{j,\neq}^{1/2} \mathcal{D}_{\omega,0}^{1/2} \mathcal{D}_{j,4}^{1/2}.
\end{align*}

Next, for $\mathcal{N}_{\omega,0}^{(4)}$, we integrate by parts once  and apply the product rule:
\begin{align*}
\mathcal{N}_{\omega,0}^{(4)} &= -2c_\alpha e^{2\delta_0 \nu t} \nu^{2/3} \mathrm{Re} \Big\langle \partial_y^2 \Big( \sum_{k\neq 0} \ii k \phi_k j_{-k} \Big), \partial_y \omega_0 \Big\rangle\\
&= 2c_\alpha e^{2\delta_0 \nu t} \nu^{2/3} \mathrm{Re} \Big\langle \partial_y \Big( \sum_{k\neq 0} \ii k \phi_k j_{-k} \Big), \partial_y^2 \omega_0 \Big\rangle\\
&= 2c_\alpha e^{2\delta_0 \nu t} \nu^{2/3} \mathrm{Re} \Big\langle \sum_{k\neq 0} \ii k \partial_y \phi_k j_{-k}, \partial_y^2 \omega_0 \Big\rangle + 2c_\alpha e^{2\delta_0 \nu t} \nu^{2/3} \mathrm{Re} \Big\langle \sum_{k\neq 0} \ii k \phi_k \partial_y j_{-k}, \partial_y^2 \omega_0 \Big\rangle\\
&\triangleq \mathcal{N}_{\omega,0}^{(4,1)} + \mathcal{N}_{\omega,0}^{(4,2)}.
\end{align*}
Using the inequality $\|\partial_y \phi_k\|_{L^\infty_y} \lesssim \|\partial_y \phi_k\|_{L^2_y}^{1/2} \|\partial_y^2 \phi_k\|_{L^2_y}^{1/2}$ and the  elliptic bound
$$|k|\|\partial_y \phi_k\|_{L^2_y} + \|\partial_y^2 \phi_k\|_{L^2_y} \lesssim \|j_k\|_{L^2_y},$$
 we estimate $\mathcal{N}_{\omega,0}^{(4,1)}$ by
\begin{align*}
\mathcal{N}_{\omega,0}^{(4,1)} &\lesssim \nu^{2/3} e^{2\delta_0 \nu t} \|\partial_y^2 \omega_0\|_{L^2_y} \sum_{k\neq 0} |k| \|\partial_y \phi_k\|_{L^2_y}^{1/2} \|\partial_y^2 \phi_k\|_{L^2_y}^{1/2} \|j_{-k}\|_{L^2_y}\\
&\lesssim \nu^{-1/6} \mathcal{D}_{\omega,0}^{1/2} e^{\delta_0 \nu t} \sum_{k\neq 0} |k|^{1/2} \|j_k\|_{L^2_y} \|j_{-k}\|_{L^2_y}\\
&\lesssim \nu^{-1/3} \mathcal{D}_{\omega,0}^{1/2} \mathcal{D}_{j,3}^{1/2} \mathcal{E}_{j,\neq}^{1/2}.
\end{align*}
Finally, for $\mathcal{N}_{\omega,0}^{(4,2)}$, we use \eqref{gn} once again to deduce
\begin{align}
\mathcal{N}_{\omega,0}^{(4,2)} &\lesssim \nu^{2/3} e^{2\delta_0 \nu t} \|\partial_y^2 \omega_0\|_{L^2_y} \sum_{k\neq 0} |k| \|\phi_k\|_{L^2_y}^{1/2} \|\partial_y \phi_k\|_{L^2_y}^{1/2} \|\partial_y j_{-k}\|_{L^2_y} \nonumber\\
&\lesssim \nu^{-1/6} \mathcal{D}_{\omega,0}^{1/2} e^{\delta_0 \nu t} \sum_{k\neq 0} |k|^{1/2} \|\nabla_k \phi_k\|_{L^2_y} \|\partial_y j_{-k}\|_{L^2_y} \nonumber\\
&\lesssim \nu^{-1/2} \mathcal{D}_{\omega,0}^{1/2} \mathcal{D}_{j,4}^{1/2} \mathcal{E}_{j,\neq}^{1/2}. \label{tao132}
\end{align}
For $ \mathcal{N}_{\omega,0}^{(1)}$ and $ \mathcal{N}_{\omega,0}^{(3)}$, 	by the divergence-free condition, the nonlinear
	transport term can be rewritten as
	$$
	(\boldsymbol{u}\cdot\nabla\omega)_0
	=-\partial_y\Big(
	\sum_{k\neq 0}\ii k\psi_k\omega_{-k}
	\Big).
	$$
	Hence, the estimates of $\mathcal{N}_{\omega,0}^{(1)}$
	and $\mathcal{N}_{\omega,0}^{(3)}$ are analogous to
	those of $\mathcal{N}_{\omega,0}^{(2)}$ and
	$\mathcal{N}_{\omega,0}^{(4)}$ given below, respectively,
	with $(\phi_k,j_k)$ replaced by $(\psi_k,\omega_k)$. We obtain
	\begin{align*}
	|\mathcal{N}_{\omega,0}^{(1)}|
	&\lesssim \nu^{-1/2}
	\mathcal{E}_{\omega,\neq}^{1/2}
	\mathcal{D}_{\omega,0}^{1/2}
	\mathcal{D}_{\omega,4}^{1/2},\\
	|\mathcal{N}_{\omega,0}^{(3)}|
	&\lesssim
	\mathcal{E}_{\omega,\neq}^{1/2}
	\mathcal{D}_{\omega,0}^{1/2}
	\left(
	\nu^{-1/3}\mathcal{D}_{\omega,3}^{1/2}
	+\nu^{-1/2}\mathcal{D}_{\omega,4}^{1/2}
	\right).
	\end{align*}
	Consequently, for $0<\nu\leq 1$, we have
\begin{align*}
\mathcal{N}_{\omega,0}^{(1)}
+\mathcal{N}_{\omega,0}^{(3)}
\lesssim \nu^{-1/2}
\mathcal{E}_{\omega}^{1/2}
\mathcal{D}_{\omega}.
\end{align*}
Combining the estimates of $ \mathcal{N}_{\omega,0}^{(1)}$--$\mathcal{N}_{\omega,0}^{(4)}$ completes the proof of Lemma \ref{lem:omega0}.
\end{proof}

Having bounded the zero-mode vorticity energy $\mathcal{E}_{\omega,0}$, we next derive the similar estimate for the zero-mode current density energy $\mathcal{E}_{j,0}$.
\begin{lemma}\label{lem:j0}
There exists a constant $C>0$, independent of $\nu$ and $t$, such that the zero-mode current density energy $\mathcal{E}_{j,0}$ satisfies
\begin{align*}
& \frac{d}{dt} \mathcal{E}_{j,0} + \frac{1}{2} \mathcal{D}_{j,0} + ( c_P  \nu - 2\delta_0 \nu) \mathcal{E}_{j,0}\le C \nu^{-1/2} \mathcal{E}_{\omega,\neq}^{1/2} \mathcal{D}_{j} + C \nu^{-1/2} \mathcal{E}_{j}^{1/2} \mathcal{D}_{j}^{1/2} \mathcal{D}_{\omega}^{1/2}.
\end{align*}
\end{lemma}

\begin{proof}
Differentiating $\mathcal{E}_{j,0}$ in time along \eqref{tao107}, we have
\begin{align}
\frac{d}{dt} \mathcal{E}_{j,0} = \mathcal{L}_{j,0} + \mathcal{N}_{j,0} + 2\delta_0\nu \mathcal{E}_{j,0}, \label{tao134}
\end{align}
where the linear diffusive part $\mathcal{L}_{j,0}$ and the nonlinear contribution $\mathcal{N}_{j,0}$ are defined by
\begin{align*}
\mathcal{L}_{j,0} &= 2e^{2\delta_0 \nu t} \nu \mathrm{Re} \langle \partial_y^2 j_0, j_0 \rangle + 2c_\alpha e^{2\delta_0 \nu t} \nu^{5/3} \mathrm{Re} \langle \partial_y^3 j_0, \partial_y j_0 \rangle,
\end{align*}
and
\begin{align*}
\mathcal{N}_{j,0} =& -2e^{2\delta_0 \nu t} \mathrm{Re} \langle (\nabla^\perp \psi \cdot \nabla j)_0, j_0 \rangle + 2e^{2\delta_0 \nu t} \mathrm{Re} \langle (\nabla^\perp \phi \cdot \nabla \omega)_0, j_0 \rangle\\
& - 2c_\alpha e^{2\delta_0 \nu t} \nu^{2/3} \mathrm{Re} \langle \partial_y (\nabla^\perp \psi \cdot \nabla j)_0, \partial_y j_0 \rangle + 2c_\alpha e^{2\delta_0 \nu t} \nu^{2/3} \mathrm{Re} \langle \partial_y (\nabla^\perp \phi \cdot \nabla \omega)_0, \partial_y j_0 \rangle\\
& - 2e^{2\delta_0 \nu t} \mathrm{Re} \langle Q_0, j_0 \rangle - 2c_\alpha e^{2\delta_0 \nu t} \nu^{2/3} \mathrm{Re} \langle \partial_y Q_0, \partial_y j_0 \rangle\\
\triangleq& \sum_{i=1}^6 \mathcal{N}_{j,0}^{(i)}.
\end{align*}
Note that, by \eqref{tao4} and $u^2=b^2=0$ on $y=\pm1$,
we have
$\partial_x b^2+\partial_y b^1
=\partial_x u^2+\partial_y u^1=0$ on the boundary,
which implies that $Q|_{y=\pm1}=0$.
The transport terms also vanish on the boundary.
Taking $k=0$ in \eqref{tao13}, we obtain
$\partial_y^2 j_0|_{y=\pm1}=0$. Arguing as in Lemma \ref{lem:omega0}, we integrate by parts and apply the Poincar\'e inequality to obtain
\begin{align*}
\mathcal{L}_{j,0} &= -2e^{2\delta_0 \nu t} \nu \|\partial_y j_0\|_{L^2_y}^2 - 2c_\alpha e^{2\delta_0 \nu t} \nu^{5/3} \|\partial_y^2 j_0\|_{L^2_y}^2
\le -\frac{1}{2} \mathcal{D}_{j,0} -  c_P  \nu \mathcal{E}_{j,0}.
\end{align*}
Moreover, the transport terms $\mathcal{N}_{j,0}^{(1)}$ through $\mathcal{N}_{j,0}^{(4)}$ enjoy the same divergence-free structure as those in Lemma \ref{lem:omega0} and satisfy
\begin{align*}
\sum_{i=1}^4 \mathcal{N}_{j,0}^{(i)} &\lesssim \nu^{-1/2} \mathcal{E}_{j,\neq}^{1/2} \mathcal{D}_{j}^{1/2} \mathcal{D}_{\omega}^{1/2} + \nu^{-1/2} \mathcal{E}_{\omega,\neq}^{1/2} \mathcal{D}_{j}.
\end{align*}

It remains to estimate $\mathcal{N}_{j,0}^{(5)}$ and $\mathcal{N}_{j,0}^{(6)}$, which arise from the commutator term
\begin{align}
Q = -2\partial_x u^1(\partial_x b^2 + \partial_y b^1) + 2\partial_x b^1(\partial_x u^2 + \partial_y u^1). \label{tao141}
\end{align}
Expressing $(\boldsymbol{u},\boldsymbol{b})$ in terms of the stream functions $(\psi,\phi)$, we write the zero mode $Q_0$ as
\begin{align}
Q_0 &= 2 \sum_{k\neq 0} \ii k \partial_y \psi_{-k} \cdot \left(\ii k (-\ii k \phi_{k}) + \partial_y^2 \phi_{k}\right) - 2 \sum_{k\neq 0} \ii k \partial_y \phi_{-k} \cdot \left(\ii k (-\ii k \psi_{k}) + \partial_y^2 \psi_{k}\right) \nonumber\\
&= 2 \sum_{k\neq 0} \ii k \partial_y \psi_{-k} \cdot (\partial_y^2 + k^2) \phi_{k} - 2 \sum_{k\neq 0} \ii k \partial_y \phi_{-k} \cdot (\partial_y^2 + k^2) \psi_k. \label{tao142}
\end{align}
Accordingly, we decompose $\mathcal{N}_{j,0}^{(5)}$ into two symmetric parts:
\begin{align*}
\mathcal{N}_{j,0}^{(5)} =& -2e^{2\delta_0 \nu t} \mathrm{Re} \langle Q_0, j_0 \rangle\\
=& -4 e^{2\delta_0 \nu t} \mathrm{Re} \Big\langle \sum_{k\neq 0} \ii k \partial_y \psi_{-k} (\partial_y^2 + k^2) \phi_k, j_0 \Big\rangle+ 4 e^{2\delta_0 \nu t} \mathrm{Re} \Big\langle \sum_{k\neq 0} \ii k \partial_y \phi_{-k} (\partial_y^2 + k^2) \psi_k, j_0 \Big\rangle\\
\triangleq& \mathcal{N}_{j,0}^{(5,1)} + \mathcal{N}_{j,0}^{(5,2)}.
\end{align*}
The Dirichlet elliptic estimates and one-dimensional interpolation imply
\begin{align*}
\|(\partial_y^2+k^2)\psi_k\|_{L^2_y}&\le\|\omega_k\|_{L^2_y},\qquad
|k|\|\partial_y\phi_k\|_{L^\infty_y}\lesssim |k|^{1/2}\|j_k\|_{L^2_y},
\end{align*}
and the same inequalities with $(\psi,\omega)$ and $(\phi,j)$ interchanged. The second inequality follows from the zero mean of $\partial_y\phi_k$ and $|k|\|\partial_y\phi_k\|_2+\|\partial_y^2\phi_k\|_2\lesssim\|j_k\|_2$. Thus, by \eqref{tao142},
\begin{align*}
\|Q_0\|_{L^2_y}&\lesssim\sum_{k\ne0}|k|^{1/2}\|\omega_k\|_{L^2_y}\|j_{-k}\|_{L^2_y}
\lesssim e^{-2\delta_0\nu^{1/3}t}\nu^{-1/3}\mathcal D_{\omega,3}^{1/2}\mathcal D_{j,3}^{1/2}.
\end{align*}
Consequently,
\begin{align*}
|\mathcal N_{j,0}^{(5)}|&\lesssim \nu^{-1/3}\mathcal E_{j,0}^{1/2}\mathcal D_{\omega,3}^{1/2}\mathcal D_{j,3}^{1/2}.
\end{align*}
For the differentiated term, $Q_0=0$ on the walls, so we integrate by parts rather than differentiate $Q_0$. Using the same convolution bound, with one factor estimated in energy and one in enhanced dissipation, gives
\begin{align*}
|\mathcal N_{j,0}^{(6)}|&=2c_\alpha e^{2\delta_0\nu t}\nu^{2/3}|\mathrm{Re}\langle Q_0,\partial_y^2j_0\rangle|\\
&\lesssim\nu^{-1/6}e^{\delta_0\nu t}\mathcal D_{j,0}^{1/2}\|Q_0\|_2\\
&\lesssim\nu^{-1/3}\mathcal E_{j,\neq}^{1/2}\mathcal D_{\omega,3}^{1/2}\mathcal D_{j,0}^{1/2}.
\end{align*}
Here $|k|^{1/2}\le |k|^m|k|^{m+1/3}$, and $\nu\le1$. In particular,
\begin{align}\label{tao164}
|\mathcal N_{j,0}^{(5)}|+|\mathcal N_{j,0}^{(6)}|\lesssim\nu^{-1/2}\mathcal E_j^{1/2}\mathcal D_j^{1/2}\mathcal D_\omega^{1/2}.
\end{align}
Combining \eqref{tao134}--\eqref{tao164} completes the proof of Lemma \ref{lem:j0}.
\end{proof}

Finally, to complete the zero-mode analysis, we turn to the magnetic potential energy $\mathcal{E}_{\phi,0}$. Differentiating the zero-mode potential equation \eqref{tao108} with respect to $y$ yields
\begin{align}
\partial_t\partial_y\phi_0-\nu\partial_y^3\phi_0
&= -\partial_y(u\cdot\nabla\phi)_0. \label{tao144}
\end{align}
Testing \eqref{tao144} against $\partial_y\phi_0$ and exploiting the integrated inviscid damping of the nonzero modes on the right-hand side leads to the following estimate.
\begin{lemma}\label{lem:phi0}
For $0<\delta_0\leq1/2$, the zero-mode magnetic potential satisfies
\begin{align}
\frac12\frac{d}{dt}\mathcal E_{\phi,0}+\frac12\mathcal D_{\phi,0}
\leq C\nu^{-1/6}\mathcal E_{\phi,0}^{1/2}
\bigl(\mathcal D_{\omega,3}^{1/2}\mathcal D_{j,4}^{1/2}
     +\mathcal D_{j,3}^{1/2}\mathcal D_{\omega,4}^{1/2}\bigr). \label{tao145}
\end{align}
\end{lemma}
\begin{proof}
The diffusion produces no boundary contribution because
$\partial_y^2\phi_0=j_0=0$ at $y=\pm1$. Set
\begin{align*}
\mathcal N_0^u&=-e^{2\delta_0\nu t}
 \operatorname{Re}\langle\partial_y(u\cdot\nabla\phi)_0,\partial_y\phi_0\rangle.
\end{align*}
Testing \eqref{tao144} against $e^{2\delta_0\nu t}\partial_y\phi_0$ yields
\begin{align}
\frac12\frac{d}{dt}\mathcal E_{\phi,0}+\mathcal D_{\phi,0}
=\delta_0\nu\mathcal E_{\phi,0}+ \mathcal N_0^u. \label{rev:phi0_energy}
\end{align}
The Fourier expansion of the nonlinear forcing is
\begin{align*}
(u\cdot\nabla\phi)_0
&=-\partial_y\sum_{k\neq0}\ii k\psi_k\phi_{-k},\\
-\partial_y(u\cdot\nabla\phi)_0
&=\sum_{k\neq0}\ii k\bigl(\partial_y^2\psi_k\,\phi_{-k}
 +2\partial_y\psi_k\,\partial_y\phi_{-k}
 +\psi_k\,\partial_y^2\phi_{-k}\bigr).
\end{align*}
For the first and third products, the Dirichlet elliptic estimates and the one-dimensional Sobolev inequality give
\begin{align*}
|k|\,\|\partial_y^2\psi_k\|_{L^2_y}\|\phi_{-k}\|_{L^\infty_y}
&\lesssim |k|^{1/2}\|\omega_k\|_{L^2_y}\|\nabla_k\phi_{-k}\|_{L^2_y},\\
|k|\,\|\psi_k\|_{L^\infty_y}\|\partial_y^2\phi_{-k}\|_{L^2_y}
&\lesssim |k|^{1/2}\|\nabla_k\psi_k\|_{L^2_y}\|j_{-k}\|_{L^2_y}.
\end{align*}
For the middle product, we use
$$
\|\partial_y\psi_k\|_{L^\infty_y}
\lesssim\|\partial_y\psi_k\|_{L^2_y}^{1/2}
          \|\partial_y^2\psi_k\|_{L^2_y}^{1/2}
\lesssim |k|^{-1/2}\|\omega_k\|_{L^2_y}.
$$
The first inequality applies since $\partial_y\psi_k$ has zero mean in $y$. Consequently,
$$
|k|\|\partial_y\psi_k\|_{L^\infty_y}\|\partial_y\phi_{-k}\|_{L^2_y}
\lesssim |k|^{1/2}\|\omega_k\|_{L^2_y}\|\nabla_k\phi_{-k}\|_{L^2_y}.
$$
These three bounds and Cauchy--Schwarz in $k$ imply
\begin{align}
|\mathcal N_0^u|
&\lesssim e^{2\delta_0\nu t}\|\partial_y\phi_0\|_{L^2_y}
 \sum_{k\neq0}|k|^{1/2}
 \bigl(\|\omega_k\|_{L^2_y}\|\nabla_k\phi_{-k}\|_{L^2_y}
       +\|j_{-k}\|_{L^2_y}\|\nabla_k\psi_k\|_{L^2_y}\bigr) \nonumber\\
&\lesssim\nu^{-1/6}\mathcal E_{\phi,0}^{1/2}
 \bigl(\mathcal D_{\omega,3}^{1/2}\mathcal D_{j,4}^{1/2}
       +\mathcal D_{j,3}^{1/2}\mathcal D_{\omega,4}^{1/2}\bigr). \label{tao149}
\end{align}
Since $\phi_0$ vanishes on both walls, $\partial_y\phi_0$ has zero mean. Poincar\'e's inequality gives $\nu\mathcal E_{\phi,0}\le\mathcal D_{\phi,0}$. For $\delta_0\le1/2$, we may thus absorb $\delta_0\nu\mathcal E_{\phi,0}$ into half of $\mathcal D_{\phi,0}$ in \eqref{rev:phi0_energy}. Multiplying by two and using \eqref{tao149} proves \eqref{tao145}.
\end{proof}

\subsection{Nonzero-mode estimates}\label{subsec:nonzero}
We now estimate the nonzero horizontal modes in three consecutive lemmas for the vorticity energy $\mathcal{E}_{\omega,\neq}$, the current energy $\mathcal{E}_{j,\neq}$, and the rescaled magnetic potential energy $\mathcal{E}_{h,\neq}$ with $h=|\partial_x|^{2/3}\phi_{\neq}$. Because the Lorentz stretching terms lose a derivative when treated separately, we retain the principal top-order cross terms  in the $\mathcal{E}_{\omega,\neq}$ and $\mathcal{E}_{j,\neq}$ bounds so that they cancel upon summation in Subsection~\ref{subsec:completion}. We begin with the nonzero vorticity modes.
\begin{lemma}\label{lem:omega-neq}
For $m>2/3$, the nonzero vorticity modes satisfy
\begin{align}
\frac{d}{dt} \mathcal{E}_{\omega,\neq} + \left( \frac{1}{8} - 2 C_0 \delta_0 \right) \mathcal{D}_{\omega,\neq}
\le& 2 c_\beta e^{2\delta_0 \nu^{1/3} t} \nu^{1/3} \mathrm{Re}\left\langle |\partial_x|^{m-{2}/{3}}\partial_x \omega_{\neq}, \partial_y \phi_{\neq} \cdot |\partial_x|^{m-{2}/{3}} \partial_x\partial_y j_{\neq} \right\rangle \nonumber\\
&+ C \nu^{-1/2} \mathcal{E}_{j}^{1/2} \mathcal{D}_{\omega}^{1/2} \mathcal{D}_j^{1/2} + C \nu^{-1/2} \mathcal{E}_{\omega}^{1/2} \mathcal{D}_j + C \nu^{-1/2} \mathcal{E}_{\omega}^{1/2} \mathcal{D}_\omega. \label{tao302}
\end{align}
\end{lemma}

\begin{proof}
Differentiating $\mathcal{E}_{\omega,\neq}$ in time along the vorticity equation in \eqref{tao10}, we decompose its evolution into linear and nonlinear parts:
\begin{align}
\frac{d}{dt}\mathcal{E}_{\omega,\neq} = e^{2\delta_0 \nu^{1/3} t} \sum_{k \neq 0} |k|^{2m} \frac{d}{dt}\mathcal{E}_k[\omega_k] + 2\delta_0\nu^{1/3} \mathcal{E}_{\omega,\neq} \triangleq \mathcal{L}_{\omega,\neq} + \mathcal{N}_{\omega,\neq} + 2\delta_0\nu^{1/3} \mathcal{E}_{\omega,\neq}. \label{tao168}
\end{align}
Here, writing $\mathcal{L}_{\omega,k} = \nu \Delta_k \omega_k - \ii ky\omega_k$, the linear contribution $\mathcal{L}_{\omega,\neq}$ takes the form
\begin{align}
\mathcal{L}_{\omega,\neq} =& 2e^{2\delta_0 \nu^{1/3} t} \sum_{k \neq 0} |k|^{2m} \mathrm{Re}\langle \omega_k, \mathcal{L}_{\omega,k}\rangle + 2c_\tau e^{2\delta_0 \nu^{1/3} t} \sum_{k \neq 0} |k|^{2m} \mathrm{Re}\langle \omega_k, \mathcal{J}_k[\mathcal{L}_{\omega,k}] \rangle \nonumber\\
& + 2c_\alpha e^{2\delta_0 \nu^{1/3} t} \nu^{2/3} \sum_{k \neq 0} |k|^{2m-{2}/{3}} \mathrm{Re}\langle \partial_y \omega_k, \partial_y \mathcal{L}_{\omega,k} \rangle \nonumber\\
&+ 2c_\alpha c_\tau e^{2\delta_0 \nu^{1/3} t} \nu^{2/3} \sum_{k \neq 0} |k|^{2m-{2}/{3}} \mathrm{Re}\langle \partial_y \omega_k, \mathcal{J}_k[\partial_y\mathcal{L}_{\omega,k}] \rangle \nonumber\\
&+ c_\beta e^{2\delta_0 \nu^{1/3} t} \nu^{1/3} \sum_{k \neq 0} |k|^{2m-{4}/{3}} \left[ \mathrm{Re}\langle \ii k \omega_k, \partial_y \mathcal{L}_{\omega,k} \rangle + \mathrm{Re}\langle \ii k \mathcal{L}_{\omega,k},\partial_y \omega_k \rangle \right], \label{tao169}
\end{align}
and the nonlinear contribution $\mathcal{N}_{\omega,\neq}$ is obtained by replacing $\mathcal{L}_{\omega,k}$ in \eqref{tao169} with the nonlinear forcing $\mathcal{N}_{\omega,k} = -(u\cdot\nabla\omega)_k + (b\cdot\nabla j)_k$.
Proceeding as in the derivation of \eqref{tao80},
but without the linear stretching term, and using
the boundary conditions
$\omega_k|_{y=\pm1} =\partial_y^2\omega_k|_{y=\pm1}=0$,
we deduce that
$$
	\mathcal{L}_{\omega,\neq}
	\leq -\frac{1}{8}\mathcal{D}_{\omega,\neq}.
$$
This, together with \eqref{tao31} and $|k|\geq 1$ for $k\neq 0$, yields
\begin{align}
\mathcal{L}_{\omega,\neq}
+2\delta_0\nu^{1/3}\mathcal{E}_{\omega,\neq}
\leq
-\left(\frac{1}{8}-2C_0\delta_0\right)
\mathcal{D}_{\omega,\neq}.
\label{tao172}
\end{align}
To organize the nonlinear terms in $\mathcal{N}_{\omega,\neq}$, for any divergence-free vector field $v$ and scalar function $g$, we introduce the bilinear transport notation
\begin{align}
B_k[v,g] = (v \cdot \nabla g)_k. \label{tao173}
\end{align}
With this notation, $\mathcal{N}_{\omega,\neq}$ splits naturally into the hydrodynamic transport part $\mathcal{N}_{\omega,u,\omega}$ and the Lorentz force part $\mathcal{N}_{\omega,b,j}$:
\begin{align}\label{tao174}
\mathcal{N}_{\omega,\neq} =& - 2e^{2\delta_0 \nu^{1/3} t} \sum_{k \neq 0} |k|^{2m} \mathrm{Re}\langle \omega_k, B_k[u,\omega] \rangle - 2c_\tau e^{2\delta_0 \nu^{1/3} t} \sum_{k \neq 0} |k|^{2m} \mathrm{Re}\langle \omega_k, \mathcal{J}_k[B_k[u,\omega]] \rangle \nonumber\\
& - 2c_\alpha e^{2\delta_0 \nu^{1/3} t} \nu^{2/3} \sum_{k \neq 0} |k|^{2m-{2}/{3}} \mathrm{Re}\langle \partial_y \omega_k, \partial_y B_k[u,\omega] \rangle \nonumber\\
& - 2c_\alpha c_\tau e^{2\delta_0 \nu^{1/3} t} \nu^{2/3} \sum_{k \neq 0} |k|^{2m-{2}/{3}} \mathrm{Re}\langle \partial_y \omega_k, \mathcal{J}_k[\partial_y B_k[u,\omega]] \rangle \nonumber\\
&- c_\beta e^{2\delta_0 \nu^{1/3} t} \nu^{1/3} \sum_{k \neq 0} |k|^{2m-{4}/{3}} \left[ \mathrm{Re}\langle \ii k \omega_k, \partial_y B_k[u,\omega] \rangle + \mathrm{Re}\langle \ii k B_k[u,\omega], \partial_y \omega_k \rangle \right] \nonumber\\
& + 2e^{2\delta_0 \nu^{1/3} t} \sum_{k \neq 0} |k|^{2m} \mathrm{Re}\langle \omega_k, B_k[b,j] \rangle + 2c_\tau e^{2\delta_0 \nu^{1/3} t} \sum_{k \neq 0} |k|^{2m} \mathrm{Re}\langle \omega_k, \mathcal{J}_k[B_k[b,j]] \rangle \nonumber\\
&+ 2c_\alpha e^{2\delta_0 \nu^{1/3} t} \nu^{2/3} \sum_{k \neq 0} |k|^{2m-{2}/{3}} \mathrm{Re}\langle \partial_y \omega_k, \partial_y B_k[b,j] \rangle \nonumber\\
&\quad + 2c_\alpha c_\tau e^{2\delta_0 \nu^{1/3} t} \nu^{2/3} \sum_{k \neq 0} |k|^{2m-{2}/{3}} \mathrm{Re}\langle \partial_y \omega_k, \mathcal{J}_k[\partial_y B_k[b,j]] \rangle \nonumber\\
&+ c_\beta e^{2\delta_0 \nu^{1/3} t} \nu^{1/3} \sum_{k \neq 0} |k|^{2m-{4}/{3}} \left[ \mathrm{Re}\langle \ii k \omega_k, \partial_y B_k[b,j] \rangle + \mathrm{Re}\langle \ii k B_k[b,j], \partial_y \omega_k \rangle \right] \nonumber\\
\triangleq& \sum_{i=1}^5 \mathcal{N}_{\omega,u,\omega}^{(i)} +\sum_{i=1}^5  \mathcal{N}_{\omega,b,j}^{(i)}.
\end{align}
We estimate the five terms in $\mathcal{N}_{\omega,b,j}^{(i)}$ from \eqref{tao174} in three steps.

\subsubsection*{Step 1: Estimate of $\mathcal{N}_{\omega,b,j}^{(1)} + \mathcal{N}_{\omega,b,j}^{(2)}$}

Decomposing the convolution $(\nabla^\perp \phi \cdot \nabla j)_k$ into zero-mode interactions ($\ell = 0$ and $\ell = k$) and nonzero-mode interactions ($\ell \neq 0, k$), using $\ii(k-\ell)\partial_y\phi_\ell j_{k-\ell}-\ii\ell\phi_\ell\partial_y j_{k-\ell}=\ii k\partial_y\phi_\ell j_{k-\ell}-\ii\ell\partial_y(\phi_\ell j_{k-\ell})$, we write
\begin{align*}
\mathcal{N}_{\omega,b,j}^{(1)} + \mathcal{N}_{\omega,b,j}^{(2)} &= 2e^{2\delta_0 \nu^{1/3} t} \sum_{k \neq 0} |k|^{2m} \mathrm{Re}\langle \omega_k, (1+c_\tau \mathcal{J}_k) (\partial_y\phi_0 \ii k j_k) \rangle\\
&\quad -2e^{2\delta_0 \nu^{1/3} t} \sum_{k \neq 0} |k|^{2m} \mathrm{Re}\langle \omega_k, (1+c_\tau \mathcal{J}_k)(\ii k \phi_k\partial_y j_0) \rangle \nonumber\\
&\quad -2e^{2\delta_0 \nu^{1/3} t} \sum_{k \neq 0} |k|^{2m} \mathrm{Re}\left\langle \omega_k, (1+c_\tau \mathcal{J}_k)\sum_{\ell \neq 0,k} \ii \ell \partial_y (\phi_{\ell}j_{k-\ell}) \right\rangle \nonumber\\
&\quad +2e^{2\delta_0 \nu^{1/3} t} \sum_{k \neq 0} |k|^{2m} \mathrm{Re}\left\langle \omega_k, (1+c_\tau \mathcal{J}_k) \sum_{\ell \neq 0,k} \ii k \partial_y\phi_{\ell}j_{k-\ell} \right\rangle \nonumber\\
&\triangleq T_1 + T_2 + T_3 + T_4.
\end{align*}

By Lemmas \ref{lem:aux1} and \ref{lem:aux2}, applying Cauchy--Schwarz separately to the two nonzero factors gives
\begin{align*}
T_1 &\lesssim e^{2\delta_0 \nu^{1/3} t} \sum_{k \neq 0} |k|^{2m+1} \|\omega_k\|_{L^2_y} \|\partial_y \phi_0\|_{L^\infty_y} \|j_k\|_{L^2_y}\\
&\lesssim \nu^{-1/2} \mathcal{E}_{j,0}^{1/2} \mathcal{D}_{\omega,3}^{3/8}\mathcal{D}_{\omega,1}^{1/8}\mathcal{D}_{j,3}^{3/8}\mathcal{D}_{j,1}^{1/8}.
\end{align*}
Similarly, applying Lemma \ref{lem:aux3} to $T_2$ gives
\begin{align*}
T_2 &\lesssim e^{2\delta_0 \nu^{1/3} t} \sum_{k \neq 0} \left(|k|^m \|\omega_k\|_{L^2_y}\right) \left( |k|^{m+1} \|\phi_k\|_{L^\infty_y} \right) \|\partial_y j_0 \|_{L^2_y}\\
&\lesssim \nu^{-1/2} \mathcal{E}_{\omega,\neq}^{1/2} \mathcal{D}_{j,0}^{1/2} \mathcal{D}_{j,4}^{1/2}.
\end{align*}
To estimate $T_3$, we integrate $\partial_y$ by parts onto $(1+c_\tau \mathcal{J}_k)\omega_k$, use the commutator bound \eqref{tao26}, and apply the triangle inequality $|k|^m \lesssim |\ell|^m + |k-\ell|^m$ along with Lemma \ref{lem:aux3}:
\begin{align*}
T_3 &\lesssim e^{2\delta_0 \nu^{1/3} t} \sum_{k \neq 0} \sum_{\ell \neq 0,k} |k|^{2m} \|\nabla_k \omega_k\|_{L^2_y} \left( 1 + \|\mathcal{J}_k\|_{L^2_y \to L^2_y} + |k|^{-1} \|[\partial_y, \mathcal{J}_k]\|_{L^2_y \to L^2_y} \right) \|\ell \phi_{\ell}\|_{L^\infty_y} \|j_{k-\ell}\|_{L^2_y}\\
&\lesssim e^{2\delta_0 \nu^{1/3} t} \sum_{k \neq 0} \sum_{\ell \neq 0,k} \left(|k|^{m} \|\nabla_k \omega_k\|_{L^2_y}\right) \left( |\ell|^{m+1} \|\phi_\ell\|_{L^\infty_y} \|j_{k-\ell}\|_{L^2_y} + |k-\ell|^{m} \| j_{k-\ell}\|_{L^2_y} |\ell| \|\phi_\ell\|_{L^\infty_y} \right)\\
&\lesssim \nu^{-1/2} \mathcal{D}_{\omega,1}^{1/2} \mathcal{D}_{j,4}^{1/2} \mathcal{E}_{j,\neq}^{1/2}.
\end{align*}

To estimate $T_4$, we introduce the standard paraproduct frequency decomposition into low-high ($\Omega_{LH}$) and high-low ($\Omega_{HL}$) interaction regions:
\begin{align*}
\Omega_{LH} &= \left\{ (k, \ell) \in \mathbb{Z}^2 \;\Big|\; k\neq0,\;\ell \neq 0, \; k-\ell\neq0,\;  |k-\ell| \le \frac{|k|}{2} \right\} \implies |k| \approx |\ell|,
\end{align*}
and
\begin{align*}
\Omega_{HL} &= \left\{ (k, \ell) \in \mathbb{Z}^2 \;\Big|\; k\neq0,\; \ell \neq 0, \; k-\ell\neq0,\;  |k-\ell| > \frac{|k|}{2} \right\} \implies |k| \lesssim |k-\ell|.
\end{align*}
Splitting $T_4$  as
\begin{align*}
T_4 &= T_4|_{\Omega_{LH}} + T_4|_{\Omega_{HL}},
\end{align*}
we apply H\"older's inequality and Lemma \ref{lem:aux4} on $\Omega_{LH}$ to obtain
\begin{align*}
T_4|_{\Omega_{LH}} \lesssim& e^{2\delta_0 \nu^{1/3} t} \sum_{(k,\ell)\in \Omega_{LH}} \left( |k|^{m+{1}/{3}} \|\omega_k\|_{L^2_y} \right) \left( |\ell|^{m+{2}/{3}} \|\partial_y \phi_\ell\|_{L^\infty_y} \right) \| j_{k-\ell}\|_{L^2_y}\\
\lesssim& \nu^{-1/6} \mathcal{D}_{\omega,3}^{1/2} \cdot \nu^{-1/12} \mathcal{D}_{j,3}^{1/4} \mathcal{D}_{j,4}^{1/4} \cdot \mathcal{E}_{j,\neq}^{1/2}\\
 \lesssim& \nu^{-1/4} \mathcal{E}_{j,\neq}^{1/2} \mathcal{D}_{\omega,3}^{1/2} \mathcal{D}_{j,3}^{1/4} \mathcal{D}_{j,4}^{1/4}.
\end{align*}
On $\Omega_{HL}$, we place $\partial_y \phi_\ell$ in $\ell^1_k L^\infty_y$ and use Lemma \ref{lem:aux2}:
\begin{align*}
T_4|_{\Omega_{HL}} &\lesssim e^{2\delta_0 \nu^{1/3} t} \sum_{(k,\ell)\in \Omega_{HL}} \left( |k|^{m+{1}/{3}} \|\omega_k\|_{L^2_y} \right) \left( |k-\ell|^{m+{2}/{3}} \|j_{k-\ell}\|_{L^2_y} \right) \|\partial_y \phi_\ell\|_{L^\infty_y}\\
&\lesssim \nu^{-1/6-1/3} \mathcal{D}_{\omega,3}^{1/2} \mathcal{D}_{j,3}^{1/4} \mathcal{D}_{j,1}^{1/4} \mathcal{E}_{j,\neq}^{1/2},
\end{align*}
where we used the  bound
\begin{align}
\sum_{\ell \neq 0} \|\partial_y \phi_\ell\|_{L^\infty_y} \lesssim e^{-\delta_0 \nu^{1/3} t} \mathcal{E}_{j,\neq}^{1/2}. \label{tao219}
\end{align}
Collecting the estimates above, we conclude that
\begin{align}
\mathcal{N}_{\omega,b,j}^{(1)} + \mathcal{N}_{\omega,b,j}^{(2)} &\lesssim \nu^{-1/2} \mathcal{E}_{\omega,\neq}^{1/2} \mathcal{D}_{j,0}^{1/2} \mathcal{D}_{j,4}^{1/2} + \nu^{-1/2} \mathcal{E}_{j,0}^{1/2} \mathcal{D}_{\omega,3}^{3/8}\mathcal{D}_{\omega,1}^{1/8}\mathcal{D}_{j,3}^{3/8}\mathcal{D}_{j,1}^{1/8}+ \nu^{-1/2} \mathcal{D}_{\omega,1}^{1/2} \mathcal{D}_{j,4}^{1/2} \mathcal{E}_{j,\neq}^{1/2}  \nonumber\\
&\quad + \nu^{-1/4} \mathcal{E}_{j,\neq}^{1/2} \mathcal{D}_{\omega,3}^{1/2} \mathcal{D}_{j,3}^{1/4} \mathcal{D}_{j,4}^{1/4} + \nu^{-1/2} \mathcal{D}_{\omega,3}^{1/2} \mathcal{D}_{j,3}^{1/4} \mathcal{D}_{j,1}^{1/4} \mathcal{E}_{j,\neq}^{1/2}. \label{tao220}
\end{align}

\subsubsection*{Step 2: Estimate of $\mathcal{N}_{\omega,b,j}^{(3)} + \mathcal{N}_{\omega,b,j}^{(4)}$}

Similarly, we decompose $\mathcal{N}_{\omega,b,j}^{(3)} + \mathcal{N}_{\omega,b,j}^{(4)}$ into $\ell = 0$, $\ell = k$, and $\ell \neq 0, k$ interactions:
\begin{align*}
&\mathcal{N}_{\omega,b,j}^{(3)} + \mathcal{N}_{\omega,b,j}^{(4)} =  2 c_\alpha \nu^{2/3} e^{2\delta_0 \nu^{1/3} t} \sum_{k \neq 0} |k|^{2m-{2}/{3}} \mathrm{Re} \langle \partial_y \omega_k, (1+c_\tau \mathcal{J}_k) \partial_y (\partial_y \phi_0 \cdot \ii k j_k) \rangle\\
&\quad - 2 c_\alpha \nu^{2/3} e^{2\delta_0 \nu^{1/3} t} \sum_{k \neq 0} |k|^{2m-{2}/{3}} \mathrm{Re} \langle \partial_y \omega_k, (1+c_\tau \mathcal{J}_k) \partial_y (\ii k \phi_k\partial_y j_0) \rangle\\
&\quad -2 c_\alpha \nu^{2/3} e^{2\delta_0 \nu^{1/3} t} \sum_{k \neq 0} |k|^{2m-{2}/{3}} \mathrm{Re} \Big\langle \partial_y (1+c_\tau \mathcal{J}_k)\partial_y \omega_k, \sum_{\ell \neq 0,k} \partial_y \phi_{\ell} \ii (k-\ell) j_{k-\ell} \Big\rangle\\
&\quad - 2 c_\alpha \nu^{2/3} e^{2\delta_0 \nu^{1/3} t} \sum_{k \neq 0} |k|^{2m-{2}/{3}} \mathrm{Re} \left\langle \partial_y \omega_k, (1+c_\tau \mathcal{J}_k) \partial_y \left( \sum_{\ell \neq 0,k} \ii \ell \phi_{\ell} \partial_y j_{k-\ell} \right) \right\rangle\\
&\triangleq T_5 + T_6 + T_7+T_8.
\end{align*}
Expanding $T_5$ into three subterms:
\begin{align*}
T_5 &=  2 c_\alpha \nu^{2/3} e^{2\delta_0 \nu^{1/3} t} \sum_{k \neq 0} |k|^{2m-{2}/{3}} \mathrm{Re} \langle \partial_y \omega_k, \partial_y^2 \phi_0 \ii k j_k \rangle\\
&\quad + 2 c_\alpha \nu^{2/3} e^{2\delta_0 \nu^{1/3} t} \sum_{k \neq 0} |k|^{2m-{2}/{3}} \mathrm{Re} \langle \partial_y \omega_k, \partial_y \phi_0 \ii k \partial_y j_k \rangle\\
&\quad + 2 c_\alpha c_\tau \nu^{2/3} e^{2\delta_0 \nu^{1/3} t} \sum_{k \neq 0} |k|^{2m-{2}/{3}} \mathrm{Re} \langle \partial_y \omega_k, \mathcal{J}_k \partial_y (\partial_y \phi_0 \cdot \ii k j_k) \rangle \nn\\
&\triangleq T_5^{(1)} + T_5^{(2)} + T_5^{(3)},
\end{align*}
we estimate $T_5^{(1)}$ via Lemma \ref{lem:aux1} as
\begin{align*}
T_5^{(1)} &\lesssim \nu^{2/3} e^{2\delta_0 \nu^{1/3} t} \sum_{k \neq 0} \left( |k|^m \|\partial_y \omega_k\|_{L^2_y} \right) \left( |k|^{m+{1}/{3}} \|j_k\|_{L^2_y} \right) \|\partial_y^2 \phi_0\|_{L^\infty_y}
\lesssim  \nu^{-1/6} \mathcal{E}_{j,0}^{1/2} \mathcal{D}_{\omega,1}^{1/2} \mathcal{D}_{j,3}^{1/2}.
\end{align*}
For $T_5^{(2)}$, interpolating $|k|^{m+{1}/{3}}\|\partial_y j_k\|_{L^2_y}$ between $\mathcal{D}_{j,1}$ and $\mathcal{D}_{j,2}$ and using Lemma \ref{lem:aux1} yields
\begin{align*}
T_5^{(2)} \lesssim& \nu^{2/3} e^{2\delta_0 \nu^{1/3} t} \sum_{k \neq 0} \left( |k|^m \|\partial_y \omega_k\|_{L^2_y} \right) \left( |k|^m \|\partial_y j_k\|_{L^2_y} \right)^{{1}/{2}} \left( |k|^{m+{2}/{3}} \|\partial_y j_k\|_{L^2_y} \right)^{{1}/{2}} \|\partial_y \phi_0\|_{L^\infty_y}\\
\lesssim& \nu^{2/3} \cdot \nu^{-1/2}\cdot \nu^{-1/4} \cdot \nu^{-5/12} \mathcal{E}_{j,0}^{1/2} \mathcal{D}_{\omega,1}^{1/2} \mathcal{D}_{j,1}^{1/4} \mathcal{D}_{j,2}^{1/4} \lesssim \nu^{-1/2} \mathcal{E}_{j,0}^{1/2} \mathcal{D}_{\omega,1}^{1/2} \mathcal{D}_{j,1}^{1/4} \mathcal{D}_{j,2}^{1/4}.
\end{align*}
For $T_5^{(3)}$, integrating $\partial_y$ by parts onto $\mathcal{J}_k \partial_y \omega_k$ (which vanishes on $y = \pm 1$), and  by Lemma \ref{lem:aux1} and Lemma \ref{lem:aux2}, we get
\begin{align*}
T_5^{(3)} =& -2 c_\alpha c_\tau \nu^{2/3} e^{2\delta_0 \nu^{1/3} t} \sum_{k \neq 0} |k|^{2m-{2}/{3}} \mathrm{Re} \langle \partial_y \mathcal{J}_k\partial_y \omega_k, \partial_y \phi_0 \cdot \ii k j_k \rangle\\
\lesssim& \nu^{2/3} e^{2\delta_0 \nu^{1/3} t} \sum_{k \neq 0} |k|^{2m+{1}/{3}} \left( \|\mathcal{J}_k\|_{L^2_y \to L^2_y} + |k|^{-1} \|[\partial_y, \mathcal{J}_k] \|_{L^2_y \to L^2_y} \right) \|\nabla_k\partial_y \omega_k\|_{L^2_y} \|\partial_y \phi_0\|_{L^\infty_y} \|j_k\|_{L^2_y}\\
\lesssim& \nu^{2/3} e^{2\delta_0 \nu^{1/3} t} \sum_{k \neq 0} \left( |k|^{m-{1}/{3}} \|\nabla_k\partial_y \omega_k\|_{L^2_y} \right) \left( |k|^{m+{2}/{3}} \|j_k\|_{L^2_y} \right) \|\partial_y \phi_0\|_{L^\infty_y}\\
&\lesssim \nu^{2/3} \cdot \nu^{-5/6} \cdot \nu^{-1/3} \mathcal{D}_{\omega,2}^{1/2} \mathcal{D}_{j,1}^{1/4} \mathcal{D}_{j,3}^{1/4} \mathcal{E}_{j,0}^{1/2} \lesssim \nu^{-1/2} \mathcal{E}_{j,0}^{1/2} \mathcal{D}_{\omega,2}^{1/2} \mathcal{D}_{j,1}^{1/4} \mathcal{D}_{j,3}^{1/4}.
\end{align*}
In summary, we have
\begin{align}
T_5 \lesssim \nu^{-1/2} \mathcal{E}_{j,0}^{1/2} \mathcal{D}_{\omega}^{1/2} \mathcal{D}_{j}^{1/2}. \label{tao236}
\end{align}
Similarly, integrating $\partial_y$ by parts in $T_6$ and using Cauchy-Schwarz, \eqref{tao26}, and Lemma \ref{lem:aux3}, we find
\begin{align}
T_6 \lesssim& \nu^{2/3} e^{2\delta_0 \nu^{1/3} t} \sum_{k \neq 0} \left( |k|^{m-{1}/{3}} \|\nabla_k \partial_y \omega_k\|_{L^2_y} \right) \left( |k|^{m+1} \| \phi_k\|_{L^\infty_y} \right) \|\partial_y j_0\|_{L^2_y} \nonumber\\
\lesssim& \nu^{2/3} \cdot \nu^{-5/6} \cdot \nu^{-1/3} \mathcal{D}_{\omega,2}^{1/2} \mathcal{D}_{j,4}^{1/2} \mathcal{E}_{j,0}^{1/2}\nn\\
\lesssim& \nu^{-1/2} \mathcal{E}_{j,0}^{1/2} \mathcal{D}_{\omega}^{1/2} \mathcal{D}_{j}^{1/2}. \label{tao239}
\end{align}

On the low-high region $\Omega_{LH}$, by Lemma \ref{lem:aux4}, $T_7$ is estimated by
\begin{align*}
T_7  \Big|_{\Omega_{LH}} &\lesssim \nu^{2/3} e^{2\delta_0 \nu^{1/3} t} \sum_{(k,\ell)\in \Omega_{LH}} \left( |k|^{m-{1}/{3}} \|\nabla_k\partial_y \omega_{k}\|_{L^2_y} \right) \left( |\ell|^{m+{2}/{3}} \|\partial_y \phi_\ell\|_{L^\infty_y} \right)  \|j_{k-\ell}\|_{L^2_y}\\
&\lesssim \nu^{2/3} \cdot \nu^{-5/6} \mathcal{D}_{\omega,2}^{1/2}  \cdot \nu^{-1/{12}} \mathcal{D}_{j,3}^{1/4} \mathcal{D}_{j,4}^{1/4} \cdot \mathcal{E}_{j,\neq}^{1/2} \lesssim \nu^{-1/4} \mathcal{E}_{j,\neq}^{1/2} \mathcal{D}_{\omega,2}^{1/2} \left(\mathcal{D}_{j,3}^{1/2}+ \mathcal{D}_{j,4}^{1/2}\right),
\end{align*}
where we used the fact  $ \sum_{k \neq 0} \|j_k\|_{L^2_y}  \lesssim \mathcal{E}_{j,\neq}^{1/2} e^{-\delta_0 \nu^{1/3} t}$ (for $m > 1/2$).

On the high-low region $\Omega_{HL}$, by Lemma \ref{lem:aux2} and \eqref{tao219}, we have
\begin{align*}
T_7  \Big|_{\Omega_{HL}} &\lesssim \nu^{2/3} e^{2\delta_0 \nu^{1/3} t} \sum_{(k,\ell)\in \Omega_{HL}} \left( |k|^{m-{1}/{3}} \|\nabla_k\partial_y \omega_k\|_{L^2_y} \right) \|\partial_y \phi_\ell\|_{L^\infty_y} \left( |k-\ell|^{m+{2}/{3}} \|j_{k-\ell}\|_{L^2_y} \right)\\
&\lesssim \nu^{2/3} \cdot \nu^{-5/6} \cdot \nu^{-1/3} \mathcal{D}_{\omega,2}^{1/2} \mathcal{D}_{j,1}^{1/4} \mathcal{D}_{j,3}^{1/4} \mathcal{E}_{j,\neq}^{1/2} \lesssim \nu^{-1/2} \mathcal{E}_{j,\neq}^{1/2} \mathcal{D}_{\omega,2}^{1/2} \left(\mathcal{D}_{j,1}^{1/2}+ \mathcal{D}_{j,3}^{1/2}\right).
\end{align*}
Thus, we get
\begin{align}
T_7  &\lesssim \nu^{-1/2} \mathcal{E}_{j,\neq}^{1/2} \mathcal{D}_{\omega,2}^{1/2} \left( \mathcal{D}_{j,3}^{1/2} + \mathcal{D}_{j,1}^{1/2} + \mathcal{D}_{j,4}^{1/2}\right). \label{tao246}
\end{align}
Next, expanding the outer $\partial_y$ derivative in $T_8$ yields
\begin{align*}
T_8  &=  - 2 c_\alpha \nu^{2/3} e^{2\delta_0 \nu^{1/3} t} \sum_{k \neq 0} |k|^{2m-{2}/{3}} \mathrm{Re} \Big\langle (1+c_\tau \mathcal{J}_k)\partial_y \omega_k, \sum_{\ell \neq 0,k} \ii \ell \partial_y\phi_{\ell} \partial_y j_{k-\ell} \Big\rangle\\
&\quad - 2 c_\alpha \nu^{2/3} e^{2\delta_0 \nu^{1/3} t} \sum_{k \neq 0} |k|^{2m-{2}/{3}} \mathrm{Re} \Big\langle (1+c_\tau \mathcal{J}_k)\partial_y \omega_k, \sum_{\ell \neq 0,k} \ii \ell \phi_{\ell} \partial_y^2 j_{k-\ell} \Big\rangle\\
&\triangleq T_8^{(1)} +T_8^{(2)}.
\end{align*}
By Lemma \ref{lem:aux3}, we bound $T_8^{(1)} $ on $\Omega_{LH}$ by
\begin{align*}
T_8^{(1)}  \Big|_{\Omega_{LH}} &\lesssim \nu^{2/3} e^{2\delta_0 \nu^{1/3} t} \sum_{(k,\ell)\in \Omega_{LH}} \left( |k|^{m-{1}/{3}} \|\partial_y \omega_k\|_{L^2_y} \right) \left( |\ell|^{m+{2}/{3}} \|\partial_y \phi_\ell\|_{L^\infty_y} \right) \|\partial_y j_{k-\ell}\|_{L^2_y}\\
&\lesssim \nu^{2/3} \cdot \nu^{-1/3}\cdot \nu^{-1/3} \cdot \nu^{-1/2} \mathcal{E}_{\omega,\neq}^{1/2} \mathcal{D}_{j,5}^{1/2} \mathcal{D}_{j,1}^{1/2}\nn\\
 &\lesssim \nu^{-1/2} \mathcal{E}_{\omega,\neq}^{1/2} \mathcal{D}_{j,5}^{1/2} \mathcal{D}_{j,1}^{1/2}.
\end{align*}
On $\Omega_{HL}$,  since $|k|\le2|k-\ell|$ and $|\ell|\le3|k-\ell|$, we have $
 |k|^{m-1/3}|\ell|\lesssim_m |k-\ell|^m|\ell|^{2/3}.$ Thus Lemma~\ref{lem:aux3} and Cauchy--Schwarz in $\ell$ give
\begin{align*}
T_8^{(1)}  \Big|_{\Omega_{HL}} &\lesssim \nu^{2/3} e^{2\delta_0 \nu^{1/3} t} \sum_{(k,\ell)\in \Omega_{HL}} \left( |k|^{m-{1}/{3}} \|\partial_y \omega_k\|_{L^2_y} \right) \left( |k-\ell|^{m} \|\partial_y j_{k-\ell}\|_{L^2_y} \right) |\ell|^{{2}/{3}} \|\partial_y \phi_\ell\|_{L^\infty_y}\\
&\lesssim \nu^{2/3} \cdot \nu^{-1/3} \cdot \nu^{-1/2} \mathcal{E}_{\omega,\neq}^{1/2} \mathcal{D}_{j,1}^{1/2} \sum_{\ell \neq 0} |\ell|^{{2}/{3}} \|\partial_y \phi_\ell\|_{L^\infty_y} \nn\\
&\lesssim \nu^{-1/2} \mathcal{E}_{\omega,\neq}^{1/2} \mathcal{D}_{j,1}^{1/2} \mathcal{D}_{j,5}^{1/2},
\end{align*}
and consequently
\begin{align}
T_8^{(1)}  &\lesssim \nu^{-1/2} \mathcal{E}_{\omega,\neq}^{1/2} \mathcal{D}_{j,5}^{1/2} \mathcal{D}_{j,1}^{1/2}. \label{tao252}
\end{align}
For $T_8^{(2)}$ on $\Omega_{LH}$, we have $ |k|^{-1/3} \lesssim |k-\ell|^{-1/3}$, by Lemma \ref{lem:aux3}, we estimate
\begin{align*}
T_8^{(2)}  \Big|_{\Omega_{LH}} &\lesssim \nu^{2/3} e^{2\delta_0 \nu^{1/3} t} \sum_{(k,\ell)\in \Omega_{LH}} \left( |k|^{m-{1}/{3}} \|\partial_y \omega_k\|_{L^2_y} \right) \left( |\ell|^{m+1} \|\phi_{\ell}\|_{L^\infty_y} \right) \left( |k-\ell|^{-{1}/{3}} \|\partial_y^2 j_{k-\ell}\|_{L^2_y} \right)\\
&\lesssim \nu^{2/3} \cdot \nu^{-1/3} \mathcal{E}_{\omega,\neq}^{1/2} \mathcal{D}_{j,4}^{1/2} \cdot \nu^{-5/6} \mathcal{D}_{j,2}^{1/2} \lesssim \nu^{-1/2} \mathcal{E}_{\omega,\neq}^{1/2} \mathcal{D}_{j,2}^{1/2} \mathcal{D}_{j,4}^{1/2},
\end{align*}
whereas on $\Omega_{HL}$ we have
\begin{align*}
T_8^{(2)}  \Big|_{\Omega_{HL}} &\lesssim \nu^{2/3} e^{2\delta_0 \nu^{1/3} t} \sum_{(k,\ell)\in \Omega_{HL}} \left( |k|^{m-{1}/{3}} \|\partial_y \omega_k\|_{L^2_y} \right) \left( |k-\ell|^{m-{1}/{3}} \|\partial_y^2 j_{k-\ell}\|_{L^2_y} \right) \left( |\ell| \|\phi_\ell\|_{L^\infty_y} \right),
\end{align*}
which by \eqref{tao184} is bounded by
\begin{align*}
T_8^{(2)}  \Big|_{\Omega_{HL}} &\lesssim \nu^{-1/2} \mathcal{E}_{\omega,\neq}^{1/2} \mathcal{D}_{j,2}^{1/2} \mathcal{D}_{j,4}^{1/2}.
\end{align*}
Hence
\begin{align}
T_8^{(2)}&\lesssim \nu^{-1/2} \mathcal{E}_{\omega,\neq}^{1/2} \mathcal{D}_{j,2}^{1/2} \mathcal{D}_{j,4}^{1/2}. \label{tao257}
\end{align}
Collecting \eqref{tao236}, \eqref{tao239}, \eqref{tao246}, \eqref{tao252}, and \eqref{tao257}, we obtain
\begin{align}
\mathcal{N}_{\omega,b,j}^{(3)} + \mathcal{N}_{\omega,b,j}^{(4)} &\lesssim \nu^{-1/2} \mathcal{E}_{j,0}^{1/2} \mathcal{D}_{\omega}^{1/2} \mathcal{D}_{j}^{1/2} + \nu^{-1/2} \mathcal{E}_{j,\neq}^{1/2} \mathcal{D}_{\omega,2}^{1/2} \left( \mathcal{D}_{j,3}^{1/2} + \mathcal{D}_{j,1}^{1/2} +  \mathcal{D}_{j,4}^{1/2} \right) \nonumber\\
&\quad + \nu^{-1/2} \mathcal{E}_{\omega,\neq}^{1/2} \mathcal{D}_{j,5}^{1/2} \mathcal{D}_{j,1}^{1/2} + \nu^{-1/2} \mathcal{E}_{\omega,\neq}^{1/2} \mathcal{D}_{j,2}^{1/2} \mathcal{D}_{j,4}^{1/2}. \label{tao258}
\end{align}

\subsubsection*{Step 3: Estimate of $\mathcal{N}_{\omega,b,j}^{(5)}$}

Finally, we consider the mixed cross-term contribution
\begin{align*}
\mathcal{N}_{\omega,b,j}^{(5)} &= c_\beta e^{2\delta_0 \nu^{1/3} t} \nu^{1/3} \sum_{k \neq 0} |k|^{2m-{4}/{3}} \left( \mathrm{Re} \langle \ii k \omega_k, \partial_y (\nabla^\perp \phi \cdot \nabla j)_k \rangle + \mathrm{Re} \langle \ii k (\nabla^\perp \phi \cdot \nabla j)_k, \partial_y \omega_k \rangle \right)\\
&\triangleq N_{\omega,b,j}^{(5,1)} + N_{\omega,b,j}^{(5,2)}.
\end{align*}
We detail the estimate for $N_{\omega,b,j}^{(5,1)}$, which expands into four parts according to the frequency interactions:
\begin{align*}
N_{\omega,b,j}^{(5,1)} &=  c_\beta e^{2\delta_0 \nu^{1/3} t} \nu^{1/3} \sum_{k \neq 0} |k|^{2m-{4}/{3}} \mathrm{Re} \langle \ii k \omega_k, \partial_y (\partial_y \phi_0 \cdot \ii k j_k) \rangle\\
&\quad - c_\beta e^{2\delta_0 \nu^{1/3} t} \nu^{1/3} \sum_{k \neq 0} |k|^{2m-{4}/{3}} \mathrm{Re} \langle \ii k \omega_k, \partial_y (\ii k \phi_k \cdot \partial_y j_0) \rangle\\
&\quad + c_\beta e^{2\delta_0 \nu^{1/3} t} \nu^{1/3} \sum_{k \neq 0} \sum_{\ell \neq 0,k} |k|^{2m-{4}/{3}} \mathrm{Re} \langle \ii k \omega_k, \partial_y (\partial_y \phi_\ell \cdot \ii (k-\ell) j_{k-\ell}) \rangle\\
&\quad - c_\beta e^{2\delta_0 \nu^{1/3} t} \nu^{1/3} \sum_{k \neq 0} \sum_{\ell \neq 0,k} |k|^{2m-{4}/{3}} \mathrm{Re} \langle \ii k \omega_k, \partial_y (\ii \ell \phi_{\ell} \cdot \partial_y j_{k-\ell}) \rangle\\
&\triangleq N_{0,\neq}^{(5)} + N_{\neq,0}^{(5)} + N_{\neq,\neq}^{(5,1)} + N_{\neq,\neq}^{(5,2)}.
\end{align*}
 By Lemmas \ref{lem:aux1} and \ref{lem:aux2}, the first term $N_{0,\neq}^{(5)}$ is bounded by
\begin{align*}
N_{0,\neq}^{(5)} &=  c_\beta e^{2\delta_0 \nu^{1/3} t} \nu^{1/3} \sum_{k \neq 0} |k|^{2m-{4}/{3}} \mathrm{Re} \langle \ii k \omega_k, \partial_y^2 \phi_0 \cdot \ii k j_k \rangle\\
&\quad + c_\beta e^{2\delta_0 \nu^{1/3} t} \nu^{1/3} \sum_{k \neq 0} |k|^{2m-{4}/{3}} \mathrm{Re} \langle \ii k \omega_k, \partial_y \phi_0 \cdot \ii k \partial_y j_k \rangle\\
&\lesssim \nu^{1/3} e^{2\delta_0 \nu^{1/3} t} \sum_{k \neq 0} \left( |k|^{m+{1}/{3}} \|\omega_k\|_{L^2_y} \right) \left( |k|^{m+{1}/{3}} \|j_k\|_{L^2_y} \right) \|\partial_y^2 \phi_0\|_{L^\infty_y}\\
&\quad + \nu^{1/3} e^{2\delta_0 \nu^{1/3} t} \sum_{k \neq 0} \left( |k|^{m+{2}/{3}} \|\omega_k\|_{L^2_y} \right) \left( |k|^m \|\partial_y j_k\|_{L^2_y} \right) \|\partial_y \phi_0\|_{L^\infty_y}\\
&\lesssim \nu^{-1/6} \mathcal{E}_{j,0}^{1/2} \mathcal{D}_{\omega,3}^{1/2} \mathcal{D}_{j,3}^{1/2} + \nu^{-1/2} \mathcal{E}_{j,0}^{1/2} \mathcal{D}_{\omega,1}^{1/4} \mathcal{D}_{\omega,3}^{1/4} \mathcal{D}_{j,1}^{1/2}.
\end{align*}
For the second term $N_{\neq,0}^{(5)}$ and the fourth term $N_{\neq,\neq}^{(5,2)}$, integrating $\partial_y$ by parts onto $\omega_k$ and using Lemma \ref{lem:aux3} yields
\begin{align*}
N_{\neq,0}^{(5)} &\lesssim \nu^{1/3} e^{2\delta_0 \nu^{1/3} t} \sum_{k \neq 0} \left( |k|^{m-{1}/{3}} \|\partial_y \omega_k\|_{L^2_y} \right) \left( |k|^{m+1} \|\phi_k\|_{L^\infty_y} \right) \|\partial_y j_0\|_{L^2_y}\\
&\lesssim \nu^{1/3} \cdot \nu^{-1/3} \cdot \nu^{-1/2} \mathcal{E}_{\omega,\neq}^{1/2} \mathcal{D}_{j,4}^{1/2} \mathcal{D}_{j,0}^{1/2} \lesssim \nu^{-1/2} \mathcal{E}_{\omega,\neq}^{1/2} \mathcal{D}_{j,4}^{1/2} \mathcal{D}_{j,0}^{1/2},
\end{align*}
and similarly,
\begin{align*}
N_{\neq,\neq}^{(5,2)} &\lesssim \nu^{1/3} e^{2\delta_0 \nu^{1/3} t} \sum_{k \neq 0} \sum_{\ell \neq 0,k} \left( |k|^{m-{1}/{3}} \|\partial_y \omega_k\|_{L^2_y} \right) \left( |\ell|^{m} + |k-\ell|^{m} \right) \|\ii \ell  \phi_{\ell}\|_{L^\infty_y} \|\partial_y j_{k-\ell}\|_{L^2_y}\\
&\lesssim \nu^{1/3} \cdot \nu^{-1/3} \cdot \nu^{-1/2} \mathcal{E}_{\omega,\neq}^{1/2} \mathcal{D}_{j,4}^{1/2} \mathcal{D}_{j,1}^{1/2} \lesssim \nu^{-1/2} \mathcal{E}_{\omega,\neq}^{1/2} \mathcal{D}_{j,4}^{1/2} \mathcal{D}_{j,1}^{1/2}.
\end{align*}

It remains to treat the third term $N_{\neq,\neq}^{(5,1)}$, which we split via the product rule into
\begin{align*}
N_{\neq,\neq}^{(5,1)} &=  c_\beta e^{2\delta_0 \nu^{1/3} t} \nu^{1/3} \sum_{k \neq 0} \sum_{\ell \neq 0,k} |k|^{2m-{4}/{3}} \mathrm{Re} \langle \ii k \omega_k, \partial_y^2\phi_\ell \cdot \ii (k-\ell) j_{k-\ell} \rangle\\
&\quad + c_\beta e^{2\delta_0 \nu^{1/3} t} \nu^{1/3} \sum_{k \neq 0} \sum_{\ell \neq 0,k} |k|^{2m-{4}/{3}} \mathrm{Re} \langle \ii k \omega_k, \partial_y \phi_\ell \cdot \ii (k-\ell) \partial_y j_{k-\ell} \rangle\\
&\triangleq N_{\neq,\neq}^{(5,1,1)} + N_{\neq,\neq}^{(5,1,2)}.
\end{align*}
Using the elliptic bound $\|\partial_y^2 \phi_\ell\|_{L^2_y} \le \|j_\ell\|_{L^2_y}$ and Lemma \ref{lem:aux4}, we estimate $N_{\neq,\neq}^{(5,1,1)}$ on $\Omega_{LH}$ and $\Omega_{HL}$ respectively by
\begin{align*}
N_{\neq,\neq}^{(5,1,1)} \Big|_{\Omega_{LH}} &\lesssim \nu^{1/3} e^{2\delta_0 \nu^{1/3} t} \sum_{(k,\ell)\in \Omega_{LH}} \left( |k|^{m+{1}/{3}} \|\omega_k\|_{L^2_y} \right) \left( |\ell|^{m+{1}/{3}} \|\partial_y^2 \phi_\ell\|_{L^2_y} \right) \| j_{k-\ell}\|_{L^\infty_y}\\
&\lesssim \nu^{1/3} \cdot \nu^{-1/6} \cdot \nu^{-1/6} \mathcal{D}_{\omega,3}^{1/2} \mathcal{D}_{j,3}^{1/2} \sum_{k \neq 0} \|j_k\|_{L^\infty_y}\\
&\lesssim \nu^{-1/6} \mathcal{E}_{j,\neq}^{1/2} \mathcal{D}_{\omega,3}^{1/2} \mathcal{D}_{j,3}^{1/2},
\end{align*}
and
\begin{align*}
N_{\neq,\neq}^{(5,1,1)} \Big|_{\Omega_{HL}} &\lesssim \nu^{1/3} e^{2\delta_0 \nu^{1/3} t} \sum_{(k,\ell)\in \Omega_{HL}} \left( |k|^{m-{2}/{3}} |k| \|\omega_k\|_{L^2_y} \right) \left( |k-\ell|^{m-{2}/{3}} |k-\ell| \| j_{k-\ell}\|_{L^2_y} \right) \|\partial_y^2 \phi_\ell\|_{L^\infty_y}\\
&\lesssim \nu^{-1/6} \mathcal{E}_{j,\neq}^{1/2} \mathcal{D}_{\omega,3}^{1/2} \mathcal{D}_{j,3}^{1/2},
\end{align*}
so that
\begin{align*}
N_{\neq,\neq}^{(5,1,1)} &\lesssim \nu^{-1/6} \mathcal{E}_{j,\neq}^{1/2} \mathcal{D}_{\omega,3}^{1/2} \mathcal{D}_{j,3}^{1/2}.
\end{align*}

For the top-order derivative term $N_{\neq,\neq}^{(5,1,2)}$, to avoid a loss of horizontal derivative, we extract the principal transport part (which will cancel with its counterpart in the $j$-equation) and a commutator remainder $R_c$:
\begin{align}
N_{\neq,\neq}^{(5,1,2)} &=  c_\beta e^{2\delta_0 \nu^{1/3} t} \nu^{1/3} \sum_{k \neq 0} \sum_{\ell \neq 0,k} |k|^{2m-{4}/{3}} \mathrm{Re} \langle \ii k \omega_k, \partial_y \phi_\ell \cdot \ii (k-\ell) \partial_y j_{k-\ell} \rangle \nonumber\\
&=  c_\beta e^{2\delta_0 \nu^{1/3} t} \nu^{1/3} \sum_{k \neq 0} \sum_{\ell \neq 0,k} |k|^{m-{2}/{3}} |k-\ell|^{m-{2}/{3}} \mathrm{Re} \langle \ii k \omega_k, \partial_y \phi_\ell \cdot \ii (k-\ell) \partial_y j_{k-\ell} \rangle \nonumber\\
&\quad + c_\beta e^{2\delta_0 \nu^{1/3} t} \nu^{1/3} \sum_{k \neq 0} \sum_{\ell \neq 0,k} |k|^{m-{2}/{3}} \left( |k|^{m-{2}/{3}} - |k-\ell|^{m-{2}/{3}} \right) \nn\\
&\qquad\qquad\qquad\qquad\qquad\qquad\qquad\qquad\qquad\times\mathrm{Re} \langle \ii k \omega_k, \partial_y \phi_\ell \cdot \ii (k-\ell) \partial_y j_{k-\ell} \rangle \nonumber\\
&=  c_\beta e^{2\delta_0 \nu^{1/3} t} \nu^{1/3} \mathrm{Re}\left\langle |\partial_x|^{m-{2}/{3}}\partial_x \omega_{\neq}, \partial_y \phi_{\neq} \cdot |\partial_x|^{m-{2}/{3}} \partial_x\partial_y j_{\neq} \right\rangle + R_c. \label{tao287}
\end{align}
On $\Omega_{LH}$, by Lemma \ref{lem:aux4}, the commutator remainder $R_c$ is bounded directly by
\begin{align*}
R_c \Big|_{\Omega_{LH}} &\lesssim \nu^{1/3} e^{2\delta_0 \nu^{1/3} t} \sum_{(k,\ell)\in \Omega_{LH}} \left( |k|^{m+{1}/{3}} \|\omega_k\|_{L^2_y} \right) \left( |\ell|^{m+{1}/{3}} \|\partial_y \phi_\ell\|_{L^\infty_y} \right) \|\partial_y j_{k-\ell}\|_{L^2_y}\\
&\lesssim \nu^{1/3} \cdot \nu^{-1/6} \mathcal{D}_{\omega,3}^{1/2} \cdot \mathcal{E}_{j,\neq}^{1/2} \sum_{k \neq 0} \|\partial_y j_k\|_{L^2_y} \lesssim \nu^{-1/3} \mathcal{E}_{j,\neq}^{1/2} \mathcal{D}_{\omega,3}^{1/2} \mathcal{D}_{j,1}^{1/2}.
\end{align*}
On $\Omega_{HL}$(for $m> m -\frac23$),  using the mean value inequality
$$
 \big||k|^{m-2/3}-|k-\ell|^{m-2/3}\big|\lesssim_m |k-\ell|^{m-5/3}|\ell|.
$$
When $|k|\ge |k- \ell|/2$, apply the mean value theorem between $|k|$ and $|k- \ell|$, using $\big||k|-|k- \ell|\big|\le|\ell|$. When $|k|<|k- \ell|/2$, we have $|\ell|\ge |k- \ell|/2$, so the difference is bounded by $|k- \ell|^{ m-2/3}\le 2|k- \ell|^{m-5/3}|\ell|$. Moreover, by Lemma~\ref{lem:aux3},
\begin{align*}
 \sum_{\ell\ne0}|\ell|\|\partial_y\phi_\ell\|_\infty
 &\le\Big(\sum_{\ell\ne0}|\ell|^{-2m-1/3}\Big)^{1/2}
       \Big(\sum_{\ell\ne0}|\ell|^{2m+7/3}\|\partial_y\phi_\ell\|_\infty^2\Big)^{1/2}\\
 &\lesssim_m\nu^{-1/3}e^{-\delta_0\nu^{1/3}t}\mathcal D_{j,5}^{1/2}.
\end{align*}
It follows that
\begin{align}
R_c \Big|_{\Omega_{HL}} &\lesssim \nu^{1/3} e^{2\delta_0 \nu^{1/3} t} \sum_{(k,\ell)\in \Omega_{HL}} \left( |k|^{m+{1}/{3}} \|\omega_k\|_{L^2_y} \right) |\ell| \|\partial_y \phi_\ell\|_{L^\infty_y} |k-\ell|^{m-{2}/{3}} \|\partial_y j_{k-\ell}\|_{L^2_y} \nonumber\\
&\lesssim \nu^{1/3} \cdot \nu^{-1/6} \mathcal{D}_{\omega,3}^{1/2} \cdot \nu^{-1/3} \mathcal{D}_{j,5}^{1/2} \cdot \nu^{-1/3} \mathcal{E}_{j,\neq}^{1/2} \nonumber\\
&\lesssim \nu^{-1/2} \mathcal{E}_{j,\neq}^{1/2} \mathcal{D}_{\omega,3}^{1/2} \mathcal{D}_{j,5}^{1/2}. \label{tao295}
\end{align}
Combining \eqref{tao287}--\eqref{tao295} yields
\begin{align*}
N_{\neq,\neq}^{(5,1,2)} &\le  c_\beta e^{2\delta_0 \nu^{1/3} t} \nu^{1/3} \mathrm{Re}\left\langle |\partial_x|^{m-{2}/{3}}\partial_x \omega_{\neq}, \partial_y \phi_{\neq} \cdot |\partial_x|^{m-{2}/{3}} \partial_x\partial_y j_{\neq} \right\rangle\\
&\quad + C \nu^{-1/3} \mathcal{E}_{j,\neq}^{1/2} \mathcal{D}_{\omega,3}^{1/2} \mathcal{D}_{j,1}^{1/2} + C \nu^{-1/2} \mathcal{E}_{j,\neq}^{1/2} \mathcal{D}_{\omega,3}^{1/2} \mathcal{D}_{j,5}^{1/2},
\end{align*}
and hence
\begin{align*}
N_{\omega,b,j}^{(5,1)} &\le C \nu^{-1/2} \mathcal{E}_{j}^{1/2} \mathcal{D}_{\omega}^{1/2} \mathcal{D}_j^{1/2} + C \nu^{-1/2} \mathcal{E}_{\omega}^{1/2} \mathcal{D}_j\\
&\quad + c_\beta e^{2\delta_0 \nu^{1/3} t} \nu^{1/3} \mathrm{Re}\left\langle |\partial_x|^{m-{2}/{3}}\partial_x \omega_{\neq}, \partial_y \phi_{\neq} \cdot |\partial_x|^{m-{2}/{3}} \partial_x\partial_y j_{\neq} \right\rangle.
\end{align*}
Since $\omega_k=0$ on the walls, integration by parts in $y$ and $\mathrm{Re}\langle \ii k a,b\rangle=-\mathrm{Re}\langle a,\ii k b\rangle$ give $N_{\omega,b,j}^{(5,2)}=N_{\omega,b,j}^{(5,1)}$,
so that
\begin{align}
\mathcal{N}_{\omega,b,j}^{(5)} &\le C \nu^{-1/2} \mathcal{E}_{j}^{1/2} \mathcal{D}_{\omega}^{1/2} \mathcal{D}_j^{1/2} + C \nu^{-1/2} \mathcal{E}_{\omega}^{1/2} \mathcal{D}_j \nonumber\\
&\quad + 2 c_\beta e^{2\delta_0 \nu^{1/3} t} \nu^{1/3} \mathrm{Re}\left\langle |\partial_x|^{m-{2}/{3}}\partial_x \omega_{\neq}, \partial_y \phi_{\neq} \cdot |\partial_x|^{m-{2}/{3}} \partial_x\partial_y j_{\neq} \right\rangle. \label{tao299}
\end{align}

For the hydrodynamic transport term, set $j=\omega$ and $\phi=\psi$ in the preceding transport estimates. The estimates of the first four components and of the fifth-component remainders then give $C\nu^{-1/2}\mathcal E_\omega^{1/2}\mathcal D_\omega$. For the principal term, integration by parts gives, up to sign,
\begin{align*}
&2c_\beta e^{2\delta_0\nu^{1/3}t}\nu^{1/3}\mathrm{Re}\langle |\partial_x|^{m-2/3}\partial_x\omega_{\neq},
\partial_y\psi_{\neq}\,|\partial_x|^{m-2/3}\partial_x\partial_y\omega_{\neq}\rangle\\
&=-c_\beta e^{2\delta_0\nu^{1/3}t}\nu^{1/3}\int_\Omega \partial_y^2\psi_{\neq}\,\big||\partial_x|^{m-2/3}\partial_x\omega_{\neq}\big|^2\, \frac{\mathrm{d}x\,\mathrm{d}y}{2\pi}.
\end{align*}
By $\|\partial_y^2\Delta_k^{-1}(\omega_k, j_k)\|_{L^\infty_y}+\|(\partial_y^2+k^2)\Delta_k^{-1}(\omega_k, j_k)\|_{L^\infty_y}\lesssim\|(\omega_k, j_k)\|_{L^\infty_y}$ and \eqref{tao188}, its absolute value is bounded by $C\nu^{-1/6}\mathcal E_{\omega,\neq}^{1/2}\mathcal D_{\omega,3}$. Hence
\begin{align}\label{tao176}
\sum_{i=1}^5\mathcal N_{\omega,u,\omega}^{(i)}\lesssim\nu^{-1/2}\mathcal E_\omega^{1/2}\mathcal D_\omega.
\end{align}

Combining \eqref{tao168}, \eqref{tao172}, \eqref{tao176}, \eqref{tao220}, \eqref{tao258}, and \eqref{tao299} yields \eqref{tao302}.
\end{proof}
We next estimate the nonzero current modes, retaining the Lorentz term that cancels its counterpart in \eqref{tao302}.
\begin{lemma}\label{lem:j-neq}
For $m>2/3$, the nonzero current modes satisfy
\begin{align}
&\frac{d}{dt} \mathcal{E}_{j,\neq} + \left(\frac{1}{8} -  2C_0\delta_0\right)\mathcal{D}_{j,\neq} \nonumber\\
&\quad\le  2 c_\beta e^{2\delta_0 \nu^{1/3} t} \nu^{1/3} \mathrm{Re}\left\langle |\partial_x|^{m-{2}/{3}}\partial_x j_{\neq}, \partial_y \phi_{\neq} \cdot |\partial_x|^{m-{2}/{3}} \partial_x\partial_y \omega_{\neq} \right\rangle \nonumber\\
&\qquad + C \nu^{-1/2} \mathcal{E}_{j}^{1/2} \mathcal{D}_\omega^{1/2} \mathcal{D}_j^{1/2} + C \nu^{-1/2} \mathcal{E}_{\omega}^{1/2} \mathcal{D}_j  + C_L \nu^{-4/3} \mathcal{D}_{h,\neq}. \label{tao371}
\end{align}
\end{lemma}

\begin{proof}
For the nonzero current modes, differentiating $\mathcal{E}_{j,\neq}$ gives
\begin{align}
\frac{d}{dt} \mathcal{E}_{j,\neq} = e^{2\delta_0 \nu^{1/3} t} \sum_{k \neq 0} |k|^{2m} \frac{d}{dt} \mathcal{E}_k[j_k] + 2\delta_0\nu^{1/3} \mathcal{E}_{j,\neq} \triangleq \mathcal{L}_{j,\neq} + \mathcal{N}_{j,\neq} + 2\delta_0\nu^{1/3} \mathcal{E}_{j,\neq}, \label{tao304}
\end{align}
where, writing $\mathcal{L}_{j,k} = \nu \Delta_k j_k - \ii ky j_k - 2\ii k\partial_y \phi_k$, the linear part $\mathcal{L}_{j,\neq}$ is given by
\begin{align}
\mathcal{L}_{j,\neq} &= 2 e^{2\delta_0 \nu^{1/3} t} \sum_{k \neq 0} |k|^{2m} \mathrm{Re} \langle j_k, \mathcal{L}_{j,k} \rangle + 2 c_\tau e^{2\delta_0 \nu^{1/3} t} \sum_{k \neq 0} |k|^{2m} \mathrm{Re} \langle j_k, \mathcal{J}_k[\mathcal{L}_{j,k}] \rangle \nonumber\\
&\quad + 2 c_\alpha e^{2\delta_0 \nu^{1/3} t} \nu^{2/3} \sum_{k \neq 0} |k|^{2m-{2}/{3}} \mathrm{Re} \langle \partial_y j_k, \partial_y \mathcal{L}_{j,k} \rangle \nonumber\\
&\quad + 2 c_\alpha c_\tau e^{2\delta_0 \nu^{1/3} t} \nu^{2/3} \sum_{k \neq 0} |k|^{2m-{2}/{3}} \mathrm{Re} \langle \partial_y j_k, \mathcal{J}_k[\partial_y\mathcal{L}_{j,k}] \rangle \nonumber\\
&\quad + c_\beta e^{2\delta_0 \nu^{1/3} t} \nu^{1/3} \sum_{k \neq 0} |k|^{2m-{4}/{3}} \left[ \mathrm{Re} \langle \ii k j_k, \partial_y \mathcal{L}_{j,k} \rangle + \mathrm{Re} \langle \ii k\mathcal{L}_{j,k}, \partial_y j_k \rangle \right], \label{tao305}
\end{align}
and $\mathcal{N}_{j,\neq}$ is obtained by replacing $\mathcal{L}_{j,k}$ in \eqref{tao305} with the nonlinear forcing $\mathcal{N}_{j,k} = -B_k[u,j] + B_k[b,\omega] - Q_k$.

By the linear hypocoercive estimate \eqref{tao80} established in Section~\ref{sec:linear}, we have
\begin{align}
\mathcal{L}_{j,\neq} + 2\delta_0\nu^{1/3} \mathcal{E}_{j,\neq} \le -\left( \frac{1}{8} - 2C_0\delta_0 \right) \mathcal{D}_{j,\neq} + C_L \nu^{-4/3}  \mathcal{D}_{h,\neq}. \label{tao308}
\end{align}
Furthermore, recalling the bilinear transport notation $B_k[v,g] = (v \cdot \nabla g)_k$ from \eqref{tao173}, we decompose the nonlinear functional $\mathcal{N}_{j,\neq}$ into three distinct parts:
\begin{align}
\mathcal{N}_{j,\neq} &= -2 e^{2\delta_0 \nu^{1/3} t} \sum_{k \neq 0} |k|^{2m} \mathrm{Re} \langle j_k, B_k[u,j] \rangle - 2 c_\tau e^{2\delta_0 \nu^{1/3} t} \sum_{k \neq 0} |k|^{2m} \mathrm{Re} \langle j_k, \mathcal{J}_k[B_k[u,j]] \rangle \nonumber\\
&\quad - 2 c_\alpha e^{2\delta_0 \nu^{1/3} t} \nu^{2/3} \sum_{k \neq 0} |k|^{2m-{2}/{3}} \mathrm{Re} \langle \partial_y j_k, \partial_y B_k[u,j] \rangle \nonumber\\
&\quad - 2 c_\alpha c_\tau e^{2\delta_0 \nu^{1/3} t} \nu^{2/3} \sum_{k \neq 0} |k|^{2m-{2}/{3}} \mathrm{Re} \langle \partial_y j_k, \mathcal{J}_k[\partial_y B_k[u,j]] \rangle \nonumber\\
&\quad - c_\beta e^{2\delta_0 \nu^{1/3} t} \nu^{1/3} \sum_{k \neq 0} |k|^{2m-{4}/{3}} \left[ \mathrm{Re} \langle \ii k j_k, \partial_y B_k[u,j] \rangle + \mathrm{Re} \langle \ii k B_k[u,j], \partial_y j_k \rangle \right] \nonumber\\
&\quad + 2 e^{2\delta_0 \nu^{1/3} t} \sum_{k \neq 0} |k|^{2m} \mathrm{Re} \langle j_k, B_k[b,\omega] \rangle + 2 c_\tau e^{2\delta_0 \nu^{1/3} t} \sum_{k \neq 0} |k|^{2m} \mathrm{Re} \langle j_k, \mathcal{J}_k[B_k[b,\omega]] \rangle \nonumber\\
&\quad + 2 c_\alpha e^{2\delta_0 \nu^{1/3} t} \nu^{2/3} \sum_{k \neq 0} |k|^{2m-{2}/{3}} \mathrm{Re} \langle \partial_y j_k, \partial_y B_k[b,\omega] \rangle \nonumber\\
&\quad + 2 c_\alpha c_\tau e^{2\delta_0 \nu^{1/3} t} \nu^{2/3} \sum_{k \neq 0} |k|^{2m-{2}/{3}} \mathrm{Re} \langle \partial_y j_k, \mathcal{J}_k[\partial_y B_k[b,\omega]] \rangle \nonumber\\
&\quad + c_\beta e^{2\delta_0 \nu^{1/3} t} \nu^{1/3} \sum_{k \neq 0} |k|^{2m-{4}/{3}} \left[ \mathrm{Re} \langle \ii k j_k, \partial_y B_k[b,\omega] \rangle + \mathrm{Re} \langle \ii k B_k[b,\omega], \partial_y j_k \rangle \right] \nonumber\\
&\quad - 2 e^{2\delta_0 \nu^{1/3} t} \sum_{k \neq 0} |k|^{2m} \mathrm{Re} \langle j_k, Q_k \rangle - 2 c_\tau e^{2\delta_0 \nu^{1/3} t} \sum_{k \neq 0} |k|^{2m} \mathrm{Re} \langle j_k, \mathcal{J}_k[Q_k] \rangle \nonumber\\
&\quad - 2 c_\alpha e^{2\delta_0 \nu^{1/3} t} \nu^{2/3} \sum_{k \neq 0} |k|^{2m-{2}/{3}} \mathrm{Re} \langle \partial_y j_k, \partial_y Q_k \rangle \nonumber\\
&\quad - 2 c_\alpha c_\tau e^{2\delta_0 \nu^{1/3} t} \nu^{2/3} \sum_{k \neq 0} |k|^{2m-{2}/{3}} \mathrm{Re} \langle \partial_y j_k, \mathcal{J}_k[\partial_y Q_k] \rangle \nonumber\\
&\quad - c_\beta e^{2\delta_0 \nu^{1/3} t} \nu^{1/3} \sum_{k \neq 0} |k|^{2m-{4}/{3}} \left[ \mathrm{Re} \langle \ii k j_k, \partial_y Q_k \rangle + \mathrm{Re} \langle \ii k Q_k, \partial_y j_k \rangle \right] \nonumber\\
&\triangleq \mathcal{N}_{j,u,j} + \mathcal{N}_{j,b,\omega} + \mathcal{N}_{j,Q}. \label{tao310}
\end{align}
The estimate of $\mathcal N_{j,u,j}$ can be carried out
in a similar manner to that of $\mathcal N_{\omega,b,j}$
in Lemma~\ref{lem:omega-neq}, with the testing variable
$\omega$ replaced by $j$ and the advecting potential
$\phi$ replaced by $\psi$.
More precisely, proceeding as in the derivation of
\eqref{tao220} and \eqref{tao258}, we can bound the first
four energy components by
$$
	C\nu^{-1/2}\Big(
	\mathcal E_\omega^{1/2}\mathcal D_j
	+\mathcal E_j^{1/2}\mathcal D_\omega^{1/2}
	\mathcal D_j^{1/2}\Big).
$$
For the fifth component, the commutator terms can
be treated as in \eqref{tao287}--\eqref{tao295}.
The only difference lies in the treatment of the
principal term. Applying integration by parts yields
	\begin{align*}
	&\left|2c_\beta e^{2\delta_0\nu^{1/3}t}
	\nu^{1/3}\mathrm{Re}
	\langle |\partial_x|^{m-2/3}\partial_x j_{\neq},\partial_y\psi_{\neq}\partial_y |\partial_x|^{m-2/3}\partial_x j_{\neq} \rangle
	\right|\\
	&\quad\leq c_\beta e^{2\delta_0\nu^{1/3}t}
	\nu^{1/3}
	\|\partial_y^2\psi_{\neq}\|_{L^\infty}
	\||\partial_x|^{m-2/3}\partial_x j_{\neq}\|_{L^2}^2\\
	&\quad\lesssim
	\nu^{-1/6}\mathcal E_\omega^{1/2}\mathcal D_{j,3},
	\end{align*}
where we have used $\partial_y^2\psi_{\neq}=\omega_{\neq}-\partial_x^2\psi_{\neq}$, the elliptic estimate and \eqref{tao188}. Combining the above estimates, we arrive at
\begin{align}
\mathcal{N}_{j,u,j} &\lesssim \nu^{-1/2} \mathcal{E}_\omega^{1/2} \mathcal{D}_j + \nu^{-1/2} \mathcal{E}_j^{1/2} \mathcal{D}_\omega^{1/2} \mathcal{D}_j^{1/2}. \label{tao312}
\end{align}
For $\mathcal N_{j,b,\omega}$, repeat the estimates for $\mathcal N_{\omega,b,j}$ with the testing and transported scalars exchanged, keeping $\phi$ as the advecting potential. The terms $T_1$--$T_8$ and the commutator remainder have the same bounds with these substitutions, yielding
\begin{align}
\mathcal{N}_{j,b,\omega} &\le  2 c_\beta e^{2\delta_0 \nu^{1/3} t} \nu^{1/3} \mathrm{Re}\left\langle |\partial_x|^{m-{2}/{3}}\partial_x j_{\neq}, \partial_y \phi_{\neq} \cdot |\partial_x|^{m-{2}/{3}} \partial_x\partial_y \omega_{\neq} \right\rangle \nonumber\\
&\quad + C \nu^{-1/2} \mathcal{E}_j^{1/2} \mathcal{D}_\omega^{1/2} \mathcal{D}_j^{1/2} + C \nu^{-1/2} \mathcal{E}_\omega^{1/2} \mathcal{D}_j. \label{tao315}
\end{align}

\subsubsection*{Estimate of the commutator term $\mathcal{N}_{j,Q}$}

It remains to estimate the five components of $\mathcal{N}_{j,Q}$ in \eqref{tao310}, which we denote by
\begin{align*}
\mathcal{N}_{j,Q} \triangleq \sum_{i=1}^5 N_{j,Q}^{(i)}.
\end{align*}
Expanding  $Q$ defined in \eqref{tao141} in horizontal Fourier modes gives
\begin{align}
Q_k = \sum_{\ell \in \mathbb{Z}} \Bigl[ -2 i \ell \partial_y \psi_\ell \left( (k-\ell)^2 \phi_{k-\ell} + \partial_y^2 \phi_{k-\ell} \right) + 2 \ii \ell \partial_y \phi_\ell \left( (k-\ell)^2 \psi_{k-\ell} + \partial_y^2 \psi_{k-\ell} \right) \Bigr]. \label{tao321}
\end{align}

We first estimate $N_{j,Q}^{(1)} + N_{j,Q}^{(2)}$. Substituting \eqref{tao321} into the definition of $N_{j,Q}^{(1)} + N_{j,Q}^{(2)}$ and splitting the sum into $\ell = 0$ (which vanishes identically due to the factor $\ii \ell $), $\ell = k$, and $\ell \neq 0, k$, we obtain
\begin{align*}
N_{j,Q}^{(1)} + N_{j,Q}^{(2)} =& 4 e^{2\delta_0 \nu^{1/3} t} \sum_{k \neq 0} |k|^{2m} \mathrm{Re} \left\langle j_k, (1+c_\tau \mathcal{J}_k) [\ii k \partial_y \psi_k \partial_y^2 \phi_0] \right\rangle\\
& - 4 e^{2\delta_0 \nu^{1/3} t} \sum_{k \neq 0} |k|^{2m} \mathrm{Re} \left\langle j_k, (1+c_\tau \mathcal{J}_k) [\ii k \partial_y \phi_k \partial_y^2 \psi_0] \right\rangle\\
&+ 4 e^{2\delta_0 \nu^{1/3} t} \sum_{\substack{k \neq 0 \\ \ell \neq 0, k}} |k|^{2m} \mathrm{Re} \left\langle j_k, (1+c_\tau \mathcal{J}_k) \left[ \ii \ell \partial_y \psi_\ell \cdot \left( (k-\ell)^2 \phi_{k-\ell} + \partial_y^2 \phi_{k-\ell} \right) \right] \right\rangle\\
& - 4 e^{2\delta_0 \nu^{1/3} t} \sum_{\substack{k \neq 0 \\ \ell \neq 0, k}} |k|^{2m} \mathrm{Re} \left\langle j_k, (1+c_\tau \mathcal{J}_k) \left[ \ii \ell \partial_y \phi_\ell \cdot \left( (k-\ell)^2 \psi_{k-\ell} + \partial_y^2 \psi_{k-\ell} \right) \right] \right\rangle\\
\triangleq& M_1 +M_2 + M_3 + M_4.
\end{align*}
By Cauchy-Schwarz  inequality,  \eqref{tao26} and  Lemma \ref{lem:aux1}, the zero-mode interaction terms $M_1$ and $M_2$  satisfy
\begin{align}
M_1+M_2&\lesssim e^{2\delta_0 \nu^{1/3} t} \sum_{k \neq 0} \left( |k|^m \|j_k\|_{L^2_y} \right) \left( |k|^{m+1} \|\partial_y \phi_k\|_{L^2_y} \right) \|\partial_y^2 \psi_0\|_{L^\infty_y}\nonumber\\
&\quad + e^{2\delta_0 \nu^{1/3} t} \sum_{k \neq 0} \left( |k|^m \|j_k\|_{L^2_y} \right) \left( |k|^{m+1} \|\partial_y \psi_k\|_{L^2_y} \right) \|\partial_y^2 \phi_0\|_{L^\infty_y}\nonumber\\
&\lesssim \nu^{-1/6}\nu^{-1/6} \mathcal{E}_{j,0}^{1/2} \mathcal{D}_{j,3}^{1/2} \mathcal{D}_{\omega,4}^{1/2} + \nu^{-1/3} \mathcal{E}_{\omega,0}^{1/2} \mathcal{D}_{j,3}^{1/2} \mathcal{D}_{j,4}^{1/2} \nonumber\\
&\lesssim \nu^{-1/3} \left( \mathcal{E}_{j,0}^{1/2} \mathcal{D}_{j,3}^{1/2} \mathcal{D}_{\omega,4}^{1/2} + \mathcal{E}_{\omega,0}^{1/2} \mathcal{D}_{j,3}^{1/2} \mathcal{D}_{j,4}^{1/2} \right). \label{tao330}
\end{align}
Next, for the nonzero-mode interaction $M_3$, using the elliptic bound $$\|((k-\ell)^2 + \partial_y^2)\phi_{k-\ell}\|_{L^2_y} \le \|j_{k-\ell}\|_{L^2_y},$$ the triangle inequality $|k|^m \lesssim |\ell|^m + |k-\ell|^m$, and Lemma \ref{lem:aux3}, we  obtain
\begin{align}
M_3 &\lesssim e^{2\delta_0 \nu^{1/3} t} \sum_{\substack{k \neq 0 \\ \ell \neq 0, k}} |k|^{2m} \|j_k\|_{L^2_y} \|\ii \ell \partial_y \psi_\ell\|_{L^\infty_y} \|j_{k-\ell}\|_{L^2_y} \nonumber\\
&\lesssim e^{2\delta_0 \nu^{1/3} t} \sum_{\substack{k \neq 0 \\ \ell \neq 0, k}} \left( |k|^m \|j_k\|_{L^2_y} \right) \left( |\ell|^{m}+ |k-\ell|^{m} \right) \|\ii \ell \partial_y \psi_\ell\|_{L^\infty_y} \|j_{k-\ell}\|_{L^2_y} \nonumber\\
&\lesssim \mathcal{E}_{j,\neq}^{1/2} \cdot \nu^{-1/3} \mathcal{D}_{\omega,5}^{1/2} \cdot \nu^{-1/6} \mathcal{D}_{j,3}^{1/2} \lesssim \nu^{-1/2} \mathcal{E}_{j,\neq}^{1/2} \mathcal{D}_{j,3}^{1/2} \mathcal{D}_{\omega,5}^{1/2}. \label{tao335}
\end{align}
By symmetry (interchanging $\psi$ and $\phi$), $M_4$ satisfies
\begin{align}
M_4 &\lesssim \nu^{-1/2} \mathcal{E}_{j,\neq}^{1/2} \mathcal{D}_{\omega,3}^{1/2} \mathcal{D}_{j,5}^{1/2}. \label{tao336}
\end{align}
Combining \eqref{tao330}, \eqref{tao335}, and \eqref{tao336} gives
\begin{align}
N_{j,Q}^{(1)} + N_{j,Q}^{(2)} &\lesssim \nu^{-1/3} \left( \mathcal{E}_{j,0}^{1/2} \mathcal{D}_{j,3}^{1/2} \mathcal{D}_{\omega,4}^{1/2} + \mathcal{E}_{\omega,0}^{1/2} \mathcal{D}_{j,3}^{1/2} \mathcal{D}_{j,4}^{1/2} \right) \nonumber\\
&\quad + \nu^{-1/2} \mathcal{E}_{j,\neq}^{1/2} \mathcal{D}_{j,3}^{1/2} \mathcal{D}_{\omega,5}^{1/2} + \nu^{-1/2} \mathcal{E}_{j,\neq}^{1/2} \mathcal{D}_{\omega,3}^{1/2} \mathcal{D}_{j,5}^{1/2}. \label{tao337}
\end{align}

Second, we estimate the higher-order derivative terms $N_{j,Q}^{(3)} + N_{j,Q}^{(4)}$. Decomposing the frequency sum as before into $\ell = 0$ (which vanishes), $\ell = k$, and $\ell \neq 0, k$, we write
\begin{align*}
&N_{j,Q}^{(3)} + N_{j,Q}^{(4)} \nn\\
&\quad= 4 c_\alpha e^{2\delta_0 \nu^{1/3} t} \nu^{2/3} \sum_{k \neq 0} |k|^{2m-{2}/{3}} \mathrm{Re} \langle \partial_y j_k, (1+c_\tau \mathcal{J}_k)[\partial_y (\ii k \partial_y \psi_k \cdot \partial_y^2 \phi_0)] \rangle\\
&\qquad - 4 c_\alpha e^{2\delta_0 \nu^{1/3} t} \nu^{2/3} \sum_{k \neq 0} |k|^{2m-{2}/{3}} \mathrm{Re} \langle \partial_y j_k, (1+c_\tau \mathcal{J}_k)[\partial_y (\ii k \partial_y \phi_k \cdot \partial_y^2 \psi_0)] \rangle\\
&\qquad + 4 c_\alpha e^{2\delta_0 \nu^{1/3} t} \nu^{2/3} \sum_{\substack{k \neq 0 \\ \ell \neq 0, k}} |k|^{2m-{2}/{3}} \mathrm{Re} \bigl\langle \partial_y j_k,(1+c_\tau \mathcal{J}_k)[\partial_y (\ii \ell \partial_y \psi_\ell \cdot [(k-\ell)^2 \phi_{k-\ell} + \partial_y^2 \phi_{k-\ell}])] \bigr\rangle\\
&\qquad - 4 c_\alpha e^{2\delta_0 \nu^{1/3} t} \nu^{2/3} \sum_{\substack{k \neq 0 \\ \ell \neq 0, k}} |k|^{2m-{2}/{3}} \mathrm{Re} \bigl\langle \partial_y j_k,(1+c_\tau \mathcal{J}_k)[\partial_y (\ii \ell \partial_y \phi_\ell \cdot [(k-\ell)^2 \psi_{k-\ell} + \partial_y^2 \psi_{k-\ell}])] \bigr\rangle\\
&\quad\triangleq M_5+M_6 + M_7 + M_8.
\end{align*}
Note that on the walls $y = \pm 1$, we have $Q_k|_{y=\pm 1} = 0$ because $\partial_y^2 \phi_0 = \partial_y^2 \psi_0 = 0$ and $((k-\ell)^2 + \partial_y^2)(\phi_{k-\ell}, \psi_{k-\ell}) = (j_{k-\ell}, \omega_{k-\ell}) = 0$ on $y = \pm 1$. Thus, integrating $\partial_y$ by parts onto $(1+c_\tau \mathcal{J}_k)\partial_y j_k$ produces no boundary terms. Using \eqref{tao26} and Lemma \ref{lem:aux1}, we bound $M_5+M_6$ by
\begin{align}
M_5+M_6\nonumber&\lesssim \nu^{2/3} e^{2\delta_0 \nu^{1/3} t} \sum_{k \neq 0} \left( |k|^{m-{1}/{3}} \left( 1 + \|\mathcal{J}_k\|_{L^2_y \to L^2_y} + |k|^{-1} \|[\partial_y,\mathcal{J}_k]\|_{L^2_y \to L^2_y} \right) \|\nabla_k\partial_y j_k\|_{L^2_y} \right) \nonumber\\
&\qquad\times \left( |k|^{m+\frac23} \|\partial_y \psi_k\|_{L^2_y} \right) \|\partial_y^2 \phi_0\|_{L^\infty_y} \nonumber\\
&\quad + \nu^{2/3} e^{2\delta_0 \nu^{1/3} t} \sum_{k \neq 0} \left( |k|^{m-{1}/{3}} \left( 1 + \|\mathcal{J}_k\|_{L^2_y \to L^2_y} + |k|^{-1} \|[\partial_y,\mathcal{J}_k]\|_{L^2_y \to L^2_y} \right) \|\nabla_k\partial_y j_k\|_{L^2_y} \right) \nonumber\\
&\qquad\times \left( |k|^{m+\frac23} \|\partial_y \phi_k\|_{L^2_y} \right) \|\partial_y^2 \psi_0\|_{L^\infty_y} \nonumber\\
&\lesssim \nu^{-1/3} \left( \mathcal{E}_{j,0}^{1/2} \mathcal{D}_{j,2}^{1/2} \mathcal{D}_{\omega,4}^{1/2} + \mathcal{E}_{\omega,0}^{1/2} \mathcal{D}_{j,2}^{1/2} \mathcal{D}_{j,4}^{1/2} \right). \label{tao345}
\end{align}
For $M_7$, we integrate $\partial_y$ by parts  and apply Lemma \ref{lem:aux3}:
\begin{align}
M_7&= 4 c_\alpha e^{2\delta_0 \nu^{1/3} t} \nu^{2/3} \sum_{\substack{k \neq 0 \\ \ell \neq 0, k}} |k|^{2m-{2}/{3}} \mathrm{Re} \bigl\langle \partial_y j_k,(1+c_\tau \mathcal{J}_k)[\partial_y (\ii \ell \partial_y \psi_\ell \cdot [(k-\ell)^2 \phi_{k-\ell} + \partial_y^2 \phi_{k-\ell}])] \bigr\rangle \nonumber\\
&\lesssim \nu^{2/3} e^{2\delta_0 \nu^{1/3} t} \sum_{\substack{k \neq 0 \\ \ell \neq 0, k}} \left( |k|^{m-{1}/{3}} \left( 1 + \|\mathcal{J}_k\|_{L^2_y \to L^2_y} + |k|^{-1} \|[\partial_y, \mathcal{J}_k]\|_{L^2_y \to L^2_y} \right) \|\nabla_k\partial_y j_k\|_{L^2_y} \right) \nonumber\\
&\quad \times \left( |\ell|^{m-{1}/{3}} + |k-\ell|^{m-{1}/{3}} \right) \|\ii \ell \partial_y \psi_\ell\|_{L^\infty_y} \|j_{k-\ell}\|_{L^2_y} \nonumber\\
&\lesssim \nu^{-1/2} \mathcal{E}_{j,\neq}^{1/2} \mathcal{D}_{j,2}^{1/2} \mathcal{D}_{\omega,5}^{1/2}. \label{tao350}
\end{align}
By symmetry, $M_8$ satisfies
\begin{align}
M_8 &\lesssim \nu^{-1/2} \mathcal{E}_{\omega,\neq}^{1/2} \mathcal{D}_{j,2}^{1/2} \mathcal{D}_{j,5}^{1/2}. \label{tao351}
\end{align}
Combining \eqref{tao345}, \eqref{tao350}, and \eqref{tao351}, we conclude that
\begin{align}
N_{j,Q}^{(3)} + N_{j,Q}^{(4)} \lesssim& \nu^{-1/3} \left( \mathcal{E}_{j,0}^{1/2} \mathcal{D}_{j,2}^{1/2} \mathcal{D}_{\omega,4}^{1/2} + \mathcal{E}_{\omega,0}^{1/2} \mathcal{D}_{j,2}^{1/2} \mathcal{D}_{j,4}^{1/2} \right)  + \nu^{-1/2} \mathcal{E}_{j,\neq}^{1/2} \mathcal{D}_{j,2}^{1/2} \mathcal{D}_{\omega,5}^{1/2}\nn\\
 &+ \nu^{-1/2} \mathcal{E}_{\omega,\neq}^{1/2} \mathcal{D}_{j,2}^{1/2} \mathcal{D}_{j,5}^{1/2}. \label{tao352}
\end{align}

Third, we estimate the cross-term contribution
\begin{align*}
N_{j,Q}^{(5)} &= - c_\beta e^{2\delta_0 \nu^{1/3} t} \nu^{1/3} \sum_{k \neq 0} |k|^{2m-{4}/{3}} \left[ \mathrm{Re} \langle \ii k j_k, \partial_y Q_k \rangle + \mathrm{Re} \langle \ii k Q_k, \partial_y j_k \rangle \right]\\
&\triangleq N_{j,Q}^{(5,1)} + N_{j,Q}^{(5,2)}.
\end{align*}
Since $Q_k|_{y=\pm 1} = 0$, integrating by parts in $N_{j,Q}^{(5,1)}$ shows that $N_{j,Q}^{(5,1)}$ and $N_{j,Q}^{(5,2)}$ have identical structures; it therefore suffices to estimate $N_{j,Q}^{(5,1)}$. Expanding $Q_k$ as in \eqref{tao321} and splitting into $\ell = 0$ (which vanishes), $\ell = k$, and $\ell \neq 0, k$ gives
\begin{align*}
N_{j,Q}^{(5,1)} &= 2 c_\beta e^{2\delta_0 \nu^{1/3} t} \nu^{1/3} \sum_{k \neq 0} |k|^{2m-{4}/{3}} \mathrm{Re} \langle \ii k j_k, \partial_y (\ii k \partial_y \psi_k \cdot \partial_y^2 \phi_0) \rangle\\
&\quad - 2 c_\beta e^{2\delta_0 \nu^{1/3} t} \nu^{1/3} \sum_{k \neq 0} |k|^{2m-{4}/{3}} \mathrm{Re} \langle \ii k j_k, \partial_y (\ii k \partial_y \phi_k \cdot \partial_y^2 \psi_0) \rangle\\
&\quad + 2 c_\beta e^{2\delta_0 \nu^{1/3} t} \nu^{1/3} \sum_{\substack{k \neq 0 \\ \ell \neq 0, k}} |k|^{2m-{4}/{3}} \mathrm{Re} \langle \ii k j_k, \partial_y (\ii\ell \partial_y \psi_\ell [(k-\ell)^2 \phi_{k-\ell} + \partial_y^2 \phi_{k-\ell}]) \rangle\\
&\quad - 2 c_\beta e^{2\delta_0 \nu^{1/3} t} \nu^{1/3} \sum_{\substack{k \neq 0 \\ \ell \neq 0, k}} |k|^{2m-{4}/{3}} \mathrm{Re} \langle \ii k j_k, \partial_y (\ii\ell \partial_y \phi_\ell [(k-\ell)^2 \psi_{k-\ell} + \partial_y^2 \psi_{k-\ell}]) \rangle\\
&\triangleq M_9+M_{10} +M_{11} + M_{12}.
\end{align*}
Integrating $\partial_y$ by parts onto $j_k$ and applying Lemma \ref{lem:aux1}, we bound the zero-mode part $M_9+M_{10}$ by
\begin{align}
M_9+M_{10} &\lesssim e^{2\delta_0 \nu^{1/3} t} \nu^{1/3} \sum_{k \neq 0} |k|^m \|\partial_y j_k\|_{L^2_y} |k|^{m+\frac23} \|\partial_y \psi_k\|_{L^2_y} \|\partial_y^2 \phi_0\|_{L^\infty_y} \nonumber\\
&\quad + e^{2\delta_0 \nu^{1/3} t} \nu^{1/3} \sum_{k \neq 0} |k|^m \|\partial_y j_k\|_{L^2_y} |k|^{m+\frac23} \|\partial_y \phi_k\|_{L^2_y} \|\partial_y^2 \psi_0\|_{L^\infty_y} \nonumber\\
&\lesssim \nu^{1/3} \cdot \nu^{-1/2} \cdot \nu^{-1/6} \mathcal{D}_{j,1}^{1/2} \left( \mathcal{D}_{\omega,4}^{1/2} \mathcal{E}_{j,0}^{1/2} + \mathcal{D}_{j,4}^{1/2} \mathcal{E}_{\omega,0}^{1/2} \right) \nonumber\\
&\lesssim \nu^{-1/3} \mathcal{D}_{j,1}^{1/2} \left( \mathcal{D}_{\omega,4}^{1/2} \mathcal{E}_{j,0}^{1/2} + \mathcal{D}_{j,4}^{1/2} \mathcal{E}_{\omega,0}^{1/2} \right). \label{tao363}
\end{align}
For $M_{11}$, integrating $\partial_y$ by parts onto $j_k$ and splitting into $\Omega_{LH}$ and $\Omega_{HL}$ via Lemma \ref{lem:aux4} gives
\begin{align*}
M_{11} \Big|_{\Omega_{LH}} &\lesssim \nu^{1/3} e^{2\delta_0 \nu^{1/3} t} \sum_{(k,\ell)\in \Omega_{LH}} \left(|k|^m \|\partial_y j_k\|_{L^2_y}\right) \left(|\ell|^{m+\frac23} \|\partial_y \psi_{\ell}\|_{L^2_y}\right) \|j_{k-\ell}\|_{L^\infty_y}\\
&\lesssim \nu^{1/3} \cdot \nu^{-1/2} \cdot \nu^{-1/6} \mathcal{E}_{j,\neq}^{1/2} \mathcal{D}_{j,1}^{1/2} \mathcal{D}_{\omega,4}^{1/2} \lesssim \nu^{-1/3} \mathcal{E}_{j,\neq}^{1/2} \mathcal{D}_{j,1}^{1/2} \mathcal{D}_{\omega,4}^{1/2},
\end{align*}
and
\begin{align*}
M_{11} \Big|_{\Omega_{HL}} &\lesssim \nu^{1/3} e^{2\delta_0 \nu^{1/3} t} \sum_{(k,\ell)\in \Omega_{HL}} \left(|k|^m \|\partial_y j_k\|_{L^2_y}\right) \|\ii \ell \partial_y \psi_\ell\|_{L^\infty_y} |k-\ell|^{m-\frac13} \|j_{k-\ell}\|_{L^2_y}\\
&\lesssim \nu^{1/3} \cdot \nu^{-1/2} \mathcal{D}_{j,1}^{1/2} \mathcal{E}_{j,\neq}^{1/2} \sum_{\ell \neq 0} \|\ii \ell \partial_y \psi_\ell\|_{L^\infty_y}\\
&\lesssim \nu^{1/3} \cdot \nu^{-1/2} \cdot \nu^{-1/3} \mathcal{D}_{j,1}^{1/2} \mathcal{E}_{j,\neq}^{1/2} \mathcal{D}_{\omega,5}^{1/2} \lesssim \nu^{-1/2} \mathcal{D}_{j,1}^{1/2} \mathcal{E}_{j,\neq}^{1/2} \mathcal{D}_{\omega,5}^{1/2}.
\end{align*}
Hence,
\begin{align}
M_{11} &\lesssim \nu^{-1/2} \mathcal{E}_{j,\neq}^{1/2} \mathcal{D}_{j,1}^{1/2} \left( \mathcal{D}_{\omega,4}^{1/2} + \mathcal{D}_{\omega,5}^{1/2} \right), \label{tao368}
\end{align}
and by symmetry,
\begin{align}
M_{12} &\lesssim \nu^{-1/2} \mathcal{E}_{\omega,\neq}^{1/2} \mathcal{D}_{j,1}^{1/2} \left( \mathcal{D}_{j,4}^{1/2} + \mathcal{D}_{j,5}^{1/2} \right). \label{tao369}
\end{align}
Collecting \eqref{tao363}, \eqref{tao368}, and \eqref{tao369} yields
\begin{align}
N_{j,Q}^{(5)} &\lesssim \nu^{-1/3} \mathcal{D}_{j,1}^{1/2} \left( \mathcal{D}_{\omega,4}^{1/2} \mathcal{E}_{j,0}^{1/2} + \mathcal{D}_{j,4}^{1/2} \mathcal{E}_{\omega,0}^{1/2} \right) + \nu^{-1/2} \mathcal{E}_{j,\neq}^{1/2} \mathcal{D}_{j,1}^{1/2} \left( \mathcal{D}_{\omega,4}^{1/2} + \mathcal{D}_{\omega,5}^{1/2} \right) \nonumber\\
&\quad + \nu^{-1/2} \mathcal{E}_{\omega,\neq}^{1/2} \mathcal{D}_{j,1}^{1/2} \left( \mathcal{D}_{j,4}^{1/2} + \mathcal{D}_{j,5}^{1/2} \right). \label{tao370}
\end{align}

Combining \eqref{tao304}, \eqref{tao308}, \eqref{tao312}, \eqref{tao315}, \eqref{tao337}, \eqref{tao352}, and \eqref{tao370} gives \eqref{tao371}.
\end{proof}

To control the stretching term in \eqref{tao371}, we estimate the magnetic potential energy.
\begin{lemma}\label{lem:h-neq}
For $m>2/3$, the rescaled magnetic potential satisfies
\begin{align}
&\frac{d}{dt} \mathcal{E}_{h,\neq} + \left(\frac{1}{8} - 2C_0\delta_0\right) \mathcal{D}_{h,\neq} \nonumber\\
&\quad\le C_h \nu^{-1/2} \mathcal{E}_{\omega}^{1/2}\mathcal{D}_{h,\neq} + C_h\nu^{-1/6} \mathcal{E}_{\phi,0}^{1/2} \mathcal{D}_{h,\neq}^{1/2} \mathcal{D}_{\omega,\neq}^{1/2} + C_h \nu^{-1/2}\mathcal{E}_{h,\neq}^{1/2} \mathcal{D}_{h,\neq}^{1/2} \mathcal{D}_{\omega,\neq}^{1/2}. \label{tao462}
\end{align}
\end{lemma}

\begin{proof}
The rescaled magnetic potential $h_k=|k|^{2/3}\phi_k$ satisfies
\begin{align}\label{tao374}
\partial_t h_k + \ii k y h_k - \nu \Delta_k h_k &= -|k|^{{2}/{3}} (\nabla^\perp \psi \cdot \nabla \phi)_k.
\end{align}
Differentiating $\mathcal{E}_{h,\neq} $ in time along \eqref{tao374}, we write
\begin{align}
\frac{d}{dt} \mathcal{E}_{h,\neq} &= e^{2\delta_0 \nu^{1/3} t} \sum_{k \neq 0} |k|^{2m} \frac{d}{dt} \mathcal{E}_k[h_k] + 2\delta_0 \nu^{1/3} \mathcal{E}_{h,\neq} \triangleq \mathcal{L}_{h,\neq} + \mathcal{N}_{h,\neq} + 2\delta_0 \nu^{1/3} \mathcal{E}_{h,\neq}, \label{tao375}
\end{align}
where, with $\mathcal{L}_{h,k} = \nu \Delta_k h_k - \ii ky h_k$, the linear part $\mathcal{L}_{h,\neq}$ is given by
\begin{align*}
\mathcal{L}_{h,\neq} &= 2 e^{2\delta_0 \nu^{1/3} t} \sum_{k \neq 0} |k|^{2m} \mathrm{Re} \langle h_k, \mathcal{L}_{h,k} \rangle + 2 c_\alpha e^{2\delta_0 \nu^{1/3} t} \nu^{2/3} \sum_{k \neq 0} |k|^{2m-{2}/{3}} \mathrm{Re} \langle \partial_y h_k, \partial_y \mathcal{L}_{h,k} \rangle\\
&\quad + c_\beta e^{2\delta_0 \nu^{1/3} t} \nu^{1/3} \sum_{k \neq 0} |k|^{2m-{4}/{3}} \left[ \mathrm{Re} \langle \ii k h_k, \partial_y \mathcal{L}_{h,k} \rangle + \mathrm{Re} \langle \ii k \mathcal{L}_{h,k}, \partial_y h_k \rangle \right].
\end{align*}
By the linear hypocoercive estimate \eqref{tao86}, we have
\begin{align}
\mathcal{L}_{h,\neq} + 2\delta_0 \nu^{1/3} \mathcal{E}_{h,\neq} &\le -\left(\frac{1}{8} - 2C_0\delta_0\right) \mathcal{D}_{h,\neq}. \label{tao378}
\end{align}
Meanwhile, using the bilinear notation $B_k[u,\phi] = (\nabla^\perp \psi \cdot \nabla \phi)_k$, the nonlinear functional $\mathcal{N}_{h,\neq}$ decomposes into three terms:
\begin{align}
\mathcal{N}_{h,\neq} &= -2 e^{2\delta_0 \nu^{1/3} t} \sum_{k \neq 0} |k|^{2m} \mathrm{Re} \langle h_k, |k|^{{2}/{3}} B_k[u, \phi] \rangle \nonumber\\
&\quad - 2 c_\alpha e^{2\delta_0 \nu^{1/3} t} \nu^{2/3} \sum_{k \neq 0} |k|^{2m-{2}/{3}} \mathrm{Re} \langle \partial_y h_k, |k|^{{2}/{3}} \partial_y B_k[u, \phi] \rangle \nonumber\\
&\quad - c_\beta e^{2\delta_0 \nu^{1/3} t} \nu^{1/3} \sum_{k \neq 0} |k|^{2m-{4}/{3}} \left[ \mathrm{Re} \langle \ii k h_k, |k|^{{2}/{3}} \partial_y B_k[u, \phi] \rangle + \mathrm{Re} \langle \ii k |k|^{{2}/{3}} B_k[u, \phi], \partial_y h_k \rangle \right] \nonumber\\
&\triangleq \mathcal{N}_{h}^{(1)} + \mathcal{N}_{h}^{(2)} + \mathcal{N}_{h}^{(3)}. \label{tao379}
\end{align}

We next estimate the three energy contributions together, since $B_k[u,\phi]$ vanishes on the walls, integration by parts gives
\begin{align*}
\langle\partial_yh_k,\partial_y B_k[u,\phi]\rangle
&=-\langle\partial_y^2h_k,B_k[u,\phi]\rangle,\\
\operatorname{Re}\langle\ii kh_k,\partial_y B_k[u,\phi]\rangle
&=\operatorname{Re}\langle\ii kB_k[u,\phi],\partial_y h_k\rangle.
\end{align*}
For the first identity we use the zero trace of $B_k[u,\phi]$; for the second we use integration by parts and the symmetry of the real inner product.
By Cauchy--Schwarz and the definitions of the three dissipations,
\begin{align}
|\mathcal N_h^{(1)}|&\lesssim\nu^{-1/6}e^{\delta_0\nu^{1/3}t}\mathcal D_{h,3}^{1/2}\Big(\sum_{k\ne0}|k|^{2m+2/3}\|B_k[u,\phi]\|_{L_y^2}^2\Big)^{1/2},\label{tao400}\\
|\mathcal N_h^{(2)}|&\lesssim\nu^{-1/6}e^{\delta_0\nu^{1/3}t}\mathcal D_{h,2}^{1/2}\Big(\sum_{k\ne0}|k|^{2m+2/3}\|B_k[u,\phi]\|_{L_y^2}^2\Big)^{1/2},\label{tao433}\\
|\mathcal N_h^{(3)}|&\lesssim\nu^{-1/6}e^{\delta_0\nu^{1/3}t}\mathcal D_{h,1}^{1/2}\Big(\sum_{k\ne0}|k|^{2m+2/3}\|B_k[u,\phi]\|_{L_y^2}^2\Big)^{1/2}.\label{tao460}
\end{align}

\subsubsection*{Step 1: Zero-mode interactions}
The Fourier representation is
\begin{align*}
B_k[u,\phi]&=\partial_y\psi_0\,\ii k\phi_k-\ii k\psi_k\,\partial_y\phi_0+\sum_{\ell\ne0,k}\bigl(\partial_y\psi_\ell\,\ii(k-\ell)\phi_{k-\ell}-\ii\ell\psi_\ell\,\partial_y\phi_{k-\ell}\bigr).
\end{align*}
For the first zero-mode interaction, Lemmas~\ref{lem:aux1} and \ref{lem:aux2} give
\begin{align*}
e^{\delta_0\nu^{1/3}t}\Big(\sum_{k\ne0}|k|^{2m+2/3}\|\partial_y\psi_0\,k\phi_k\|_2^2\Big)^{1/2}
&\le\|\partial_y\psi_0\|_\infty e^{\delta_0\nu^{1/3}t}\Big(\sum_{k\ne0}|k|^{2m+4/3}\|h_k\|_2^2\Big)^{1/2}\\
&\lesssim\nu^{-1/3}\mathcal E_{\omega,0}^{1/2}\mathcal D_{h,1}^{1/4}\mathcal D_{h,3}^{1/4}.
\end{align*}
For the second one, \eqref{tao183} implies
\begin{align*}
e^{\delta_0\nu^{1/3}t}\Big(\sum_{k\ne0}|k|^{2m+2/3}\|k\psi_k\,\partial_y\phi_0\|_2^2\Big)^{1/2}
&\le\|\partial_y\phi_0\|_2 e^{\delta_0\nu^{1/3}t} \Big(\sum_{k\ne0}|k|^{2m+8/3}\|\psi_k\|_\infty^2\Big)^{1/2}\\
&\lesssim\mathcal E_{\phi,0}^{1/2}\mathcal D_{\omega,4}^{1/2}.
\end{align*}

\subsubsection*{Step 2: Nonzero-mode interactions}
We take $k,\ell,k-\ell \neq 0$ throughout this step.

\smallskip
\noindent\textit{Horizontal transport.}
Since $|k-\ell|\|\phi_{k-\ell}\|_2=|k-\ell|^{1/3}\|h_{k-\ell}\|_2$, we distribute the two frequency factors together:
$$
 |k|^{m+1/3}|k-\ell|^{1/3}\lesssim_m
 \begin{cases}
  |\ell|^{m+2/3},&|\ell|\ge |k-\ell|,\\
  |k-\ell|^{m+2/3},&|\ell|<|k-\ell|.
 \end{cases}
$$
Indeed, $|k|\le2\max\{|\ell|,|k-\ell|\}$. In the first case, the entire weight falls on $\partial_y\psi_\ell$, so that only the unweighted $\ell^1$ norm of $\|h_{k-\ell}\|_2$ is needed. By Cauchy--Schwarz and \eqref{tao31},
\begin{align*}
 \sum_{k-\ell}\|h_{k-\ell}\|_2
 &\le\Big(\sum_{k-\ell}|k-\ell|^{-2m}\Big)^{1/2}
      \Big(\sum_{k-\ell}|k-\ell|^{2m}\|h_{k-\ell}\|_2^2\Big)^{1/2}
 \lesssim_m e^{-\delta_0\nu^{1/3}t} \mathcal E_{h,\neq}^{1/2}.
\end{align*}
Here $2m>1$. Similarly, \eqref{tao186} and $\sum_\ell|\ell|^{-2m-1}<\infty$ give
$$
 \sum_\ell\|\partial_y\psi_\ell\|_\infty\lesssim_m e^{-\delta_0\nu^{1/3}t}\mathcal E_{\omega,\neq}^{1/2}.
$$
For the two weighted $\ell^2$ norms, use Lemma~\ref{lem:aux3} with $|\ell|^{4/3}\le|\ell|^{7/3}$, and Lemma~\ref{lem:aux2} for $h$, respectively:
\begin{align*}
e^{\delta_0\nu^{1/3}t} \Big(\sum_\ell|\ell|^{2m+4/3}\|\partial_y\psi_\ell\|_\infty^2\Big)^{1/2}
 &\lesssim\nu^{-1/3}\mathcal D_{\omega,5}^{1/2},\\
e^{\delta_0\nu^{1/3}t}\Big(\sum_{k-\ell}|k-\ell|^{2m+4/3}\|h_{k-\ell}\|_2^2\Big)^{1/2}
 &\lesssim\nu^{-1/3}\mathcal D_{h,1}^{1/4}\mathcal D_{h,3}^{1/4}.
\end{align*}
Then we obtain by Young's inequality
\begin{align*}
 &e^{\delta_0\nu^{1/3}t}\Big(\sum_k |k|^{2m+2/3}
   \Big\|\sum_{\ell }\partial_y\psi_\ell\,\ii ({k-\ell}) \phi_{k-\ell}\Big\|_2^2\Big)^{1/2}\\
 &\quad\lesssim_m e^{\delta_0\nu^{1/3}t}\Big(\sum_\ell|\ell|^{2m+4/3}\|\partial_y\psi_\ell\|_\infty^2\Big)^{1/2}
       \sum_{k-\ell}\|h_{k-\ell}\|_2\\
 &\qquad +e^{\delta_0\nu^{1/3}t}\sum_\ell\|\partial_y\psi_\ell\|_\infty
       \Big(\sum_{k-\ell}|{k-\ell}|^{2m+4/3}\|h_{k-\ell}\|_2^2\Big)^{1/2}\\
 &\quad\lesssim_m\nu^{-1/3}
   \big(\mathcal D_{\omega,5}^{1/2}\mathcal E_{h,\neq}^{1/2}
     +\mathcal E_{\omega,\neq}^{1/2}\mathcal D_{h,1}^{1/4}\mathcal D_{h,3}^{1/4}\big),
\end{align*}
where we used $e^{-\delta_0\nu^{1/3}t}\le1$ in the last step.

\smallskip
\noindent\textit{Vertical transport.}
Now $|k|^{m+1/3}\lesssim_m|\ell|^{m+1/3}+|{k-\ell}|^{m+1/3}$. Since $\partial_y\phi_{k-\ell}=|{k-\ell}|^{-2/3}\partial_y h_{k-\ell}$, we have
\begin{align*}
 \sum_{k-\ell}\|\partial_y\phi_{k-\ell}\|_2
 &\le\Big(\sum_{k-\ell} |{k-\ell}|^{-2m-2/3}\Big)^{1/2}
      \Big(\sum_{k-\ell} |{k-\ell}|^{2m-2/3}\|\partial_yh_{k-\ell}\|_2^2\Big)^{1/2}\\
 &\lesssim_m \nu^{-1/3}e^{-\delta_0\nu^{1/3}t}\mathcal E_{h,\neq}^{1/2},\\
 e^{\delta_0\nu^{1/3}t}\Big(\sum_{k-\ell}|{k-\ell}|^{2m+2/3}\|\partial_y\phi_{k-\ell}\|_2^2\Big)^{1/2}
 &=e^{\delta_0\nu^{1/3}t}\Big(\sum_{k-\ell}|{k-\ell}|^{2m-2/3}\|\partial_yh_{k-\ell}\|_2^2\Big)^{1/2}
 \lesssim\nu^{-1/3}\mathcal E_{h,\neq}^{1/2}.
\end{align*}
By \eqref{tao183}--\eqref{tao184} and $|\ell|^{8/3}\le|\ell|^3$,
$$
e^{\delta_0\nu^{1/3}t}\Big(\sum_\ell|\ell|^{2m+8/3}\|\psi_\ell\|_\infty^2\Big)^{1/2}
 +e^{\delta_0\nu^{1/3}t}\sum_\ell|\ell|\|\psi_\ell\|_\infty\lesssim_m\mathcal D_{\omega,4}^{1/2}.
$$
Applying Young's inequality again gives
\begin{align*}
 &e^{\delta_0\nu^{1/3}t}\Big(\sum_k |k|^{2m+2/3}
    \Big\|\sum_{\ell }\ii\ell\psi_\ell\,\partial_y\phi_{k-\ell}\Big\|_2^2\Big)^{1/2}\\
 &\quad\lesssim_m e^{\delta_0\nu^{1/3}t}\Big(\sum_\ell|\ell|^{2m+8/3}\|\psi_\ell\|_\infty^2\Big)^{1/2}
       \sum_{k-\ell}\|\partial_y\phi_{k-\ell}\|_2\\
 &\qquad+e^{\delta_0\nu^{1/3}t}\sum_\ell|\ell|\|\psi_\ell\|_\infty
       \Big(\sum_{k-\ell}|{k-\ell}|^{2m+2/3}\|\partial_y\phi_{k-\ell}\|_2^2\Big)^{1/2}\\
 &\quad\lesssim_m\nu^{-1/3}\mathcal E_{h,\neq}^{1/2}\mathcal D_{\omega,4}^{1/2}.
\end{align*}

Combining the zero- and nonzero-mode estimates, and using $\mathcal D_{h,1}^{1/4}\mathcal D_{h,3}^{1/4}\lesssim\mathcal D_{h,\neq}^{1/2}$, yields
\begin{align*}
e^{\delta_0\nu^{1/3}t}\Big(\sum_{k\ne0}|k|^{2m+2/3}\|B_k[u,\phi]\|_{L_y^2}^2\Big)^{1/2}\lesssim&\nu^{-1/3}\mathcal E_\omega^{1/2}\mathcal D_{h,\neq}^{1/2}
+\mathcal E_{\phi,0}^{1/2}\mathcal D_{\omega,\neq}^{1/2}+\nu^{-1/3}\mathcal E_{h,\neq}^{1/2}\mathcal D_{\omega,\neq}^{1/2}.
\end{align*}
The three bounds \eqref{tao400}, \eqref{tao433}, and \eqref{tao460} imply $$|\mathcal N_{h,\neq}|\lesssim\nu^{-1/6}e^{\delta_0\nu^{1/3}t}\mathcal D_{h,\neq}^{1/2}\Big(\sum_{k\ne0}|k|^{2m+2/3}\|B_k[u,\phi]\|_{L_y^2}^2\Big)^{1/2}.$$ Substitution into \eqref{tao375} and \eqref{tao378} proves \eqref{tao462}.
\end{proof}

\subsection{Completion of the proof of Theorem~\ref{thm:main}}\label{subsec:completion}
With both the zero-mode estimates (Lemmas~\ref{lem:omega0}--\ref{lem:phi0}) and the nonzero-mode estimates (Lemmas~\ref{lem:omega-neq}--\ref{lem:h-neq}) established, we are ready to assemble the total hypocoercive energy functional and close the bootstrap argument.

\begin{proof}[Proof of Theorem~\ref{thm:main}]
	We proceed in two steps: we first sum the nonzero vorticity and current bounds to cancel the top-order Lorentz cross terms, and then incorporate the zero modes and the rescaled magnetic potential energies to derive a closed differential inequality.
	
	Adding \eqref{tao302} and \eqref{tao371}, we observe that the two principal cross terms on their right-hand sides combine into an exact $y$-derivative:
\begin{align}
\mathcal{N}_{\omega,b,j} + \mathcal{N}_{j,b,\omega} \le&  2 c_\beta e^{2\delta_0 \nu^{1/3} t} \nu^{1/3} \mathrm{Re}\left\langle |\partial_x|^{m-{2}/{3}}\partial_x \omega_{\neq}, \partial_y \phi_{\neq} \cdot |\partial_x|^{m-{2}/{3}} \partial_x\partial_y j_{\neq} \right\rangle \nonumber\\
& + 2 c_\beta e^{2\delta_0 \nu^{1/3} t} \nu^{1/3} \mathrm{Re}\left\langle |\partial_x|^{m-{2}/{3}}\partial_x j_{\neq}, \partial_y \phi_{\neq} \cdot |\partial_x|^{m-{2}/{3}} \partial_x\partial_y \omega_{\neq} \right\rangle \nonumber\\
& + C \nu^{-1/2} \mathcal{E}_j^{1/2} \mathcal{D}_\omega^{1/2} \mathcal{D}_j^{1/2} + C \nu^{-1/2} \mathcal{E}_\omega^{1/2} \mathcal{D}_j. \label{tao316}
\end{align}
Integrating by parts in $y$ where the boundary terms vanish since $\omega_{\neq}|_{y=\pm 1} = j_{\neq}|_{y=\pm 1} = 0$ and using $\|\partial_y^2\Delta_k^{-1}(\omega_k, j_k)\|_{L^\infty_y}+\|(\partial_y^2+k^2)\Delta_k^{-1}(\omega_k, j_k)\|_{L^\infty_y}\lesssim\|(\omega_k, j_k)\|_{L^\infty_y}$ and \eqref{tao188}, we obtain
\begin{align}
\mathcal{N}_{\omega,b,j} + \mathcal{N}_{j,b,\omega} &\le -2 c_\beta e^{2\delta_0 \nu^{1/3} t} \nu^{1/3} \mathrm{Re}\left\langle |\partial_x|^{m-{2}/{3}}\partial_x j_{\neq}, \partial_y^2 \phi_{\neq} \cdot |\partial_x|^{m-{2}/{3}} \partial_x \omega_{\neq} \right\rangle \nonumber\\
&\quad + C \nu^{-1/2} \mathcal{E}_j^{1/2} \mathcal{D}_\omega^{1/2} \mathcal{D}_j^{1/2} + C \nu^{-1/2} \mathcal{E}_\omega^{1/2} \mathcal{D}_j \nonumber\\
&\lesssim \nu^{1/3} e^{2\delta_0 \nu^{1/3} t} \sum_{k \neq 0} \sum_{\ell \neq 0,k} \left( |k|^{m+{1}/{3}} \| j_k\|_{L^2_y} \right) \left( |k-\ell|^{m+{1}/{3}} \|\omega_{k-\ell}\|_{L^2_y} \right) \|\partial_y^2 \phi_\ell\|_{L^\infty_y} \nonumber\\
&\quad + \nu^{-1/2} \mathcal{E}_j^{1/2} \mathcal{D}_\omega^{1/2} \mathcal{D}_j^{1/2} + \nu^{-1/2} \mathcal{E}_\omega^{1/2} \mathcal{D}_j \nonumber\\
&\lesssim \nu^{-1/2} \mathcal{E}_j^{1/2} \mathcal{D}_\omega^{1/2} \mathcal{D}_j^{1/2} + \nu^{-1/2} \mathcal{E}_\omega^{1/2} \mathcal{D}_j. \label{tao318}
\end{align}
Summing \eqref{tao302} and \eqref{tao371} and substituting the cancellation bound \eqref{tao316}--\eqref{tao318} for the top-order cross terms yields the combined $(\omega_{\neq}, j_{\neq})$ estimate
\begin{align}
&\frac{d}{dt} (\mathcal{E}_{\omega,\neq} + \mathcal{E}_{j,\neq}) + \left(\frac{1}{8} - 2C_0\delta_0\right)(\mathcal{D}_{j,\neq} + \mathcal{D}_{\omega,\neq}) \nonumber\\
&\quad \le C \nu^{-1/2} \mathcal{E}_{j}^{1/2} \mathcal{D}_\omega^{1/2} \mathcal{D}_j^{1/2} + C \nu^{-1/2} \mathcal{E}_{\omega}^{1/2} \mathcal{D}_j + C \nu^{-1/2} \mathcal{E}_{\omega}^{1/2} \mathcal{D}_\omega + C_L \nu^{-4/3} \mathcal{D}_{h,\neq}. \label{tao373}
\end{align}

Next, combining the zero-mode estimates in Lemmas~\ref{lem:omega0}--\ref{lem:phi0} with \eqref{tao373} (and taking $\delta_0 > 0$ small enough), we obtain the zero-mode magnetic potential bound
\begin{align}
\frac{d}{dt} \mathcal{E}_{\phi,0} + \mathcal{D}_{\phi,0} \le C_\phi \nu^{-1/6} \mathcal{E}_{\phi,0}^{1/2} \left(\mathcal{D}_{\omega,\neq} + \mathcal{D}_{j,\neq}\right), \label{tao464}
\end{align}
together with the full vorticity-current inequality
\begin{align}
&\frac{d}{dt} (\mathcal{E}_{\omega} + \mathcal{E}_{j}) + \left(\frac{1}{8} - 2C_0\delta_0\right) (\mathcal{D}_{\omega} + \mathcal{D}_{j}) \nonumber\\
&\quad\le C_\omega \nu^{-1/2} \mathcal{E}_{j}^{1/2} \mathcal{D}_{\omega}^{1/2} \mathcal{D}_{j}^{1/2} + C_\omega \nu^{-1/2} \mathcal{E}_{\omega}^{1/2} \mathcal{D}_{j} + C_\omega \nu^{-1/2} \mathcal{E}_{\omega}^{1/2} \mathcal{D}_{\omega} + C_\omega \nu^{-4/3} \mathcal{D}_{h,\neq}. \label{tao465}
\end{align}

To absorb the linear stretching term in \eqref{tao465}, choose
$$
 0<\delta_0\le\min\left\{\frac12,\frac{c_P}{2},\frac{1}{64C_0}\right\},
 \qquad A=32\max\{1,C_\omega\}.
$$
Define the total energy and dissipation by
\begin{align}
\mathcal{E}_{\mathrm{total}} &= A \nu^{-4/3} \mathcal{E}_{h,\neq} + (\mathcal{E}_\omega + \mathcal{E}_j) + \nu^{-2/3} \mathcal{E}_{\phi,0}, \nonumber\\
\mathcal{D}_{\mathrm{total}} &= A \nu^{-4/3} \mathcal{D}_{h,\neq} + (\mathcal{D}_\omega + \mathcal{D}_j) + \nu^{-2/3} \mathcal{D}_{\phi,0}. \label{tao468}
\end{align}
Add \eqref{tao465}, $A\nu^{-4/3}$ times \eqref{tao462}, and $\nu^{-2/3}$ times \eqref{tao464}. The coefficient of $\mathcal D_\omega+\mathcal D_j$ is at least $3/32$. After moving the stretching term to the left, the coefficient of $A\nu^{-4/3}\mathcal D_{h,\neq}$ is
$$
 \frac18-2C_0\delta_0-\frac{C_\omega}{A}
 \ge\frac3{32}-\frac1{32}=\frac1{16}.
$$
For the nonlinear terms we use
\begin{align*}
 \mathcal E_{h,\neq}^{1/2}&\le A^{-1/2}\nu^{2/3}\mathcal E_{\mathrm{total}}^{1/2},
 &\mathcal D_{h,\neq}^{1/2}&\le A^{-1/2}\nu^{2/3}\mathcal D_{\mathrm{total}}^{1/2},\\
 \mathcal E_{\phi,0}^{1/2}&\le\nu^{1/3}\mathcal E_{\mathrm{total}}^{1/2},
 &\mathcal D_\omega+\mathcal D_j&\le\mathcal D_{\mathrm{total}}.
\end{align*}
In particular, the two terms containing $\mathcal E_{\phi,0}^{1/2}$ satisfy
\begin{align*}
 &A\nu^{-4/3}\nu^{-1/6}\mathcal E_{\phi,0}^{1/2}\mathcal D_{h,\neq}^{1/2}\mathcal D_{\omega,\neq}^{1/2}
 \le A^{1/2}\nu^{-1/2}\mathcal E_{\mathrm{total}}^{1/2}\mathcal D_{\mathrm{total}},\\
 &\nu^{-2/3}\nu^{-1/6}\mathcal E_{\phi,0}^{1/2}(\mathcal D_{\omega,\neq}+\mathcal D_{j,\neq})
 \le\nu^{-1/2}\mathcal E_{\mathrm{total}}^{1/2}\mathcal D_{\mathrm{total}}.
\end{align*}
In the other two terms of \eqref{tao462}, the two factors involving $h$ together supply $A^{-1}\nu^{4/3}$, cancelling the multiplier of that inequality. The remaining products in \eqref{tao465} are controlled directly by \eqref{tao468}. Hence there exists a constant $C_*>0$, depending only on $m$, such that
\begin{align*}
\frac{d}{dt} \mathcal{E}_{\mathrm{total}} + \frac{1}{16} \mathcal{D}_{\mathrm{total}} \le C_* \nu^{-1/2} \mathcal{E}_{\mathrm{total}}^{1/2} \mathcal{D}_{\mathrm{total}}.
\end{align*}
By the norm equivalence \eqref{tao31}, there exists a constant $C_{\mathrm{in}} \ge 1$ such that $\mathcal{E}_{\mathrm{total}}(0) \le C_{\mathrm{in}} \mathcal{E}_{\mathrm{in}}$, where $\mathcal{E}_{\mathrm{in}}$ is defined in \eqref{thm:init}. Choosing $\varepsilon_0 > 0$ sufficiently small so that $2 C_* C_{\mathrm{in}}^{1/2} \varepsilon_0 \le {1}/{32}$, the initial condition $\mathcal{E}_{\mathrm{in}}^{1/2} \le \varepsilon_0 \nu^{1/2}$ implies $C_* \nu^{-1/2} \mathcal{E}_{\mathrm{total}}(0)^{1/2} \le {1}/{64}$. A standard continuity argument then yields the global-in-time bound
\begin{align}\label{eq:global-total-bound}
\mathcal{E}_{\mathrm{total}}(t) + \frac{1}{32} \int_0^t \mathcal{D}_{\mathrm{total}}(s)\,\mathrm{d}s \le \mathcal{E}_{\mathrm{total}}(0) \le C_{\mathrm{in}} \mathcal{E}_{\mathrm{in}}, \qquad \forall\, t \ge 0.
\end{align}

Unpacking the time weights $e^{2\delta_0\nu^{1/3}t}$ and $e^{2\delta_0\nu t}$ in $\mathcal{E}_{\mathrm{total}}(t)$ and applying the norm equivalence \eqref{tao31} gives the enhanced-dissipation and diffusive decay estimates in part $(1)$ of Theorem~\ref{thm:main}. Finally, noting that $(u_k, b_k) = (\partial_y\psi_k, -\ii k\psi_k, \partial_y\phi_k, -\ii k\phi_k)$ satisfies
$$
\|(u_k, b_k)\|_{L_y^2}^2 = \|\nabla_k \Delta_k^{-1}(\omega_k, j_k)\|_{L_y^2}^2, \qquad \|\partial_y(u_k, b_k)\|_{L_y^2}^2 = \|\nabla_k \partial_y \Delta_k^{-1}(\omega_k, j_k)\|_{L_y^2}^2,
$$
and that $|k|^{2m} \cdot \nu^{2/3}|k|^{4/3} = |k|^{2m+2}\nu^{2/3}|k|^{-2/3}$, the fourth and fifth terms of $\mathcal{D}_k[\omega_k]$ and $\mathcal{D}_k[j_k]$ in \eqref{tao29} combined with the time-integrated bound in \eqref{eq:global-total-bound} yield the integrated inviscid damping estimate in part $(2) $ of Theorem~\ref{thm:main}. This completes the proof.
\end{proof}

\bigskip
\vskip .2in
\section*{Acknowledgement}
\noindent J. Wu was partially supported by the National Science Foundation of the United States under Grants DMS-2104682 and DMS-2309748. X. Zhai was partially supported by the Guangdong Provincial Natural Science Foundation under Grant 2024A1515030115.

\vskip .2in
\noindent{\bf Data Availability Statement.} Data sharing is not applicable to this article as no data sets were generated or analyzed during the current study.

\vskip .2in
\noindent{\bf Conflict of Interest.} The authors declare that they have no conflict of interest. The authors also declare that this manuscript has not been previously published and will not be submitted elsewhere before a decision is reached.

\vskip .2in
\noindent{\bf Declaration of Generative AI and AI-assisted Technologies in the Manuscript Preparation Process.}
During the preparation of this work, the authors used Gemini 4-argon to polish the English language. After using this tool, the authors reviewed and edited the content as needed and take full responsibility for the final version of the manuscript.


\begin{thebibliography}{99}

\bibitem{AB2025}
R. Arbon, J. Bedrossian,
\emph{Quantitative hydrodynamic stability for Couette flow on unbounded domains with Navier boundary conditions},
Comm. Math. Phys., 406 (2025), Paper No. 129.

\bibitem{BGM2017}
J. Bedrossian, P. Germain, N. Masmoudi,
\emph{On the stability threshold for the 3D Couette flow in Sobolev regularity},
Ann. of Math. (2), 185 (2017), 541--608.

\bibitem{BGM2020}
J. Bedrossian, P. Germain, N. Masmoudi,
\emph{Dynamics near the subcritical transition of the 3D Couette flow I: Below threshold case},
Mem. Amer. Math. Soc., 266 (2020), no. 1294, v+158 pp.

\bibitem{BHIW2024}
J. Bedrossian, S. He, S. Iyer, F. Wang,
\emph{Uniform inviscid damping and inviscid limit of the 2D Navier-Stokes equation with Navier boundary conditions},
preprint, arXiv:2405.19249.

\bibitem{BHIW2025}
J. Bedrossian, S. He, S. Iyer, F. Wang,
\emph{Stability threshold of nearly-Couette shear flows with Navier boundary conditions in 2D},
Comm. Math. Phys., 406 (2025), Paper No. 28, 42 pp.

\bibitem{BMV2016}
J. Bedrossian, N. Masmoudi, V. Vicol,
\emph{Enhanced dissipation and inviscid damping in the inviscid limit of the Navier-Stokes equations near the two dimensional Couette flow},
Arch. Ration. Mech. Anal., 219 (2016), 1087--1159.

\bibitem{BVW2018}
J. Bedrossian, V. Vicol, F. Wang,
\emph{The Sobolev stability threshold for 2D shear flows near Couette},
J. Nonlinear Sci., 28 (2018), 2051--2075.

\bibitem{CLM2025}
Q. Chen, Z. Li, C. Miao,
\emph{Quantitative stability for the 2D Couette flow on the infinite channel with non-slip boundary condition},
J. Lond. Math. Soc. (2), 113 (2026), no. 1, e70440.

\bibitem{CLM2026}
Q. Chen, Z. Li, C. Miao,
\emph{The transition threshold for the 2D Couette flow in the infinite channel},
Comm. Math. Phys., 407 (2026), Paper No. 182.

\bibitem{CLWZ2020}
Q. Chen, T. Li, D. Wei, Z. Zhang,
\emph{Transition threshold for the 2D Couette flow in a finite channel},
Arch. Ration. Mech. Anal., 238 (2020), 125--183.

\bibitem{CWZ2024}
Q. Chen, D. Wei, Z. Zhang,
\emph{Transition threshold for the 3D Couette flow in a finite channel},
Mem. Amer. Math. Soc., 296 (2024), no. 1478, v+178 pp.

\bibitem{CZ2024}
T. Chen, R. Zi,
\emph{On the Sobolev stability threshold for shear flows near Couette in 2D MHD equations},
Proc. Roy. Soc. Edinburgh Sect. A, 155 (2025), no. 5, 1580--1630.

\bibitem{CZW2024}
M. Coti Zelati, A. Del Zotto, K. Widmayer,
\emph{On the stability of viscous three-dimensional rotating Couette flow},
preprint, arXiv:2501.17735.

\bibitem{DM2023}
Y. Deng, N. Masmoudi,
\emph{Long-time instability of the Couette flow in low Gevrey spaces},
Comm. Pure Appl. Math., 76 (2023), 2804--2887.

\bibitem{Dolce2024}
M. Dolce,
\emph{Stability threshold of the 2D Couette flow in a homogeneous magnetic field using symmetric variables},
Comm. Math. Phys., 405 (2024), Paper No. 94.

\bibitem{DKZ2024}
M. Dolce, N. Knobel, C. Zillinger,
\emph{Large norm inflation of the current in the viscous, nonresistive magnetohydrodynamics equations},
SIAM J. Math. Anal., 58 (2026), no. 2, 1699--1743.

\bibitem{DrazinReid1981}
P. G. Drazin, W. H. Reid,
\emph{Hydrodynamic Stability},
Cambridge Monographs on Mechanics and Applied Mathematics, Cambridge University Press, New York, 1981.

\bibitem{HSX2024a}
W. Huang, Y. Sun, X. Xu,
\emph{On the Sobolev stability threshold for 3D Navier-Stokes equations with rotation near the Couette flow},
preprint, arXiv:2409.05104.

\bibitem{HSX2024b}
W. Huang, Y. Sun, X. Xu,
\emph{Stability of the Couette flow for 3D Navier-Stokes equations with rotation},
preprint, arXiv:2412.11005.

\bibitem{JRW2025}
J. Jin, X. Ren, D. Wei,
\emph{Stability threshold of Couette flow for 2D MHD equations in the Sobolev space},
Nonlinearity, 38 (2025), Paper No. 055009.

\bibitem{Kelvin1887}
W. Thomson (Lord Kelvin),
\emph{XXI. Stability of fluid motion (continued from the May and June numbers).---Rectilineal motion of viscous fluid between two parallel planes},
Philos. Mag., 24 (1887), 188--196.

\bibitem{Knobel2024}
N. Knobel,
\emph{Sobolev stability for the 2D MHD equations in the non-resistive limit},
Nonlinearity, 38 (2025), no. 8, Paper No. 085019.

\bibitem{Knobel2025}
N. Knobel,
\emph{Transition and stability of 3D MHD around Couette flow},
preprint, arXiv:2511.14609.

\bibitem{KZ2025}
N. Knobel, C. Zillinger,
\emph{On the Sobolev stability threshold for the 2D MHD equations with horizontal magnetic dissipation},
J. Nonlinear Sci., 35 (2025), Paper No. 54.

\bibitem{LLZ2026}
H. Li, N. Liu, W. Zhao,
\emph{Stability threshold of the two-dimensional Couette flow in the whole plane},
J. Funct. Anal., 290 (2026), no. 4, 111271.

\bibitem{LMZ2024}
H. Li, N. Masmoudi, W. Zhao,
\emph{A dynamical approach to the study of instability near Couette flow},
Comm. Pure Appl. Math., 77 (2024), 2863--2946.

\bibitem{LSWWZ2025}
M. Li, C. Sun, C. Wang, D. Wei, Z. Zhang,
\emph{Transition threshold for the Navier-Stokes-Coriolis system at high Reynolds numbers},
preprint, arXiv:2511.21294.

\bibitem{LWZ2026}
T. Liang, J. Wu, X. Zhai,
\emph{Linear growth and nonlinear stability of two-dimensional MHD Couette flow with vertical dissipation},
preprint, arXiv:2609.04584.

\bibitem{LWZ2027IUMJ}
T. Liang, J. Wu, X. Zhai,
\emph{Nonlinear stability of 2D Couette flow in an infinite channel with Navier boundary conditions},
Indiana Univ. Math. J., to appear.

\bibitem{Liss2020}
K. Liss,
\emph{On the Sobolev stability threshold of 3D Couette flow in a uniform magnetic field},
Comm. Math. Phys., 377 (2020), 859--908.

\bibitem{MZ2020}
N. Masmoudi, W. Zhao,
\emph{Enhanced dissipation for the 2D Couette flow in critical space},
Comm. Partial Differential Equations, 45 (2020), 1682--1701.

\bibitem{MZ2022}
N. Masmoudi, W. Zhao,
\emph{Stability threshold of two-dimensional Couette flow in Sobolev spaces},
Ann. Inst. H. Poincar\'e C Anal. Non Lin\'eaire, 39 (2022), 245--325.

\bibitem{RZZ2025}
Y. Rao, Z. Zhang, R. Zi,
\emph{Stability threshold of Couette flow for the 3D MHD equations},
J. Funct. Anal., 288 (2025), Paper No. 110796.

\bibitem{Reynolds1883}
O. Reynolds,
\emph{An experimental investigation of the circumstances which determine whether the motion of water shall be direct or sinuous, and of the law of resistance in parallel channels},
Philos. Trans. Roy. Soc. London, 174 (1883), 935--982.

\bibitem{Romanov1973}
V. A. Romanov,
\emph{Stability of plane-parallel Couette flow},
Funct. Anal. Appl., 7 (1973), no. 2, 137--146.

\bibitem{Trefethen1993}
L. N. Trefethen, A. E. Trefethen, S. C. Reddy, T. A. Driscoll,
\emph{Hydrodynamic stability without eigenvalues},
Science, 261 (1993), 578--584.

\bibitem{WXZ2026}
F. Wang, L. Xu, Z. Zhang,
\emph{The stability threshold for 3D MHD equations around Couette with rationally aligned magnetic field},
SIAM J. Math. Anal., 58 (2026), 960--990.

\bibitem{WZ2026}
F. Wang, Z. Zhang,
\emph{The stability threshold for 2D MHD equations around Couette with general viscosity and magnetic resistivity},
J. Differential Equations, 462 (2026), Paper No. 114166.

\bibitem{WZ2021}
D. Wei, Z. Zhang,
\emph{Transition threshold for the 3D Couette flow in Sobolev space},
Comm. Pure Appl. Math., 74 (2021), 2398--2479.

\bibitem{WZ2023}
D. Wei, Z. Zhang,
\emph{Nonlinear enhanced dissipation and inviscid damping for the 2D Couette flow},
Tunis. J. Math., 5 (2023), 573--592.

\bibitem{WZ2026AIHP}
D. Wei, Z. Zhang,
\emph{Asymptotic stability threshold of the 2D Couette flow in a finite channel},
Ann. Inst. H. Poincar\'e C Anal. Non Lin\'eaire, 43 (2026), 501--540.



\bibitem{LWWX2026}
C. Li, H. Wu, J. Wu, X. Xu,
\emph{Stability of Couette flow for the 2D magnetohydrodynamic equations with vertical dissipation},
Proc. Roy. Soc. Edinburgh Sect. A, First View (2026), 1--29, doi:10.1017/prm.2026.10160.

\bibitem{WYZ2026}
J. Wu, T. Yu, N. Zhu,
\emph{Stability threshold of Couette flow for two-dimensional MHD equations on the infinite channel},
preprint, arXiv:2611.20571.

\end{thebibliography}
\end{document}